\documentclass[11pt]{amsart}
\usepackage[T1]{fontenc}
\usepackage[utf8]{inputenc}
\usepackage{lmodern}
\usepackage[margin=1in]{geometry}
\usepackage{amsmath,amssymb,amsthm,mathtools}
\usepackage{tikz-cd}
\usetikzlibrary{calc,decorations.markings}
\tikzset{
  figpt/.style={circle,fill,inner sep=1.25pt},
  figopen/.style={circle,draw,thin,fill=white,inner sep=1.25pt},
  figarrow/.style={postaction={decorate},decoration={markings,
     mark=at position #1 with {\arrow{stealth}}}},
  figarrow/.default=.55
}
\usepackage{xcolor}
\usepackage{microtype}
\usepackage{needspace}
\usepackage{placeins}
\usepackage[numbers,square]{natbib}
\usepackage[hidelinks]{hyperref}
\newcommand{\doi}[1]{\url{https://doi.org/#1}}
\usepackage{enumitem}
\usepackage{longtable,booktabs,array}

\newcommand{\Q}{\mathbb Q}
\newcommand{\C}{\mathbb C}
\newcommand{\Z}{\mathbb Z}

\newcommand{\p}{\mathfrak p}

\DeclareMathOperator{\Sp}{Sp}

\DeclareMathOperator{\Aut}{Aut}

\newtheorem{theorem}{Theorem}[section]
\newtheorem*{theorem*}{Theorem}
\newtheorem{proposition}[theorem]{Proposition}
\newtheorem{lemma}[theorem]{Lemma}

\newtheorem{introtheorem}{Theorem}

\newtheorem{introcorollary}[introtheorem]{Corollary}
\theoremstyle{definition}

\theoremstyle{remark}

\def\G{{\Gamma}}
\newcommand{\SI}{T\Delta}
\DeclareMathOperator{\Ann}{Ann}

\DeclareMathOperator{\Frac}{Frac}
\DeclareMathOperator{\Stab}{Stab}
\newcommand{\pair}[2]{\langle #1,#2\rangle}
\title[The hyperelliptic Torelli group]{Finite generation of the abelianization of the hyperelliptic Torelli group}
\author{Ma Luo}
\address{School of Mathematical Sciences, Key Laboratory of MEA
(Ministry of Education), Shanghai Key Laboratory of PMMP,
East China Normal University, Shanghai, China}
\email{mluo@math.ecnu.edu.cn}
\author{Tatsunari Watanabe}
\address{Mathematics Department, Embry-Riddle Aeronautical University,
Prescott, Arizona, USA}
\email{watanabt@erau.edu}
\date{}
\subjclass[2020]{Primary 57K20; Secondary 20F36, 20J05, 57M07}
\keywords{Hyperelliptic Torelli group, braid groups, Burau representation,
point pushing, symplectic transvections}

\begin{document}
\begin{abstract}
Let $\SI_g$ denote the hyperelliptic Torelli group of a closed
oriented surface of genus $g$. We prove that its abelianization is
finitely generated for $g\ge3$, which was left open by Brendle,
Margalit, and Putman. Cutting along a symmetric nonseparating curve
gives a point-pushing group $K$ which is free of infinite rank. We
show that the coinvariants of $H_1(K;\Z)$ under the stabilizer of the
curve in $\SI_g$ are finitely generated as an abelian group. We use
these coinvariants to compare the class of a symmetric separating
twist with its images under the powers of a squared symplectic
transvection. Bounded generation of the integral symplectic group
then gives the theorem. As a consequence, the kernel of the unreduced Burau
representation of the braid group on $n$ strands at $t=-1$ has finitely
generated abelianization for every $n\ge7$.
\end{abstract}
\maketitle
\setcounter{tocdepth}{1}
\tableofcontents

\section{Introduction}
\label{sec:introduction}

Let $\Sigma_g$ be a closed oriented surface of genus $g\ge2$ and
$\iota_g$ a hyperelliptic involution of $\Sigma_g$. The quotient
$\Sigma_g/\langle\iota_g\rangle$ is a sphere with $2g+2$ branch points.
Denote the mapping class group of $\Sigma_g$ by $\G_g$ and the
centralizer of $[\iota_g]$ in $\G_g$ by $\Delta_g$. The
\emph{hyperelliptic Torelli
group} $\SI_g$ is the kernel of the action of $\Delta_g$ on
$H_{\Z}=H_1(\Sigma_g;\Z)$. In this paper we study its abelianization
$H_1(\SI_g;\Z)$.

\begin{introtheorem}[Integral finiteness]\label{intro:global}
For every $g\ge 3$, the abelian group $H_1(\SI_g;\Z)$ is finitely
generated. In particular, its torsion subgroup is finite and
$H_1(\SI_g;\Q)$ is finite-dimensional.
\end{introtheorem}

Brendle, Margalit, and Putman observe in the introduction to
\cite{gen} that it is not known whether $\SI_g$, or even
$H_1(\SI_g;\Z)$, is finitely generated for $g\ge3$.
Theorem~\ref{intro:global} answers the second question. As far as we
know, the first is still open. In genus three the group $\SI_3$ is not
finitely presentable \cite[Corollary~1.2]{bcm}.

The rank of $H_1(\SI_g;\Z)$ is large. Let $\mathrm{BI}_{2g+1}$ be the
kernel of the unreduced Burau representation of the braid group on $2g+1$ strands
at $t=-1$. By Kordek and Margalit \cite[Theorem~2.11]{km} and the
isomorphism $\mathrm{BI}_{2g+1}\simeq\SI_g\times\Z$ recalled in
Subsection~\ref{bg:braid}, the rank is at least
$(20g^4+12g^3-5g^2+9g-6)/6$ for $g\ge3$. For $g=3$ this bound is $320$.

Each component of the locus of smooth hyperelliptic curves in Torelli
space is an Eilenberg--MacLane space for $\SI_g$
\cite[\S2.2]{kordek}. Theorem~\ref{intro:global} therefore says that
its first integral homology is finitely generated for $g\ge3$.

In genus two, $\Delta_2=\G_2$ by \cite[Fact~2.1]{push}, so that
$\SI_2$ is the full Torelli group. Mess \cite[Proposition~4]{mess}
proved that this group is free of infinite rank. More generally,
Brendle, Childers, and Margalit \cite[Main Theorems~1 and~2]{bcm}
proved that $\SI_g$ has cohomological dimension $g-1$ and that
$H_{g-1}(\SI_g;\Z)$ is infinitely generated for $g\ge2$. Thus $g=3$
is the first genus in which the first homology lies below the top
degree. The top homology group $H_2(\SI_3;\Z)$ is studied further by
Spiridonov \cite{spiridonov}.

Theorem~\ref{intro:global} also has a consequence for the kernels of
the unreduced Burau representation at $t=-1$. It gives a negative answer, for every
odd number $n\ge7$ of strands, to a conjecture of Kordek and Margalit
\cite[Conjecture~2.13]{km}. See Corollary~\ref{intro:burau} below.

\subsection*{Twists and point pushing}
A simple closed curve is \emph{symmetric} if $\iota_g$ preserves its
isotopy class. Brendle, Margalit, and Putman \cite[Theorem~A]{gen}
proved that $\SI_g$ is generated by the Dehn twists $T_d$ about symmetric
separating curves $d$. There are infinitely many such curves. The group
$\Delta_g$ permutes these twists by conjugation, and finitely many of
them generate the abelianization of $\SI_g$ under this action, as we
recall in Lemma~\ref{bg:twist-generators}. The difficulty is that
$\Delta_g$ acts through an infinite group. We must therefore show that
the infinitely many conjugates of one twist span a finitely generated
subgroup of $H_1(\SI_g;\Z)$.

The idea is to compare the conjugates on a surface of genus $g-1$. Let
$\alpha$ be a symmetric nonseparating curve which lies over an arc
joining two branch points of the quotient sphere. We cut $\Sigma_g$ along
$\alpha$ and cap the two boundary circles by disks. If
$J=\Stab_{\SI_g}(\alpha)$ is the stabilizer of $\alpha$, this gives a
split exact sequence of Brendle and Margalit
\cite[Proposition~6.6 and Theorem~1.2]{push}
\[
  1\longrightarrow K\longrightarrow J\longrightarrow
  \SI_{g-1}\longrightarrow 1 .
\]
The kernel $K$ consists of point pushes, which move the centers of the
two disks around the capped surface. It measures what we lose in passing
to genus $g-1$. As $K$ is free of countably infinite rank, its homology
is too large to be used directly. However, elements of $K$ which are
conjugate in $J$ have the same class in $H_1(\SI_g;\Z)$. Thus $K$
contributes to $H_1(\SI_g;\Z)$ only through the coinvariants
\[
 H_1(K;\Z)_J
 =H_1(K;\Z)/\langle jv-v\mid j\in J,\ v\in H_1(K;\Z)\rangle ,
\]
where $J$ acts by conjugation. Our second result says that this
contribution is finitely generated.

\begin{introtheorem}[Point-pushing coinvariants]\label{intro:local}
Let $g\ge3$, and let $\alpha\subset\Sigma_g$ be the inverse image of an
embedded arc joining two branch points and otherwise disjoint from the
branch set. Put $J=\Stab_{\SI_g}(\alpha)$ and let $K$ be the kernel of
the map $J\to\SI_{g-1}$ above. Then the coinvariants $H_1(K;\Z)_J$ form
a finitely generated abelian group.
\end{introtheorem}

We work with $K$ because the abelianization of $J$ itself need not be
finitely generated. For $g=3$, for example, $J$ maps onto $\SI_2$, which
is free of infinite rank.

\subsection*{Kernels of the Burau representation}
Denote by $\mathrm{BI}_n$ the kernel of the unreduced Burau
representation of the braid group on $n$ strands at $t=-1$, and by
$B_n[m]$ the kernel of its reduction modulo $m$. The following
consequence of Theorems~\ref{intro:global} and~\ref{intro:local} is
proved at the end of Section~\ref{sec:global}.

\begin{introcorollary}[Kernels of the Burau representation]\label{intro:burau}
For every $n\ge7$ the abelian group $H_1(\mathrm{BI}_n;\Z)$ is finitely
generated. For every odd $n\ge7$ the first rational Betti numbers of
the groups $B_n[m]$ are bounded as $m$ varies.
\end{introcorollary}

For $4\le n\le6$ the vector space $H_1(\mathrm{BI}_n;\Q)$ is
infinite-dimensional \cite[p.~441]{km}. Kordek and Margalit conjectured
that for every fixed $n\ge4$ the first Betti numbers of the groups
$B_n[m]$ are unbounded, and in particular that $H_1(\mathrm{BI}_n;\Q)$
is infinite-dimensional \cite[Conjecture~2.13]{km}. The corollary shows
that the first assertion fails for every odd $n\ge7$ and the second for
every $n\ge7$.

\subsection*{Overview of the proof}
Section~\ref{sec:hyperelliptic-background} recalls the
necessary background on the hyperelliptic mapping class group and its
action on homology. The proof then proceeds in two parts.

In Sections~\ref{sec:point-pushing}--\ref{sec:support},
we prove Theorem~\ref{intro:local}. We describe $H_1(K;\Z)$ in terms
of the cycles of a covering graph. Although this group has infinite
rank, it is generated by the translates of finitely many cycles. The
main difficulty is to show that finitely many of these translates
suffice after passing to the coinvariants. A symmetric separating twist
on the capped surface gives a relation among the translates, and the
braid group action produces further relations. By studying these
relations over fields of arbitrary characteristic and exploiting the
braid group action, we establish finite generation over $\Z$.

In Section~\ref{sec:global}, we deduce
Theorem~\ref{intro:global} from Theorem~\ref{intro:local}. The key
observation is that two symmetric separating curves may become isotopic
after cutting and capping, even when they are not isotopic on the
original surface. In this case, the difference of their twist classes
lies in the image of $H_1(K;\Z)$, which is finitely generated by
Theorem~\ref{intro:local}. By choosing suitable cuts, we show that the
orbit of a twist class under the powers of any squared symplectic
transvection spans a finitely generated abelian group. We then use
Tavgen's bounded generation theorem
\cite[Theorem~A and Corollary~1]{tavgen}, in the form of
\cite[Proposition~5.1]{gaifstable}, and adapt an argument of Gaifullin
\cite[Proposition~1.3]{gaifsecond} to complete the proof.

\subsection*{Use of AI and formal verification}
We used ChatGPT (GPT-6.3) to help locate and check references,
review the mathematical arguments, improve the exposition, and prepare
the Lean code. We also used ChatGPT to further develop our
original ideas in parts of Sections~\ref{sec:deck-relations}
and~\ref{sec:global}. The figures were created with the assistance
of Claude Opus~5.6.

We used Lean~4 to verify selected arguments underlying
Theorems~\ref{intro:global} and~\ref{intro:local} and
Corollary~\ref{intro:burau}, including generic vanishing
(\S\ref{sec:deck-relations}), integral finite generation
(\S\ref{sec:support}), and the passage from local finiteness to
finite generation (\S\ref{sec:global}). The formalization assumes
certain geometric facts and established results from the literature.
We fully understand the arguments presented in this paper and take full responsibility for its contents.

\section{The hyperelliptic mapping class group and its Torelli subgroup}
\label{sec:hyperelliptic-background}

We shall use the quotient sphere to construct mapping classes and
their action on $H_{\Z}$ to compare conjugates of a given twist.
In this section we show that the image of $\Delta_g$ in $\Sp(H_{\Z})$
contains the square of every symplectic transvection and that the
classes of finitely many symmetric separating twists generate
$H_1(\SI_g;\Z)$ over the group ring of this image.
For background on Dehn twists, point pushing and the Birman--Hilden
theorem see \cite[Chapters~3, 4 and~9]{primer}. We regard all groups as
discrete and take group homology with trivial coefficients unless an
action is specified.

\subsection{The quotient sphere}\label{bg:quotient}
Let $\pi\colon\Sigma_g\to\Sigma_g/\langle\iota_g\rangle\simeq S^2$ be
the quotient map and $W_g$ its set of $2g+2$ branch points. The
\emph{hyperelliptic mapping class group} of $\Sigma_g$ is the
centralizer of $[\iota_g]$ in $\G_g$,
\[
  \Delta_g=\{f\in\G_g \mid f[\iota_g]=[\iota_g]f\}.
\]
By definition the elements of $\Delta_g$ commute with $\iota_g$ only
up to isotopy.
By Theorems~3 and~4 of Birman and Hilden \cite{BH1973}, a mapping
class in $\G_g$ normalizes $\langle[\iota_g]\rangle$ if and only if
it admits a representative that normalizes the deck transformation
group $\langle\iota_g\rangle=\{\mathrm{id}_{\Sigma_g},\iota_g\}$
of the branched double cover $\pi$.
Since both $\langle[\iota_g]\rangle$ and $\langle\iota_g\rangle$
have order two, their normalizers coincide with their respective
centralizers. A normalizing homeomorphism therefore
commutes with $\iota_g$ and descends to the sphere.

Denote by $\G(S^2,W_g)$ the mapping class group of the sphere
preserving $W_g$ as a set. In particular, the points of $W_g$ are
allowed to be permuted. By the Birman--Hilden theorem
\cite[Theorem~2.2]{push}, passage to the quotient induces an exact
sequence
\begin{equation}\label{bg:BH}
  1\longrightarrow \langle[\iota_g]\rangle
  \longrightarrow\Delta_g\xrightarrow{\ \theta_g\ }
  \G(S^2,W_g)\longrightarrow 1 .
\end{equation}
Here $\theta_g$ sends the class of a commuting representative to
the class of the induced homeomorphism. By the theorem, the
isotopy class of the induced homeomorphism is independent of the
choice of commuting representative. To see why
every homeomorphism of $(S^2,W_g)$ lifts, remove the branch points
and their inverse images. The monodromy of the resulting double
cover sends every meridian, that is, every small loop about a branch
point, to the nonzero element of $\Z/2\Z$.
A homeomorphism preserving $W_g$ permutes the meridians up to
conjugacy and preserves this homomorphism. It therefore lifts to the
double cover, in exactly two ways. Both lifts extend over the
ramification points, and they differ by $\iota_g$.

\subsection{The hyperelliptic Torelli group}\label{bg:torelli}
Denote the algebraic intersection pairing on $H_{\Z}$ by $\pair{\ }{\ }$.
The action of $\Delta_g$ on $H_{\Z}$ preserves this pairing. We write
$\rho_g$ for the resulting homomorphism to $\Sp(H_{\Z})$ and $G_g$ for
its image. The \emph{hyperelliptic Torelli group} of $\Sigma_g$ is the
kernel
\[
  \SI_g=\ker\bigl(\rho_g\colon\Delta_g\longrightarrow\Sp(H_{\Z})\bigr).
\]
Thus we have the exact sequence
\begin{equation}\label{bg:homology}
   1\longrightarrow\SI_g\longrightarrow\Delta_g
         \xrightarrow{\ \rho_g\ }G_g\longrightarrow 1 .
\end{equation}
Since $\iota_g$ acts as $-1$ on $H_{\Z}$ \cite[\S1]{gen}, the two
lifts of a mapping class on the sphere have opposite actions on
$H_{\Z}$.

If $\gamma\in G_g$ and $s\in\SI_g$, choose $f\in\Delta_g$ with
$\rho_g(f)=\gamma$ and put
\[
                   \gamma[s]=[fsf^{-1}] .
\]
Here $[s]$ denotes the class of $s$ in $H_1(\SI_g;\Z)$. By
\eqref{bg:homology}, any other choice of $f$ has the form $ft$ with
$t\in\SI_g$. Since $[tst^{-1}]=[s]$, the formula is independent of
the choice of $f$. This gives $H_1(\SI_g;\Z)$ the structure of a
$\Z[G_g]$-module.

\subsection{Symmetric curves and Dehn twists}\label{bg:curves}
Recall that a simple closed curve on $\Sigma_g$ is \emph{essential}
if it does not bound a disk and \emph{separating} if its complement
is disconnected. In particular, an essential separating curve divides
$\Sigma_g$ into two surfaces of positive genus.

We describe the two constructions on the sphere that give the
cutting curves and the twisting curves used in the proof.

Let $D$ be a closed disk in $S^2$ with $\partial D\cap W_g=\varnothing$
and $n=|D\cap W_g|>0$. The surface $\pi^{-1}(D)$ is connected,
since a meridian interchanges the sheets. The monodromy about
$\partial D$ is nontrivial precisely when $n$ is odd. A triangulation
of $D$ with the branch points among its vertices gives
$\chi(\pi^{-1}(D))=2-n$, since each open cell has two lifts except
for the $n$ branch vertices. Thus
\[
\begin{array}{c|cc}
n&\text{genus of }\pi^{-1}(D)&
       \text{number of boundary components}\\ \hline
2k+1 & k & 1\\
2k+2 & k & 2 .
\end{array}
\]

First let $\bar\alpha$ be an embedded arc joining two branch points
and otherwise disjoint from $W_g$. The inverse image of a small disk
neighborhood of $\bar\alpha$ is an annulus with core $\alpha=\pi^{-1}(\bar\alpha)$.
Choose a second arc $\bar\alpha'$ sharing one endpoint with $\bar\alpha$ and otherwise
disjoint from it, with its other endpoint at a third branch point.
The two lifts meet transversely once, over the shared endpoint, as one
sees in a branched coordinate $z\mapsto z^2$
(see Figure~\ref{bg:fig-arc-circle}). It follows that $\alpha$ is nonseparating
and that $[\alpha]$ is primitive in $H_{\Z}$.

Next let $c$ be a circle separating $W_g$ into sets of cardinalities
$2k+1$ and $2(g-k)+1$, where $1\le k\le g-1$. Its inverse image is
a single separating curve $d$. The two sides of $d$ have genera
$k$ and $g-k$.

Conversely, we show that every essential symmetric separating curve
arises in this way up to isotopy. Choose a complex structure on $S^2$
and equip $\Sigma_g$ with the induced complex structure for which
$\pi$ is holomorphic. By the uniformization theorem, there is a
unique hyperbolic metric compatible with this complex structure.
Since $\iota_g$ is holomorphic, it preserves this metric by uniqueness
and is therefore an isometry. Let $d$ be the unique geodesic
representative of the given isotopy class. Since $\iota_g$ is an
isometry and the isotopy class is symmetric, $\iota_g(d)$ is a
geodesic isotopic to $d$. By uniqueness, $\iota_g(d)=d$.

Suppose that $d$ contains a fixed point of $\iota_g$. In a local
coordinate centered at this point, $\iota_g$ acts by $z\mapsto -z$
and hence reverses the orientation of $d$. Thus $\pi(d)$ is an
embedded arc joining two branch points. As we have seen above,
the inverse image of such an arc is nonseparating, a contradiction.
It follows that $\iota_g$ acts freely on $d$, so $c=\pi(d)$ is a
simple closed curve in $S^2\setminus W_g$ with $\pi^{-1}(c)=d$.
Since $d$ is connected, each disk bounded by $c$ contains an odd
number of branch points. Neither disk can contain just one branch
point, since its inverse image would then be a disk bounded by $d$,
contrary to essentiality. We use this description of symmetric
separating curves in Subsections~\ref{sec2:cut} and~\ref{sec5:sides}.

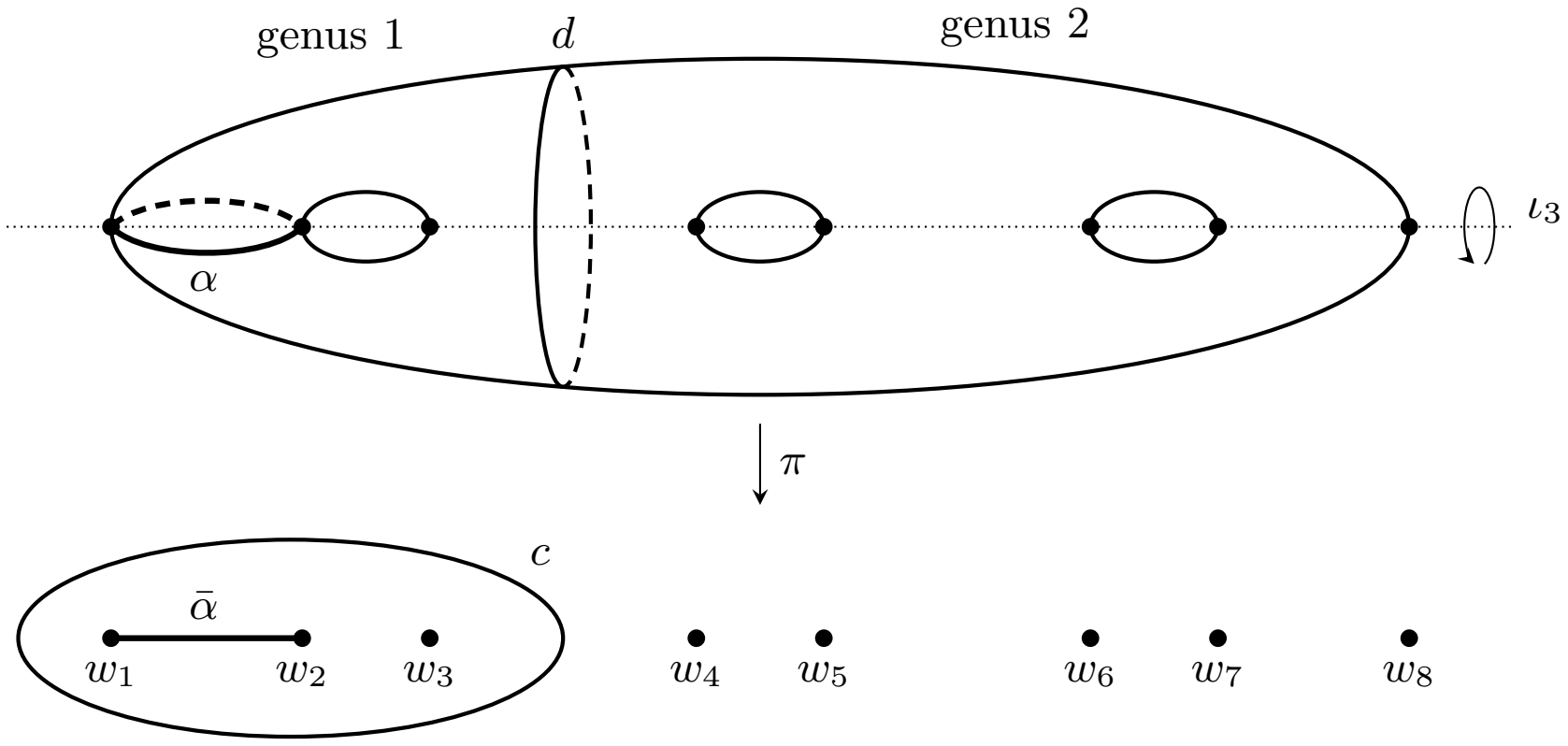
\begin{figure}[htbp]
\centering
\begin{tikzpicture}[x=1cm,y=1cm,scale=.82,font=\footnotesize,>=stealth]
 \draw[thick] (0,0) ellipse (5.6 and 1.45);
 \foreach \x in {-3.4,0,3.4} \draw[thick] (\x,0) ellipse (.55 and .3);
 \draw[densely dotted] (-6.5,0)--(6.5,0);
 \draw[->] (6.25,-.32) arc (-70:250:.13 and .34);
 \node[right] at (6.45,.14) {$\iota_3$};
 \draw[very thick] (-5.6,0) .. controls +(.3,-.3) and +(-.3,-.3) .. (-3.95,0);
 \draw[very thick,densely dashed] (-5.6,0) .. controls +(.3,.3) and +(-.3,.3) .. (-3.95,0);
 \node at (-4.8,-.47) {$\alpha$};
 \draw[thick] (-1.7,1.381) arc (90:270:.24 and 1.381);
 \draw[thick,densely dashed] (-1.7,1.381) arc (90:-90:.24 and 1.381);
 \node[above] at (-1.7,1.38) {$d$};
 \foreach \x in {-5.6,-3.95,-2.85,-.55,.55,2.85,3.95,5.6} \node[figpt] at (\x,0) {};
 \node at (-3.7,1.62) {genus $1$};
 \node at (2.2,1.72) {genus $2$};
 \draw[->] (0,-1.7)--(0,-2.4) node[midway,right] {$\pi$};
 \begin{scope}[yshift=-3.55cm]
  \draw[thick] (-4.05,0) ellipse (2.35 and .85);
  \node[right] at (-2.15,.72) {$c$};
  \draw[very thick] (-5.6,0)--(-3.95,0);
  \node[above] at (-4.8,0) {$\bar\alpha$};
  \foreach \x/\n in {-5.6/1,-3.95/2,-2.85/3,-.55/4,.55/5,2.85/6,3.95/7,5.6/8}{
    \node[figpt] at (\x,0) {};
    \node[below] at (\x,-.04) {$w_{\n}$};}
 \end{scope}
\end{tikzpicture}
\caption{The surface of genus three above the quotient sphere. The
involution is the half turn about the dotted axis, and its eight fixed
points lie over $w_1,\ldots,w_8$. The arc $\bar\alpha$ lifts to the
nonseparating curve $\alpha$, and the circle $c$ lifts to the separating
curve $d$.}
\label{fig:surface}
\end{figure}

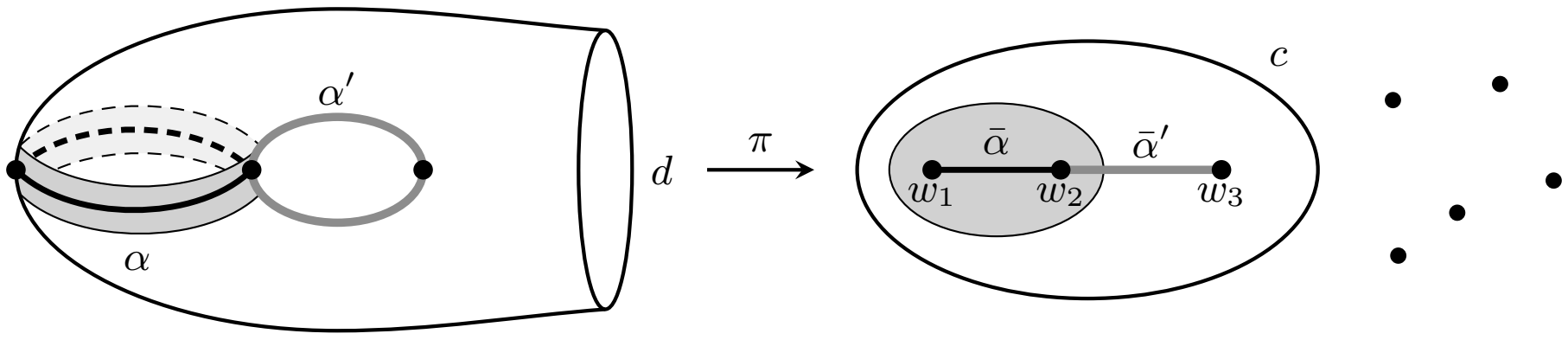
\begin{figure}[htbp]
\centering
\begin{tikzpicture}[x=1cm,y=1cm,scale=.82,thick,font=\footnotesize,>=stealth]
 \fill[black!6] (-2.968,.22) .. controls +(.5,.5) and +(-.5,.5) .. (-.716,.22)
   arc (153.5:206.5:.8 and .493) .. controls +(-.5,.5) and +(.5,.5) .. (-2.968,-.22)
   arc (188.43:171.57:3 and 1.5) -- cycle;
 \draw[thin,densely dashed] (-2.968,.22) .. controls +(.5,.5) and +(-.5,.5) .. (-.716,.22)
   (-2.968,-.22) .. controls +(.5,.5) and +(-.5,.5) .. (-.716,-.22);
 \draw[line width=1.3pt,densely dashed] (-3,0) .. controls +(.5,.5) and +(-.5,.5) .. (-.8,0);
 \fill[black!18] (-2.968,.22) .. controls +(.5,-.5) and +(-.5,-.5) .. (-.716,.22)
   arc (153.5:206.5:.8 and .493) .. controls +(-.5,-.5) and +(.5,-.5) .. (-2.968,-.22)
   arc (188.43:171.57:3 and 1.5) -- cycle;
 \draw[thin] (-2.968,.22) .. controls +(.5,-.5) and +(-.5,-.5) .. (-.716,.22)
   (-2.968,-.22) .. controls +(.5,-.5) and +(-.5,-.5) .. (-.716,-.22);
 \draw[line width=1.3pt] (-3,0) .. controls +(.5,-.5) and +(-.5,-.5) .. (-.8,0);
 \draw (2.5,1.3) .. controls (1.7,1.36) and (.9,1.5) .. (0,1.5)
   arc (90:270:3 and 1.5) .. controls (.9,-1.5) and (1.7,-1.36) .. (2.5,-1.3);
 \draw (2.5,0) ellipse (.25 and 1.3);
 \draw[line width=1.8pt,black!45] (0,0) ellipse (.8 and .493);
 \foreach \x in {-3,-.8,.8} \node[figpt,inner sep=1.5pt] at (\x,0) {};
 \node at (-1.87,-.85) {$\alpha$};
 \node at (0,.76) {$\alpha'$};
 \node[right] at (2.75,0) {$d$};
 \draw[->] (3.45,0)--(4.45,0) node[midway,above] {$\pi$};
 \begin{scope}[xshift=7cm]
  \draw (0,0) ellipse (2.15 and 1.2);
  \draw[thin,fill=black!18] (-.85,0) ellipse (1 and .62);
  \draw[line width=1.8pt,black!45] (-.25,0)--(1.25,0);
  \draw[line width=1.3pt] (-1.45,0)--(-.25,0);
  \node at (-.85,.27) {$\bar\alpha$};
  \node at (.6,.27) {$\bar\alpha'$};
  \node at (1.78,1.05) {$c$};
  \foreach \x/\n in {-1.45/1,-.25/2,1.25/3}{
    \node[figpt,inner sep=1.5pt] at (\x,0) {};
    \node[below,inner ysep=1.2pt] at (\x,-.06) {$w_{\n}$};}
  \foreach \x/\y in {2.85/.65,3.45/-.4,3.85/.8,4.35/-.1,2.9/-.8} \node[figpt] at (\x,\y) {};
 \end{scope}
\end{tikzpicture}
\caption{The left side of $d$ in Figure~\ref{fig:surface}. On the right the circle $c$
encloses three of the eight branch points, joined by the arc $\bar\alpha$
and a second arc $\bar\alpha'$ (grey). On the left is the inverse image
of the disk bounded by $c$, a one-holed torus with boundary $d$. Its
marked points lie over $w_1,w_2,w_3$. The curve $\alpha$ over $\bar\alpha$
runs around the tube, with its dashed half behind. The curve $\alpha'$
over $\bar\alpha'$ runs around the hole (grey). They meet only at the
point over $w_2$. The annulus about $\alpha$, shaded darker in front, is the
inverse image of the shaded disk. The map $d\to c$ has degree two.}
\label{bg:fig-arc-circle}
\end{figure}

Figure~\ref{fig:surface} illustrates the two constructions for $g=3$.
Figure~\ref{bg:fig-arc-circle} shows the left side of $d$, with the
curves $\alpha$ and $\alpha'$ meeting once and the double cover $d\to c$.

For $z\in H_{\Z}$, denote by $\tau_z$ the symplectic transvection
defined by
\[
       \tau_z(y)=y+\pair{y}{z}z.
\]
If $b$ is a
symmetric simple closed curve, then the Dehn twist $T_b$ belongs
to $\Delta_g$ since $[\iota_g]T_b[\iota_g]^{-1}=T_{\iota_g(b)}=T_b$.
We choose the sign of twists so that
\[
       \rho_g(T_b)=\tau_{[b]} .
\]
The choice of orientation of $b$ is immaterial since
$\tau_{-z}=\tau_z$. In particular,
$T_\alpha$ acts by a nontrivial transvection, whereas $T_d$ belongs
to $\SI_g$ since $[d]=0$. Also $\theta_g(T_d)=T_c^2$. To see the
exponent, observe that a collar of $d$ covers a collar of $c$ with
degree two in the angular coordinate. Thus one turn upstairs gives
two turns downstairs.

\subsection{The braid group and the symplectic image}\label{bg:braid}
\begin{figure}[htbp]
\centering
\begin{tikzpicture}[x=.66cm,y=.66cm,scale=.82,font=\footnotesize,>=stealth]
 \fill[black!15] (4.7,.788) arc (90:270:.17 and .788)
   arc (-32.934:32.934:5.6 and 1.45) -- cycle;
 \draw[thick] (0,0) ellipse (5.6 and 1.45);
 \foreach \x in {-3.4,0,3.4} \draw[thick] (\x,0) ellipse (.55 and .3);
 \draw[very thick] (4.7,.788) arc (90:270:.17 and .788);
 \draw[very thick,densely dashed] (4.7,.788) arc (90:-90:.17 and .788);
 \foreach \x in {-5.6,-3.95,-2.85,-.55,.55,2.85,3.95,5.6} \node[figpt] at (\x,0) {};
 \node at (-1.7,.75) {$Y_3$};
 \node[above right] at (4.55,.7) {$\partial Y_3$};
 \draw[->] (0,-1.65)--(0,-2.4) node[midway,right] {$\pi$};
 \begin{scope}[shift={(0,-3.6)}]
  \fill[black!15] (4.7,.571) arc (90:270:.13 and .571)
    arc (-32.934:32.934:5.6 and 1.05) -- cycle;
  \draw[thick] (0,0) ellipse (5.6 and 1.05);
  \draw[very thick] (4.7,.571) arc (90:270:.13 and .571);
  \draw[very thick,densely dashed] (4.7,.571) arc (90:-90:.13 and .571);
  \node at (-1.7,.56) {$D_3$};
  \node[above right] at (4.55,.47) {$\partial D_3$};
  \foreach \x/\n in {-3.95/2,-2.85/3,-.55/4,.55/5,2.85/6,3.95/7}{
    \node[figpt] at (\x,0) {};
    \node[below] at (\x,.02) {$w_{\n}$};}
  \node[figpt] at (-5.6,0) {};
  \node[left] at (-5.64,0) {$w_1$};
  \node[figpt] at (5.6,0) {};
  \node[right] at (5.64,0) {$w_8$};
 \end{scope}
\end{tikzpicture}
\caption{The disk $D_g$ and its inverse image $Y_g$ for $g=3$, with the
surface drawn as in Figure~\ref{fig:surface}. The disk $D_3$ contains
$w_1,\ldots,w_7$, and $Y_3$ has genus three and one boundary circle. The
complementary disk (shaded) contains only $w_8$. Its inverse image is the
shaded disk above it, which caps $\partial Y_3$. The map
$\partial Y_3\to\partial D_3$ has degree two.}
\label{bg:fig-disk-cap}
\end{figure}
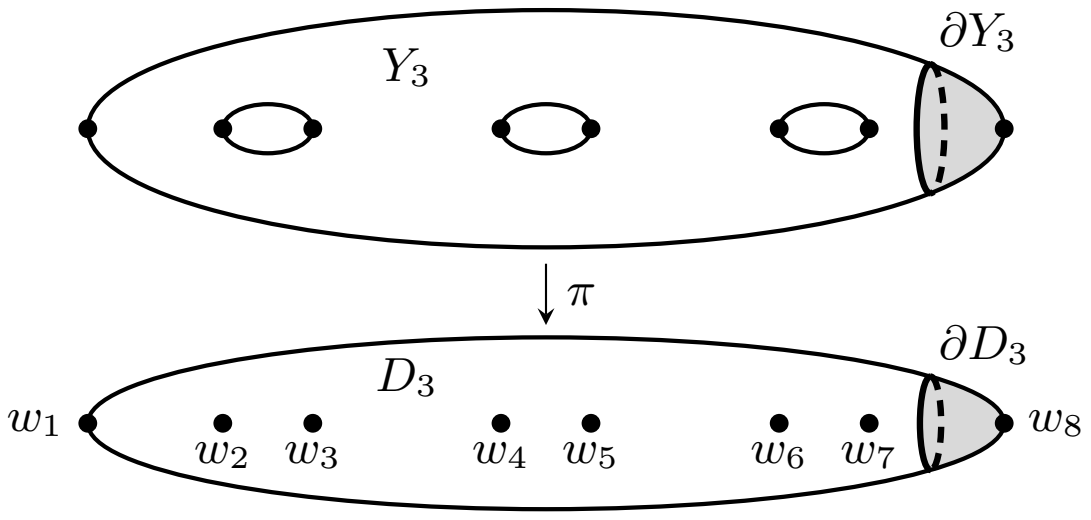

By lifting braids on $2g+1$ strands to $\Sigma_g$, we first show
that $\tau_z^2\in G_g$ for every $z\in H_{\Z}$. We then prove that
the classes of finitely many symmetric separating twists generate
$H_1(\SI_g;\Z)$ as a $\Z[G_g]$-module.
Choose a disk $D_g$ containing $2g+1$ points of $W_g$ and put
$Y_g=\pi^{-1}(D_g)$. The complementary disk downstairs contains a
single branch point, so its inverse image is a disk.
Figure~\ref{bg:fig-disk-cap} shows the case $g=3$. Capping the
single boundary component of $Y_g$ induces an isomorphism
$H_1(Y_g;\Z)\simeq H_{\Z}$, since the boundary class already vanishes
in $H_1(Y_g;\Z)$.

Regard $B_{2g+1}$ as the mapping class group of $D_g$ fixing its
boundary pointwise and preserving the branch set. By the classical
Birman--Hilden construction \cite[\S1]{gen}, each braid lifts uniquely
to a mapping class of $Y_g$ represented by a homeomorphism fixing
$\partial Y_g$ pointwise and commuting with $\iota_g$. Extending by
the identity over the cap gives the first homomorphism in
\[
 B_{2g+1}\xrightarrow{\ \ell_g\ }\Delta_g
                  \xrightarrow{\ \rho_g\ }\Sp(H_{\Z}).
\]
The action of $B_{2g+1}$ on $H_1(Y_g;\Z)$ induced by lifting braids
is the reduced Burau representation specialized at $t=-1$
\cite[\S2.1]{braid}. Under the identification
$H_1(Y_g;\Z)\simeq H_{\Z}$, this action is given by
$\rho_g\circ\ell_g$. For an odd number of strands, the reduced
and unreduced Burau representations at $t=-1$ have the same kernel,
as shown in Subsection~\ref{sec5:burau}. Thus, in the notation of
the introduction,
\[
  \mathrm{BI}_{2g+1}=\ker(\rho_g\circ\ell_g).
\]

We use A'Campo's
theorem \cite[Theorem~1]{acampo} in the pure braid formulation
of Brendle and Margalit \cite[Theorem~3.3(1)]{braid}. For $g\ge2$,
the pure braid subgroup of $B_{2g+1}$, consisting of the braids that
fix each branch point individually, has image
\[
  \Sp(H_{\Z})[2]=
  \ker\bigl(\Sp(H_{\Z})\longrightarrow\Sp(H_{\Z}/2H_{\Z})\bigr)
\]
under $\rho_g\circ\ell_g$.
In particular $G_g$ contains $\Sp(H_{\Z})[2]$. Since the
intersection pairing is alternating, we have $\pair{z}{z}=0$ and
hence $\pair{\tau_z(y)}{z}=\pair{y}{z}$. It follows that
\[
           \tau_z^2(y)=y+2\pair{y}{z}z.
\]
Thus $\tau_z^2$ acts trivially on $H_{\Z}/2H_{\Z}$, so
\[
           \tau_z^2\in\Sp(H_{\Z})[2]\subseteq G_g
\]
for every $z\in H_{\Z}$. This applies
also when $z$ is nonprimitive. Choose a pure braid
$\beta\in B_{2g+1}$ such that $\rho_g(\ell_g(\beta))=\tau_z^2$,
and put $f=\ell_g(\beta)$. By the definition of the $G_g$-action
in Subsection~\ref{bg:torelli}, we have
\[
   \tau_z^2\cdot[s]=[fsf^{-1}]\qquad(s\in\SI_g).
\]
This action is independent of the choice of $\beta$.

We next deduce finite generation over the group ring from the
braid version of the generating theorem of Brendle, Margalit,
and Putman.

\begin{lemma}\label{bg:twist-generators}
There are finitely many symmetric separating curves $d_1,\ldots,d_r$
such that
\[
                H_1(\SI_g;\Z)=\sum_{i=1}^r\Z[G_g]\,[T_{d_i}].
\]
\end{lemma}

\begin{proof}
The lift before capping identifies $\mathrm{BI}_{2g+1}$ with the hyperelliptic
Torelli group of $Y_g$ relative to its boundary
\cite[\S1, discussion of Theorem~C]{gen}. By Brendle and
Margalit \cite[Theorem~4.2]{push}, we therefore have
\[
  \mathrm{BI}_{2g+1}\simeq\SI_g\times\Z,
\]
where the infinite cyclic factor corresponds to the boundary twist
of $Y_g$, and $\ell_g|_{\mathrm{BI}_{2g+1}}$ is the projection
onto the first factor.

By \cite[Theorem~C]{gen}, $\mathrm{BI}_{2g+1}$ is generated by
squares of Dehn twists about circles in $D_g$ enclosing an odd number
of branch points. A circle enclosing a single branch point gives a
trivial twist. For each subset $S\subseteq W_g\cap D_g$ of odd
cardinality at least three, choose a circle $c_S$ in
the interior of $D_g$ enclosing precisely the points of $S$.
If $c$ is any other circle enclosing the same points,
then $\beta(c_S)=c$ for some pure braid $\beta\in B_{2g+1}$.
To see this, first choose an orientation-preserving homeomorphism
of $D_g$ fixing $\partial D_g$ pointwise and carrying $c_S$ to $c$.
Since the two circles enclose the same branch points, each branch
point and its image lie in the same component of $D_g\setminus c$.
We may therefore modify the homeomorphism in the interiors of these
components so that it fixes every branch point.

It follows that $\mathrm{BI}_{2g+1}$ is generated by the elements
$T_{\beta(c_S)}^2=\beta T_{c_S}^2\beta^{-1}$ as $S$ ranges over the
subsets above and $\beta$ over the pure braids. By the collar
calculation at the end of Subsection~\ref{bg:curves}, $T_{c_S}^2$ lifts to the Dehn twist about
$\pi^{-1}(c_S)$. When $S=W_g\cap D_g$, this is a boundary twist
on $Y_g$ and becomes trivial after capping.

Denote by $d_1,\ldots,d_r$ the symmetric separating curves
$\pi^{-1}(c_S)$ corresponding to subsets $S$ of odd cardinality
with $3\leq |S|\leq 2g-1$. Since $\ell_g$
maps $\mathrm{BI}_{2g+1}$ onto $\SI_g$, the conjugates
$\ell_g(\beta)T_{d_i}\ell_g(\beta)^{-1}$ generate $\SI_g$ as
$i$ and the pure braid $\beta$ vary. Their classes
\[
  [\ell_g(\beta)T_{d_i}\ell_g(\beta)^{-1}]
    =\rho_g(\ell_g(\beta))\cdot[T_{d_i}]
\]
therefore span $H_1(\SI_g;\Z)$ over $\Z$. Since
$\rho_g(\ell_g(\beta))\in G_g$, the assertion follows.
\end{proof}

For each $d_i$ it remains to control all the classes
$[T_{f(d_i)}]$ with $f\in\Delta_g$. We begin by fixing a symmetric
nonseparating curve disjoint from $d_i$ and studying its stabilizer.

\section{The cut stabilizer and point-pushing coinvariants}
\label{sec:point-pushing}

Assume from now on that $g\ge3$. Fix a symmetric nonseparating curve
$\alpha$ obtained by lifting an arc. As in Theorem~\ref{intro:local}, let
\[
  J=\Stab_{\SI_g}(\alpha)
  \qquad\text{and}\qquad
  K=\ker\bigl(J\longrightarrow\SI_{g-1}\bigr),
\]
where the homomorphism $J\to\SI_{g-1}$ is obtained by cutting
along $\alpha$, capping the two boundary circles, and forgetting
the cap centers. In
this section we prepare the proof of Theorem~\ref{intro:local}. We show
that the coinvariants $M=H_1(K;\Z)_J$ form a finitely generated
module over a Laurent polynomial ring in $2g-2$ variables. For every
field $\Bbbk$, we also compute the dimension of the cycle space
obtained by extending scalars to the fraction field of $\Bbbk[B]$.

The variables have a geometric
meaning. After we cut and cap, a point push traces two paths, one
for each cap center. When these paths are closed, the homology
class of either one determines the other. The class of the first
path will give a translation of a covering graph with fundamental
group $K$. We first identify the marked surface and the action of $J$
on it.

\subsection{Cutting and capping}\label{sec2:cut}

Write $\bar\alpha$ for the arc in the quotient sphere, so that
$\alpha=\pi^{-1}(\bar\alpha)$. Orient $\alpha$ and put
$v_\alpha=[\alpha]\in H_{\Z}$. Following Brendle and Margalit
\cite[\S6.2]{push}, let $\Delta_g(\vec\alpha)$ denote the stabilizer
in $\Delta_g$ of the oriented isotopy class of $\alpha$. Then
$J=\Delta_g(\vec\alpha)\cap\SI_g$. Indeed, an element of $J$ fixes $v_\alpha$,
and $v_\alpha\ne-v_\alpha$ since $v_\alpha$ is primitive by Subsection~\ref{bg:curves}. In
Section~\ref{sec:global} we shall also need elements of
$\Delta_g(\vec\alpha)$ outside $\SI_g$. They will be products of twists
about $\alpha$ and about curves disjoint from it.

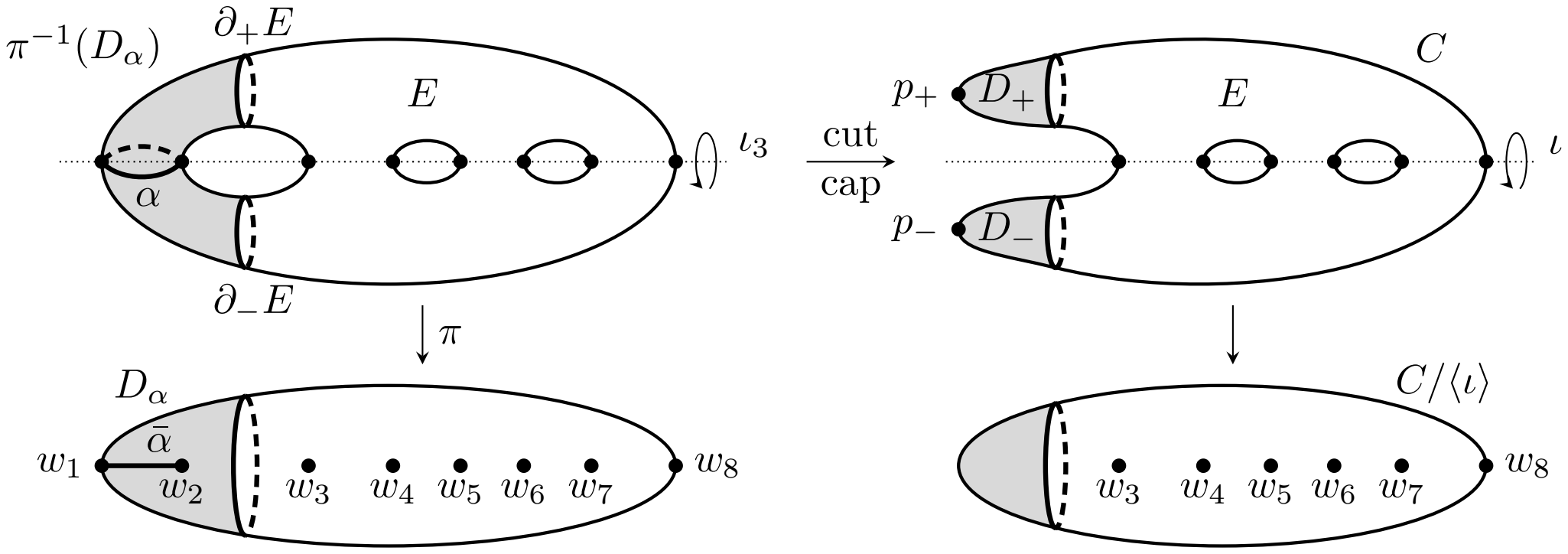
\begin{figure}[htbp]
\centering
\begin{tikzpicture}[x=.73cm,y=.73cm,font=\small,>=stealth]
 \fill[black!15] (-1.7,1.256) arc (120:240:3.4 and 1.45)
   arc (270:90:.1 and .418) arc (270:90:.75 and .42)
   arc (270:90:.1 and .418) -- cycle;
 \draw[densely dotted] (-3.9,0)--(4,0);
 \draw[->] (3.8,-.32) arc (-70:250:.12 and .34);
 \node[right] at (3.95,.2) {$\iota_3$};
 \draw[thick] (0,0) ellipse (3.4 and 1.45);
 \draw[thick] (-1.7,0) ellipse (.75 and .42);
 \foreach \x in {.45,2} \draw[thick] (\x,0) ellipse (.4 and .25);
 \draw[very thick] (-3.4,0) .. controls +(.2,-.24) and +(-.2,-.24) .. (-2.45,0);
 \draw[very thick,densely dashed] (-3.4,0) .. controls +(.2,.24) and +(-.2,.24) .. (-2.45,0);
 \node at (-2.85,-.42) {$\alpha$};
 \foreach \y in {1.256,-.42}{
   \draw[very thick] (-1.7,\y) arc (90:270:.1 and .418);
   \draw[very thick,densely dashed] (-1.7,\y) arc (90:-90:.1 and .418);}
 \node[above] at (-1.6,1.2) {$\partial_+E$};
 \node[below] at (-1.6,-1.27) {$\partial_-E$};
 \node[above left] at (-2.5,.92) {$\pi^{-1}(D_\alpha)$};
 \node at (.4,.82) {$E$};
 \foreach \x in {-3.4,-2.45,-.95,.05,.85,1.6,2.4,3.4} \node[figpt] at (\x,0) {};
 \draw[->] (.4,-1.7)--(.4,-2.4) node[midway,right] {$\pi$};
 \begin{scope}[shift={(0,-3.6)}]
  \fill[black!15] (-1.7,.823) arc (120:240:3.4 and .95)
    arc (270:90:.14 and .823) -- cycle;
  \draw[thick] (0,0) ellipse (3.4 and .95);
  \draw[very thick] (-1.7,.823) arc (90:270:.14 and .823);
  \draw[very thick,densely dashed] (-1.7,.823) arc (90:-90:.14 and .823);
  \draw[very thick] (-3.4,0)--(-2.45,0);
  \node[above] at (-2.72,-.02) {$\bar\alpha$};
  \node[above left] at (-2.4,.55) {$D_\alpha$};
  \node[figpt] at (-3.4,0) {};
  \node[left] at (-3.43,0) {$w_1$};
  \foreach \x/\n in {-2.45/2,-.95/3,.05/4,.85/5,1.6/6,2.4/7}{
    \node[figpt] at (\x,0) {};
    \node[below] at (\x,.02) {$w_{\n}$};}
  \node[figpt] at (3.4,0) {};
  \node[right] at (3.43,0) {$w_8$};
 \end{scope}
 \draw[->] (4.95,0)--(6,0) node[midway,above] {cut} node[midway,below] {cap};
 \begin{scope}[shift={(9.6,0)}]
  \draw[densely dotted] (-3,0)--(4,0);
  \draw[->] (3.8,-.32) arc (-70:250:.12 and .34);
  \node[right] at (3.95,.2) {$\iota$};
  \foreach \s in {1,-1}{
   \begin{scope}[yscale=\s]
    \fill[black!15] (-1.7,1.256) .. controls +(-.6,-.148) and +(0,.26) .. (-2.85,.8)
      .. controls +(0,-.24) and +(-.6,0) .. (-1.7,.42)
      arc (270:90:.1 and .418) -- cycle;
    \draw[thick] (-1.7,1.256) .. controls +(-.6,-.148) and +(0,.26) .. (-2.85,.8)
      .. controls +(0,-.24) and +(-.6,0) .. (-1.7,.42);
    \draw[very thick] (-1.7,1.256) arc (90:270:.1 and .418);
    \draw[very thick,densely dashed] (-1.7,1.256) arc (90:-90:.1 and .418);
   \end{scope}}
  \draw[thick] (-1.7,1.256) arc (120:-120:3.4 and 1.45);
  \draw[thick] (-1.7,.42) arc (90:-90:.75 and .42);
  \foreach \x in {.45,2} \draw[thick] (\x,0) ellipse (.4 and .25);
  \node at (-2.27,.82) {$D_+$};
  \node at (-2.27,-.82) {$D_-$};
  \node[figpt] at (-2.85,.8) {};
  \node[left] at (-2.88,.8) {$p_+$};
  \node[figpt] at (-2.85,-.8) {};
  \node[left] at (-2.88,-.8) {$p_-$};
  \node at (.4,.82) {$E$};
  \node at (2.75,1.35) {$C$};
  \foreach \x in {-.95,.05,.85,1.6,2.4,3.4} \node[figpt] at (\x,0) {};
  \draw[->] (.4,-1.7)--(.4,-2.4);
  \begin{scope}[shift={(0,-3.6)}]
   \fill[black!15] (-1.7,0.736) arc (129.20:230.80:3.125 and .95)
     arc (270:90:.12 and 0.736) -- cycle;
   \draw[thick] (.275,0) ellipse (3.125 and .95);
   \draw[very thick] (-1.7,0.736) arc (90:270:.12 and 0.736);
   \draw[very thick,densely dashed] (-1.7,0.736) arc (90:-90:.12 and 0.736);
   \foreach \x/\n in {-.95/3,.05/4,.85/5,1.6/6,2.4/7}{
     \node[figpt] at (\x,0) {};
     \node[below] at (\x,.02) {$w_{\n}$};}
   \node[figpt] at (3.4,0) {};
   \node[right] at (3.43,0) {$w_8$};
   \node at (2.9,.98) {$C/\langle\iota\rangle$};
  \end{scope}
 \end{scope}
\end{tikzpicture}
\caption{The surfaces $E$ and $C$ for $g=3$. On the left, the annulus over
$D_\alpha$ is shaded, and the rest of the surface is $E$, of genus two. On the
right, the disks $D_\pm$ with centers $p_\pm$ replace the annulus. The half
turns about the dotted axes exchange $\partial_+E$ with $\partial_-E$ and $D_+$
with $D_-$. The shaded disk in $C/\langle\iota\rangle$ is the common image of
$D_+$ and $D_-$. It contains no branch point, so $w_3,\ldots,w_8$ remain.}
\label{fig:capping}
\end{figure}

Let $D_\alpha$ be a small disk about $\bar\alpha$ containing no other
branch points, and let $E$ be the complement of the interior of
$\pi^{-1}(D_\alpha)$. The disk complementary to $D_\alpha$ contains $2g$
branch points. By the table in Subsection~\ref{bg:curves}, $E$ has
genus $g-1\ge2$ and two boundary circles $\partial_+E,\partial_-E$,
which $\iota_g$ exchanges. Cap them by disks $D_+,D_-$ with centers
$p_+,p_-$. The involution extends to an involution $\iota$ of the
resulting closed surface $C$ which exchanges the two disks. Its
quotient is a sphere with $2g$ branch points, so $\iota$ is
hyperelliptic. Put $P=\{p_+,p_-\}$.
Figure~\ref{fig:capping} shows the construction for $g=3$.

Write $\Delta(C)$ for the hyperelliptic mapping class group of $C$ and
$\Delta(C,P)$ for the mapping classes of the pair $(C,P)$ admitting
representatives commuting with $\iota$. Homeomorphisms and isotopies
of the pair preserve $P$ setwise. Put
\[
 \SI(C,P)=\ker\bigl(\Delta(C,P)\longrightarrow
        \Aut(H_1(C,P;\Z))\bigr).
\]
The exact sequence of $(C,P)$ gives
\[
 0\longrightarrow H_1(C;\Z)\longrightarrow H_1(C,P;\Z)
 \xrightarrow{\ \partial\ }\widetilde H_0(P;\Z)\longrightarrow0 .
\]
Indeed, since $P=\{p_+,p_-\}$ is discrete, $H_1(P;\Z)=0$ and
$H_0(P;\Z)$ is freely generated by $[p_+]$ and $[p_-]$. Since $C$
is connected, the homomorphism $H_0(P;\Z)\to H_0(C;\Z)$ sends both
generators to the same generator. Its kernel is the reduced zeroth
homology group
\[
  \widetilde H_0(P;\Z)=\Z([p_+]-[p_-]).
\]
Since $\SI(C,P)$ acts trivially on $H_1(C,P;\Z)$, the surjectivity
and equivariance of $\partial$ imply that every element of $\SI(C,P)$
fixes $[p_+]-[p_-]$.
It must fix both points individually, since interchanging them
negates the generator.

Brendle and Margalit \cite[\S6.2]{push} restrict an element of
$\Delta_g(\vec\alpha)$ to $E$ and collapse the circles $\partial_\pm E$
to marked points. For convenience, we cap the boundary circles by
disks with marked centers, so that homeomorphisms fixing $\partial E$
pointwise extend by the identity over the disks. The marked surface
obtained by collapsing each boundary circle of $E$ to a point is
identified with $(C,P)$ by an equivariant homeomorphism that is
the identity outside collars of $\partial_\pm E$.
On each collar, the homeomorphism identifies the disk obtained by
collapsing its boundary circle with the disk obtained by attaching
the capping disk along that circle, sending the collapsed point to
the center of the capping disk.

We include a proof of the following lemma to make explicit the
geometric construction of the cutting homomorphism, which we shall
use throughout this section and in Section~\ref{sec:global}.

\begin{lemma}[{\cite[Lemma~6.3 and Proposition~6.6]{push}}]\label{lem:marked-cut}
Restriction to $E$ defines a homomorphism
$\operatorname{Cut}_P\colon\Delta_g(\vec\alpha)\to\Delta(C,P)$ whose
kernel is generated by $T_\alpha$. It maps $J$ isomorphically onto
$\SI(C,P)$.
\end{lemma}

\begin{proof}
We first construct $\operatorname{Cut}_P$ and identify it with the
restriction of the cutting homomorphism of Farb and Margalit
\cite[Proposition~3.20]{primer}. We then determine the image of $J$
from the action on homology.

Let $f\in\Delta_g(\vec\alpha)$. We first find a representative of $f$
which commutes with $\iota_g$ and fixes both circles $\partial_\pm E$
pointwise. A collar of $\partial D_\alpha$ lifts to two collars, each
mapping to it with degree one. The lift of $T_{\partial D_\alpha}$
supported on these collars is the product of two twists about curves
parallel to $\alpha$. Thus $\theta_g(T_\alpha^2)=T_{\partial D_\alpha}$.
Since $f$ preserves the isotopy class of $\alpha$, it commutes with
$T_\alpha$. Thus, by the conjugation formula for Dehn twists
\cite[Fact~3.7]{primer}, we have
\[
\begin{aligned}
 T_{\theta_g(f)(\partial D_\alpha)}
   &=\theta_g(f)\,T_{\partial D_\alpha}\,\theta_g(f)^{-1}\\
   &=\theta_g(fT_\alpha^2f^{-1})\\
   &=\theta_g(T_\alpha^2)\\
   &=T_{\partial D_\alpha}.
\end{aligned}
\]
By \cite[Fact~3.6]{primer} the equality of twists implies that
$\theta_g(f)$ preserves the isotopy class of $\partial D_\alpha$. The
sides of $\partial D_\alpha$ contain $2$ and
$2g$ branch points, so $\theta_g(f)$ preserves each of them. Choose a
representative of $\theta_g(f)$ which is the identity on
$\partial D_\alpha$. Its lift fixing $\partial_+E$ pointwise also fixes
$\partial_-E$ pointwise, since it commutes with $\iota_g$, which
exchanges the two boundary circles. This lift fixes
$v_\alpha$, which is the class of $\partial_+E$ with a suitable orientation. By
\eqref{bg:BH} the only other lift differs by $\iota_g$ and takes $v_\alpha$ to
$-v_\alpha$. Hence the first lift represents $f$. We denote it by $\widetilde f$.

Let $\widehat f\colon C\to C$ be the homeomorphism obtained by extending
$\widetilde f|_E$ by the identity over the capping disks $D_+$ and $D_-$.
Since $\widehat f$ commutes with the hyperelliptic involution $\iota$
of $C$, we define
\[
  \operatorname{Cut}_P(f)\coloneqq[\widehat f]\in\Delta(C,P).
\]
To see that it
depends only on $f$, extend $\widetilde f|_E$ also by the identity over
$\pi^{-1}(D_\alpha)$. The result fixes $\alpha$ pointwise and differs from
$\widetilde f$ by a map supported on this annulus, hence by a power of
$T_\alpha$. Now both $\Sigma_g\setminus\alpha$ and $C\setminus P$ are
obtained from $E$ by adding an open collar to each boundary circle.
Cutting along $\alpha$ induces a well-defined homomorphism on the
stabilizer of $\alpha$ whose kernel is generated by $T_\alpha$
\cite[Proposition~3.20]{primer}. Thus $f$ and the class of the extension
by the identity over $\pi^{-1}(D_\alpha)$ have the same image
under the cutting homomorphism. Under the identification
$\Sigma_g\setminus\alpha\cong C\setminus P$, the extension over the annulus and
$\widehat f$ agree on $E$ and are both the identity on the open
collars. Hence the cutting homomorphism sends $f$ to $[\widehat f]$. This proves the first assertion.

The twist $T_\alpha$ acts on $H_{\Z}$ by the transvection
$\tau_{v_\alpha}$, which has infinite order. Since $J\subseteq\SI_g$
acts trivially on $H_{\Z}$, we have
\[
  \ker(\operatorname{Cut}_P|_J)
    =J\cap\langle T_\alpha\rangle=\{1\}.
\]
Thus $\operatorname{Cut}_P$ is injective on $J$. To find the image, consider
the following isomorphisms.
\[
\begin{aligned}
 H_{\Z}/\Z v_\alpha
   &\simeq H_1(\Sigma_g,\pi^{-1}(D_\alpha);\Z)\\
   &\simeq H_1(E,\partial E;\Z)\\
   &\simeq H_1(C,D_+\cup D_-;\Z)\\
   &\simeq H_1(C,P;\Z).
\end{aligned}
\]
The first isomorphism follows from the exact sequence of the pair
$(\Sigma_g,\pi^{-1}(D_\alpha))$. The second and third isomorphisms
follow from excision and homotopy invariance. Indeed, excising a
smaller open annulus around $\alpha$ from $\pi^{-1}(D_\alpha)$, or
a smaller open disk from each of $D_+$ and $D_-$, leaves collars of
$\partial E$. In either case, the resulting pair deformation retracts
onto $(E,\partial E)$.
The last isomorphism follows from the exact sequences of
the two pairs, since the inclusion $P\hookrightarrow D_+\cup D_-$ is
a homotopy equivalence.
Under these isomorphisms, the action of $f$ on $H_{\Z}/\Z v_\alpha$
corresponds to the action of $\operatorname{Cut}_P(f)$ on
$H_1(C,P;\Z)$, since both actions are induced on
$H_1(E,\partial E;\Z)$ by the same homeomorphism
$\widetilde f|_E=\widehat f|_E$.
In particular $\operatorname{Cut}_P(J)\subseteq\SI(C,P)$.

Conversely, let $f_C\in\SI(C,P)$, and choose a representative $\widetilde f_C$ of
$f_C$ which commutes with $\iota$. Since $f_C$ acts trivially on
$\widetilde H_0(P;\Z)$, as observed above, $\widetilde f_C$ fixes
both points of $P$ individually. The quotient sphere
$C/\langle\iota\rangle$ has $2g$ branch points and one additional
marked point, the common image of $p_+$ and $p_-$. The homeomorphism
of the quotient sphere induced by $\widetilde f_C$ fixes this point.
Since the mapping class obtained by forgetting $P$ belongs
to the hyperelliptic Torelli group of $C$, the induced homeomorphism
also fixes every branch point \cite[Lemma~4.1]{push}. The disks $D_+$
and $D_-$ project to a single disk containing only the additional
marked point. Extending boundary-fixing homeomorphisms of the
complementary disk by the identity over this disk defines a surjective
capping homomorphism \cite[Proposition~3.19]{primer}. Thus we may
isotope the induced homeomorphism relative to all the marked points
so that it fixes this disk pointwise. Lift
this isotopy starting at $\widetilde f_C$. Each lifted homeomorphism
commutes with $\iota$, as $\iota$ is the unique nontrivial deck
transformation. Since the lifted isotopy starts at $\widetilde f_C$
and preserves the discrete fiber $P$, it fixes both points of $P$
throughout. The final map therefore still represents $f_C$, and it is the
identity on $D_+\cup D_-$. Extending its restriction to $E$ by the
identity over $\pi^{-1}(D_\alpha)$, we obtain $f\in\Delta_g(\vec\alpha)$
with $\operatorname{Cut}_P(f)=f_C$. It fixes $v_\alpha$ and acts trivially on
$H_{\Z}/\Z v_\alpha$. Choose $y_0\in H_{\Z}$ with $\pair{y_0}{v_\alpha}=1$ and write
$f_*(y_0)=y_0+kv_\alpha$. For any $y\in H_{\Z}$ we have $f_*(y)=y+jv_\alpha$ with $j\in\Z$.
Since $f_*$ preserves the intersection pairing, we have
\[
\begin{aligned}
\pair{y}{y_0}
&=\pair{f_*(y)}{f_*(y_0)}\\
&=\pair{y}{y_0}+k\pair{y}{v_\alpha}-j.
\end{aligned}
\]
Hence $j=k\pair{y}{v_\alpha}$. Thus $f_*=\tau_{v_\alpha}^k$ on $H_{\Z}$. The element
$fT_\alpha^{-k}$ therefore belongs to $J$, and its image is $f_C$.
\end{proof}

Put $\operatorname{Cut}=\operatorname{For}_P\circ\operatorname{Cut}_P$,
where $\operatorname{For}_P\colon\Delta(C,P)\to\Delta(C)$ forgets both
marks. The condition $\operatorname{Cut}(f)=1$ allows an isotopy moving
the two centers, whereas $\operatorname{Cut}_P(f)=1$ requires an
isotopy preserving $P$ throughout. We shall use this distinction in
Lemma~\ref{lem:four}.

We now identify $J$ with $\SI(C,P)$ by $\operatorname{Cut}_P|_J$, and
write $\SI_{g-1}$ for the hyperelliptic Torelli group of $(C,\iota)$. Then
$K=\ker(\operatorname{Cut}|_J)$. Since $P$ is a pair of distinct points
interchanged
by $\iota$, the forgetful map is the one in Brendle and Margalit
\cite[Theorem~1.2]{push}, applied in genus $g-1$. Thus
\begin{equation}\label{eq:cut-stabilizer-sequence}
 1\longrightarrow K\longrightarrow J
   \xrightarrow{\ \operatorname{Cut}\ }\SI_{g-1}\longrightarrow1
\end{equation}
is split exact and $K$ is free of countably infinite rank. Note that
$J=\Delta_g(\vec\alpha)\cap\SI_g$ is normal in $\Delta_g(\vec\alpha)$.

We now see what $\operatorname{Cut}$ does to a separating twist. Let $d$
be an essential symmetric separating curve disjoint from $\alpha$. Then
$T_d$ fixes $\alpha$ and acts trivially on $H_{\Z}$, so $T_d\in J$. After
an isotopy $d$ lies in $E$, and hence on $C$. By the construction of
$\operatorname{Cut}_P$, the classes $\operatorname{Cut}_P(T_d)$ and
$\operatorname{Cut}(T_d)$ are the twists about $d$ in $(C,P)$ and in $C$.
Let $k$ be the genus of the side of $d$ containing $\alpha$. Cutting
this side along $\alpha$ and capping gives a surface of genus $k-1$ which
is bounded by $d$ and contains both points of $P$.

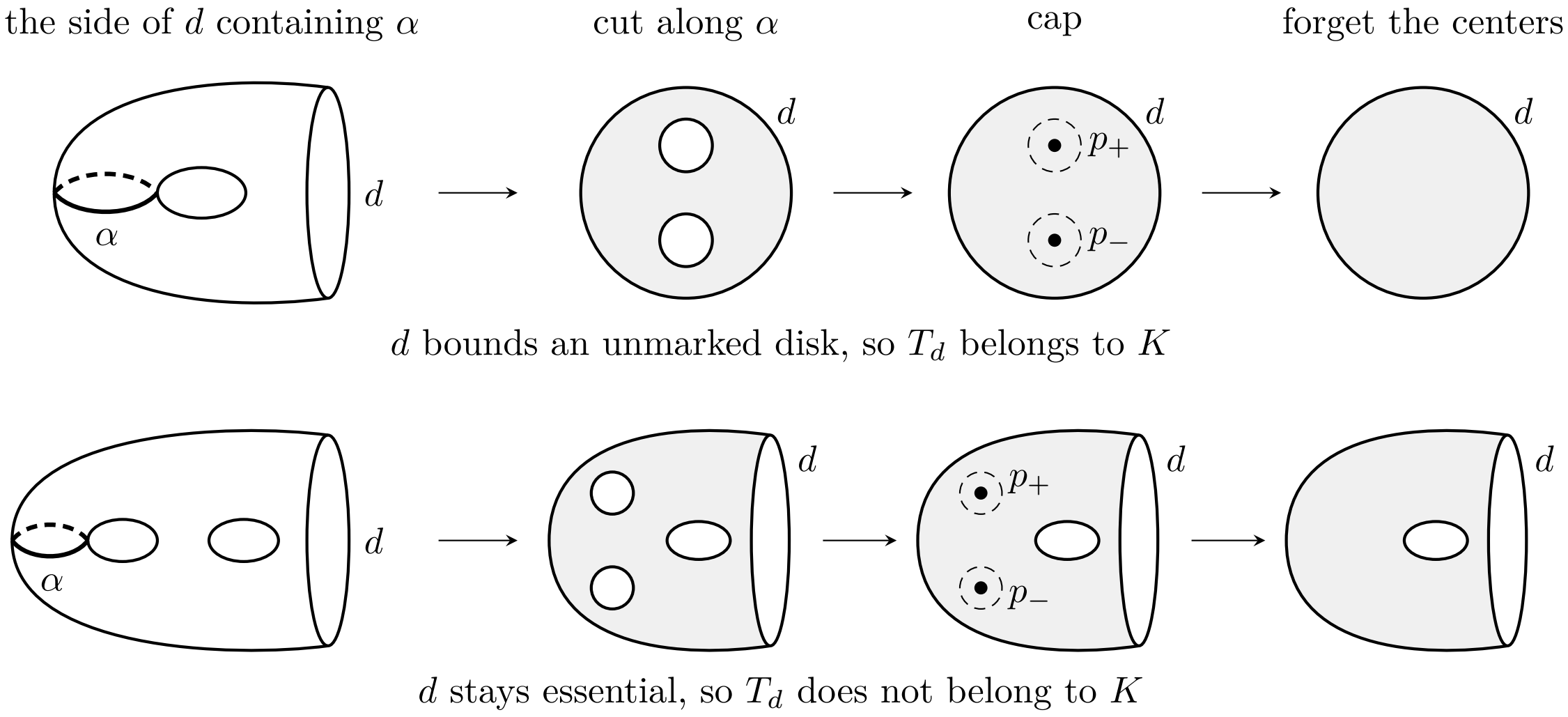
\begin{figure}[htbp]
\centering
\begin{tikzpicture}[x=1cm,y=1cm,thick,font=\small,>=stealth]
 \node at (-.2,1.6) {the side of $d$ containing $\alpha$};
 \node at (4.3,1.6) {cut along $\alpha$};
 \node at (7.8,1.6) {cap};
 \node at (11.3,1.6) {forget the centers};
 \draw (.9,1) .. controls (-.2,1.15) and (-1.7,.95) .. (-1.7,0)
      .. controls (-1.7,-.95) and (-.2,-1.15) .. (.9,-1);
 \draw (.9,0) ellipse (.2 and 1);
 \draw (-.3,0) ellipse (.42 and .24);
 \draw[very thick] (-1.7,0) .. controls +(.2,-.24) and +(-.2,-.24) .. (-.72,0);
 \draw[very thick,densely dashed] (-1.7,0) .. controls +(.2,.24) and +(-.2,.24) .. (-.72,0);
 \node at (-1.2,-.42) {$\alpha$};
 \node[right] at (1.1,0) {$d$};
 \foreach \x/\k in {4.3/1,7.8/2,11.3/3}{
  \begin{scope}[xshift=\x cm]
   \draw[fill=black!6] (0,0) circle (1);
   \node at (.95,.78) {$d$};
   \ifnum\k=1
    \draw[fill=white] (0,.45) circle (.25) (0,-.45) circle (.25);
   \fi
   \ifnum\k=2
    \draw[thin,densely dashed] (0,.45) circle (.25) (0,-.45) circle (.25);
    \node[figpt] at (0,.45) {}; \node[figpt] at (0,-.45) {};
    \node at (.53,.45) {$p_+$}; \node at (.53,-.45) {$p_-$};
   \fi
  \end{scope}}
 \foreach \x in {1.95,5.7,9.2} \draw[thin,->] (\x,0)--(\x+.75,0);
 \node at (5.2,-1.45) {$d$ bounds an unmarked disk, so $T_d$ belongs to $K$};
 \begin{scope}[yshift=-3.3cm]
  \draw (.9,1) .. controls (0,1.12) and (-2.1,1.05) .. (-2.1,0)
       .. controls (-2.1,-1.05) and (0,-1.12) .. (.9,-1);
  \draw (.9,0) ellipse (.2 and 1);
  \draw (-1.05,0) ellipse (.33 and .2) (.1,0) ellipse (.33 and .2);
  \draw[very thick] (-2.1,0) .. controls +(.15,-.2) and +(-.15,-.2) .. (-1.38,0);
  \draw[very thick,densely dashed] (-2.1,0) .. controls +(.15,.2) and +(-.15,.2) .. (-1.38,0);
  \node at (-1.72,-.4) {$\alpha$};
  \node[right] at (1.1,0) {$d$};
  \foreach \x/\k in {4.3/1,7.8/2,11.3/3}{
   \begin{scope}[xshift=\x cm]
    \draw[fill=black!6] (.8,1) .. controls (0,1.12) and (-1.3,1.05) .. (-1.3,0)
         .. controls (-1.3,-1.05) and (0,-1.12) .. (.8,-1);
    \draw[fill=white] (.8,0) ellipse (.18 and 1);
    \draw[fill=white] (.12,0) ellipse (.3 and .18);
    \node at (1.15,.78) {$d$};
    \ifnum\k=1
     \draw[fill=white] (-.7,.45) circle (.2) (-.7,-.45) circle (.2);
    \fi
    \ifnum\k=2
     \draw[thin,densely dashed] (-.7,.45) circle (.2) (-.7,-.45) circle (.2);
     \node[figpt] at (-.7,.45) {}; \node[figpt] at (-.7,-.45) {};
     \node at (-.23,.55) {$p_+$}; \node at (-.23,-.55) {$p_-$};
    \fi
   \end{scope}}
  \draw[thin,->] (1.95,0)--(2.7,0);
  \draw[thin,->] (5.6,0)--(6.3,0);
  \draw[thin,->] (9.1,0)--(9.8,0);
  \node at (5.2,-1.45) {$d$ stays essential, so $T_d$ does not belong to $K$};
 \end{scope}
\end{tikzpicture}
\caption{Cutting along $\alpha$, capping, and forgetting the centers
$p_+,p_-$. Above, the side of $d$ containing $\alpha$ is a one-holed
torus. Below, it has genus two. The last two columns show the effects of
$\operatorname{Cut}_P$ and $\operatorname{Cut}$.}
\label{fig:cut-cap}
\end{figure}

Suppose first that $k=1$, as in the upper row of
Figure~\ref{fig:cut-cap}. Then $d$ bounds a disk in $C$. The twist
$\operatorname{Cut}_P(T_d)$ is nontrivial, since the disk contains both
$p_+$ and $p_-$. Once we forget these points, $d$ bounds an unmarked
disk. Thus $\operatorname{Cut}(T_d)=1$ and $T_d\in K$.

When $g=3$, the case $k=1$ suffices for all symmetric separating
twists. Indeed,
one side of $d$ has genus one, and by Subsection~\ref{bg:curves} it is
the inverse image of a disk containing three branch points.
Choose an arc $\bar\alpha$ in this disk joining two of
the three branch points and avoiding the third. In
Figure~\ref{fig:surface} it joins $w_1$ and $w_2$. Then
$T_d\in K$ for this choice of $\alpha$, as in Brendle,
Childers, and Margalit \cite[\S5]{bcm}. The choice depends on $d$.

Suppose now that $k\ge2$. The lower row of Figure~\ref{fig:cut-cap}
shows the case $k=2$. The curve $d$ separates $C$ into surfaces of the
positive genera $k-1$ and $g-k$. It is therefore still essential in $C$,
so that $\operatorname{Cut}(T_d)\ne1$ and $T_d\notin K$. However, let
$f\in\Delta_g(\vec\alpha)$ with $\operatorname{Cut}(f)=1$ and let
$n\in\Z$. Since $J$ is normal in $\Delta_g(\vec\alpha)$, the twist
$T_{f^n(d)}=f^nT_df^{-n}$ belongs to $J$. It has the same image under
$\operatorname{Cut}$ as $T_d$, so that $T_{f^n(d)}T_d^{-1}\in K$. We use
this comparison in Section~\ref{sec:global}, where
Lemma~\ref{lem:orbit-difference} states it for an arbitrary element of
$J$.

\subsection{The two paths traced during a symmetric point push}\label{sec2:tracks}

We next describe $K$ as a subgroup of a free group of finite rank. Let $q\colon C\to S^2=C/\langle\iota\rangle$ be the quotient map,
$W$ its set of $2g$ branch points, $\widetilde W=q^{-1}(W)$, and
$p=q(p_+)=q(p_-)$. A point push on the sphere moves the ordinary
point $p$ around a loop in $S^2\setminus W$. Its lift moves both
members of $P$. We shall determine when the resulting mapping
class acts trivially on relative homology.

Put $F=\pi_1(S^2\setminus W,p)$. The symmetric Birman exact
sequence of Brendle and Margalit \cite[Theorem~3.2]{push} identifies
$F$ with the kernel of $\operatorname{For}_P$. Together with
\eqref{eq:cut-stabilizer-sequence} it gives the following diagram
with exact rows.
\[
\begin{tikzcd}[column sep=large,row sep=large]
 1 \arrow[r] & K \arrow[r,hook] \arrow[d,hook] &
 J \arrow[r,two heads,"\operatorname{Cut}"] \arrow[d,hook,"\operatorname{Cut}_P"'] &
 \SI_{g-1} \arrow[r] \arrow[d,hook] & 1 \\
 1 \arrow[r] & F \arrow[r,hook,"\operatorname{Push}"'] &
 \Delta(C,P) \arrow[r,two heads,"\operatorname{For}_P"'] & \Delta(C) \arrow[r] & 1 .
\end{tikzcd}
\]
The right square commutes by the definition of $\operatorname{Cut}$. The left
vertical map takes $k$ to the unique element of $F$ whose push is
$\operatorname{Cut}_P(k)$.
Thus $K=F\cap J$ inside $\Delta(C,P)$, using the indicated injections.

To describe the lower injection, take an isotopy of the sphere
fixing $W$ and moving $p$ along a based loop. Lift the isotopy
starting at the identity. The endpoint preserves $P$ and becomes
isotopic to the identity upon forgetting $P$. It is the unique lift
of the given point-pushing class with this property. Indeed, by
\cite[Theorem~2.3]{push} the other lift differs by $[\iota]$, whose
image under $\operatorname{For}_P$ acts as $-1$ on $H_1(C;\Z)$.

We multiply based loops by traversing them from left to right and
compose mapping classes as maps. We write $\operatorname{Push}(w)$
for the endpoint class obtained by moving $p$ along $w^{-1}$.
With this convention
\[
 \operatorname{Push}(uv)=\operatorname{Push}(u)\operatorname{Push}(v).
\]
Indeed, since $(uv)^{-1}=v^{-1}u^{-1}$, we first push $p$ along
$v^{-1}$ and then along $u^{-1}$. Thus $\operatorname{Push}(v)$
acts first, followed by $\operatorname{Push}(u)$. We identify $F$ with its image
under $\operatorname{Push}$ and orient each path in the direction
of motion of the corresponding marked point.

For $\operatorname{Push}(w)$, the path traced by $p_+$ during the lifted
isotopy is the lift of $w^{-1}$ starting at $p_+$. It closes precisely
when $w$ lies in
\[
 F^+:=q_*\pi_1(C\setminus\widetilde W,p_+).
\]
This is the kernel of the homomorphism $F\to\{\pm1\}$ which takes every
meridian to $-1$, and it is the subgroup of pushes fixing both points.
In particular $K\subset F^+$, since every member of $J$ fixes both
points.
For $w\in F^+$, the paths traced by $p_+$ and $p_-$ are the two
lifts of $w^{-1}$ to $C$. Both are closed, and $\iota$ interchanges
them. Their homology classes in $C$ are therefore opposite.

We now identify $F^+/K$ with $H_1(C;\Z)$ by assigning to each
$w\in F^+$ the homology class of the path traced by $p_+$. To determine
which pushes lie in $K$, we first compute their action on relative
homology.

Following Brendle and Margalit \cite[Lemmas~4.4--4.5]{push}, we use
an arc $\delta$ joining the two marked points. To fix the sign, we
orient $\delta$ from $p_-$ to $p_+$, so that
$\partial[\delta]=[p_+]-[p_-]$. A push $f\in F^+$ fixes
$H_1(C;\Z)$, since it becomes isotopic to the identity on forgetting
$P$. As $[\delta]$ generates the quotient by $H_1(C;\Z)$, it suffices to
compute $f_*[\delta]-[\delta]$.

\begin{figure}[!ht]
\centering
\begin{tikzpicture}[x=1cm,y=1cm,thick,font=\small,>=stealth]
 \draw[figarrow=.13,figarrow=.63] (-1.3,0) arc (180:-180:1.3 and 1.1);
 \node[figpt,label=left:$p$] at (-1.3,0) {};
 \node[figpt] at (-.25,0) {}; \node[figpt] at (.6,0) {};
 \node at (.2,1.38) {$w^{-1}$};
 \node at (0,-2.2) {on the sphere};
 \begin{scope}[xshift=4.5cm]
  \draw (-1.2,1)--(-1.2,-1) (1.2,1)--(1.2,-1);
  \draw (0,1) ellipse (1.2 and .3);
  \draw (-1.2,-1) arc (180:360:1.2 and .3);
  \draw[densely dashed] (-1.2,-1) arc (180:0:1.2 and .3);
  \draw[very thick,figarrow=.3] (0,-1.3)--(0,.7);
  \node[figpt] at (0,.7) {}; \node[figpt] at (0,-1.3) {}; \node[figopen] at (0,-.3) {};
  \node[left] at (0,.45) {$p_+$};
  \node[below right,inner sep=2pt] at (0,-1.3) {$p_-$};
  \node[right=1pt] at (0,-.52) {$\delta$};
  \draw[->] (.15,.5) .. controls (.5,.53) .. (.95,.66);
  \node at (.72,.3) {$\gamma$};
  \draw[->] (-.15,-1.5) .. controls (-.5,-1.48) .. (-.95,-1.36);
  \node at (-.72,-1.74) {$\iota\gamma$};
  \node at (0,-2.2) {on $C$};
 \end{scope}
 \foreach \x/\k in {7.6/1,11.1/2}{
 \begin{scope}[xshift=\x cm,yshift=-1cm]
  \draw (0,0)--(2.4,0) (0,2)--(2.4,2);
  \draw[thin,densely dashed,figarrow=.8] (0,0)--(0,2);
  \draw[thin,densely dashed,figarrow=.8] (2.4,0)--(2.4,2);
  \ifnum\k=1
   \draw[very thick,figarrow=.3] (1.2,0)--(1.2,2);
   \node[right] at (1.2,.55) {$\delta$};
   \draw[->] (1.4,2.2)--(2.1,2.2) node[midway,above] {$\gamma$};
   \draw[->] (1,-.2)--(.3,-.2) node[midway,below] {$\iota\gamma$};
   \node at (1.2,-1.2) {before the push};
  \else
   \draw[very thick,figarrow=.6] (1.2,0)--(2.4,.5);
   \draw[very thick,figarrow=.3] (0,.5)--(2.4,1.5);
   \draw[very thick,figarrow=.6] (0,1.5)--(1.2,2);
   \node at (1.75,.7) {$f(\delta)$};
   \node at (1.2,-1.2) {after the push};
  \fi
  \node[figpt] at (1.2,0) {}; \node[figpt] at (1.2,2) {};
  \node[figopen] at (0,1) {}; \node[figopen] at (1.2,1) {}; \node[figopen] at (2.4,1) {};
  \node[below right,inner sep=2pt] at (1.2,0) {$p_-$};
  \node[above left,inner sep=2pt] at (1.2,2) {$p_+$};
 \end{scope}}
\end{tikzpicture}
\caption{The disk bounded by $w$ lifts to an annulus. Under
$f=\operatorname{Push}(w)$, $p_+$ and $p_-$ trace its boundary circles
once in opposite directions, giving $[\gamma]-[\iota\gamma]=2[\gamma]$.
Open circles mark the two ramification points. Only one is visible in
the second panel. In each rectangle the vertical sides are identified.}
\label{fig:two-tracks}
\end{figure}
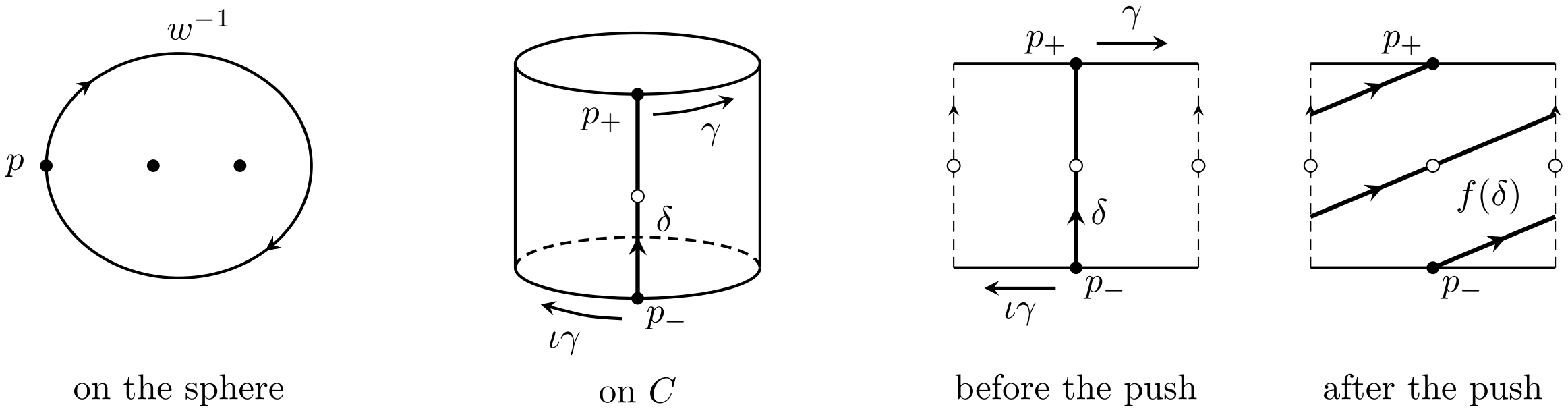

Let $\gamma$ be the path traced by $p_+$ during the lifted isotopy.
By equivariance, the path traced by $p_-$ is $\iota\gamma$. The square
swept out by $\delta$ is represented by the following diagram. The vertical
arrows are oriented in the direction of the isotopy.
\[
\begin{tikzcd}[row sep=2.5em,column sep=5.4em]
 p_- \arrow[r,"f(\delta)"] & p_+\\
 p_- \arrow[u,"\iota\gamma"] \arrow[r,"\delta"'] & p_+ \arrow[u,"\gamma"']
\end{tikzcd}
\]
Reading the boundary counterclockwise from the lower left corner gives
$\delta+\gamma-f(\delta)-\iota\gamma$. Passing to homology gives
\begin{equation}\label{eq:two-point-shear}
       f_*[\delta]-[\delta]=[\gamma]-[\iota\gamma]=2[\gamma]
         \quad\text{in } H_1(C;\Z)\subset H_1(C,P;\Z).
\end{equation}
Figure~\ref{fig:two-tracks} shows the case of a loop about two branch
points.

Equation~\eqref{eq:two-point-shear} expresses the action on relative
homology in terms of the path traced by $p_+$. For $w\in F^+$, let
$\gamma$ be the lift of $w^{-1}$ starting at $p_+$. We define the
\emph{tracing homomorphism associated with $p_+$} by
\[
  \mathrm{tr}_+(w)=[\gamma].
\]

\FloatBarrier
\begin{lemma}\label{lem:geometric-quotient}
The homomorphism
\[
  \mathrm{tr}_+\colon F^+\longrightarrow H_1(C;\Z)
\]
is surjective with kernel $K$. In particular, it induces an isomorphism
\[
  F^+/K\xrightarrow{\sim} H_1(C;\Z).
\]
\end{lemma}

\begin{proof}
The map $\mathrm{tr}_+$ is well defined since any two based loops
representing $w^{-1}$ lift to homotopic loops based at $p_+$ and
hence determine the same class in $H_1(C;\Z)$. For $u,v\in F^+$, the lift of $v^{-1}$ ends at
$p_+$, where the lift of $u^{-1}$ begins. Thus
\[
  \mathrm{tr}_+(uv)
  =\mathrm{tr}_+(v)+\mathrm{tr}_+(u)
  =\mathrm{tr}_+(u)+\mathrm{tr}_+(v),
\]
so
$\mathrm{tr}_+$ is a homomorphism. Every class in $H_1(C;\Z)$
has a representative loop $\gamma$ based at $p_+$ and avoiding
$\widetilde W$. Taking $w=(q\circ\gamma)^{-1}$ proves surjectivity.

Point pushes act trivially on $H_1(C;\Z)$ since they become isotopic
to the identity on forgetting $P$. As $\partial[\delta]$ generates
$\widetilde H_0(P;\Z)$, the exact sequence of $(C,P)$ shows that it
suffices to check whether a push fixes $[\delta]$. Since $K=F\cap J$
and $J=\SI(C,P)$, \eqref{eq:two-point-shear} gives, for $w\in F^+$,
\[
\begin{aligned}
w\in K
&\iff \operatorname{Push}(w)_*[\delta]=[\delta]\\
&\iff 2\mathrm{tr}_+(w)=0\\
&\iff \mathrm{tr}_+(w)=0,
\end{aligned}
\]
where the last equivalence follows from the torsion-freeness of
$H_1(C;\Z)$. Thus $K=\ker(\mathrm{tr}_+)$.
\end{proof}

To compute the braid action under this identification, we need to
know how $\mathrm{tr}_+$ behaves under conjugation. Let $f\in F^+$
and let $u\in\Delta(C,P)$ fix both points of $P$. We also write $u$
for a representative commuting with $\iota$. Let $\gamma(t)=f_t(p_+)$
be the path traced by $p_+$ during the pushing isotopy $f_t$ for $f$,
so $\mathrm{tr}_+(f)=[\gamma]$. The conjugate isotopy satisfies
$(uf_tu^{-1})(p_+)=u(\gamma(t))$. Thus
\[
 \mathrm{tr}_+(ufu^{-1})=[u(\gamma)]=u_*[\gamma]=u_*\,\mathrm{tr}_+(f).
\]

\subsection{Meridian coordinates and the deck group}\label{sec2:meridian-coordinates}

By Lemma~\ref{lem:geometric-quotient}, the tracing homomorphism
$\mathrm{tr}_+$ induces an isomorphism
\[
 F^+/K\xrightarrow{\sim}H_1(C;\Z).
\]
For the computations in Sections~\ref{sec:deck-relations}
and~\ref{sec:support}, we need to determine the image of an element
of $F^+$ in this quotient directly from its expression as a word
in the meridians. To this end, we recall the homomorphism $\epsilon$
of Brendle and Margalit \cite[\S4.2]{push} and compare it with
$\mathrm{tr}_+$.

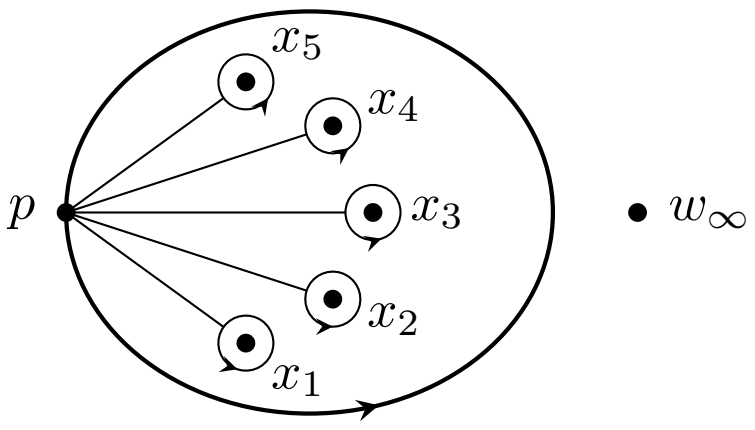
\begin{figure}[htbp]
\centering
\begin{tikzpicture}[x=.7cm,y=.7cm,font=\small,>=stealth]
 \coordinate (base) at (-2.3,0);
 \draw[thick,figarrow=.3] (base) arc (180:540:2.3 and 1.9);
 \foreach \a/\r/\n in {-36/2.1/1,-18/2.65/2,0/2.9/3,18/2.65/4,36/2.1/5}{
   \draw (base)--++(\a:\r-.26);
   \draw[figarrow=.3] ($(base)+(\a:\r)$) ++(\a+180:.26) arc (\a+180:\a+540:.26);
   \node[figpt] at ($(base)+(\a:\r)$) {};
   \node at ($(base)+(\a:\r+.61)$) {$x_{\n}$};}
 \node[figpt,label=left:$p$] at (base) {};
 \node[figpt,label=right:$w_\infty$] at (3.1,0) {};
\end{tikzpicture}
\caption{The positive meridians when $m=5$. Each $x_i$ runs along its
spoke, once around the circle and back. In this order the positively
oriented boundary based at $p$ is $x_1x_2x_3x_4x_5$.}
\label{fig:meridians}
\end{figure}

Distinguish a branch point $w_\infty\in W$ and put $m=2g-1$.
Choose a closed disk with $p$ on its boundary, the other $m$ branch
points in its interior, and $w_\infty$ outside it. We call these $m$
points the finite branch points. Join $p$ to them by arcs which are
disjoint except at $p$. We call these arcs the \emph{spokes}. The
positive meridians $x_1,\ldots,x_m$ run from $p$ along the spokes to
small circles about the finite branch points, once around, and back.
Number them in the order in which they occur when the positive boundary
of the disk is contracted onto the spokes and circles. Thus the
boundary word is $x_1\cdots x_m$. We relabel the finite branch points
so that the circle of $x_i$ encloses $w_i$. See Figure~\ref{fig:meridians}.
The complementary disk with $w_\infty$ removed retracts to its
boundary fixing $p$. Cutting the remaining punctured disk along the
spokes gives a disk.
Thus $x_1,\ldots,x_m$ freely generate $F$.

Recall from Subsection~\ref{sec2:tracks} that $F^+$ is the kernel of
the homomorphism $F\to\{\pm1\}$ which sends each meridian to $-1$.
Thus $F^+$ consists precisely of the elements represented by words of
even length in the meridians and their inverses. Write $w\in F^+$ as
\[
   w=x_{i_1}^{a_1}x_{i_2}^{a_2}\cdots x_{i_{2r}}^{a_{2r}},
   \qquad a_j\in\{1,-1\}.
\]
For the standard basis $e_1,\ldots,e_m$ of $\Z^m$, put
\begin{equation}\label{sec2:eq-epsilon}
 B=\ker\!\left(\Z^m\xrightarrow{\;\sum\;}\Z\right),\qquad
 \epsilon(w)=\sum_{j=1}^{2r}(-1)^{j-1}e_{i_j}\in B .
\end{equation}
Notice that the sign of each summand depends only on the position of
the corresponding letter in the word. Indeed, both $x_i$ and $x_i^{-1}$
interchange the two sheets of the cover. Cancelling two adjacent
inverse letters therefore removes two opposite contributions to
\eqref{sec2:eq-epsilon} without changing the parity of any subsequent
position. Concatenating two even words preserves all the
signs in the second word. Thus $\epsilon\colon F^+\to B$ is a
well-defined homomorphism. For $i>1$,
\[
 \epsilon(x_i x_1^{-1})=e_i-e_1,\qquad \epsilon(x_i^2)=0 .
\]
Since $e_2-e_1,\ldots,e_m-e_1$ form a basis of $B$, the map is
surjective and $B$ has rank $m-1=2g-2$
\cite[Lemmas~4.3 and~5.1]{push}.

We shall see in Lemma~\ref{lem:filled-basis} that $\mathrm{tr}_+$ is
$\epsilon$ followed by an isomorphism. In particular $K=\ker\epsilon$,
as in \cite[Theorem~1.2]{push}. We give the comparison explicitly,
since the identification of the quotients must also respect the braid
action.

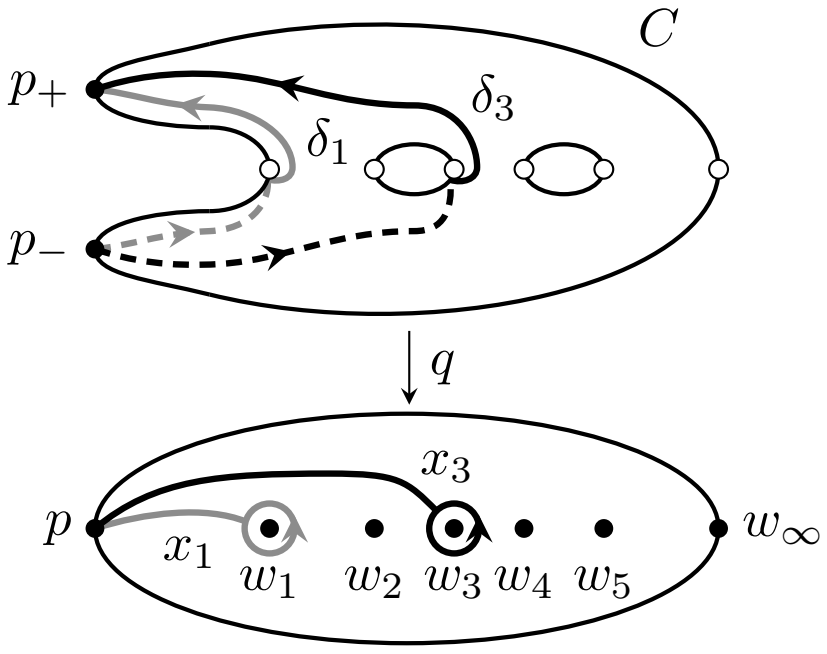
\begin{figure}[htbp]
\centering
\begin{tikzpicture}[x=.66cm,y=.66cm,font=\small,>=stealth]
 \draw[very thick,black!45,densely dashed,figarrow=.5] (-2.85,-.8)
   .. controls +(.35,.03) and +(-.5,-.02) .. (-1.7,-.62)
   .. controls +(.4,.02) and +(.02,-.25) .. (-1.118,-.102);
 \draw[very thick,densely dashed,figarrow=.5] (-2.85,-.8)
   .. controls +(.35,-.12) and +(-.5,-.03) .. (-1.6,-.95)
   .. controls +(.7,.05) and +(-.8,0) .. (.35,-.62)
   .. controls +(.3,0) and +(.02,-.3) .. (.713,-.106);
 \draw[very thick,black!45,figarrow=.68] (-1.118,-.102)
   .. controls +(.12,-.03) and +(0,-.12) .. (-.87,.02)
   .. controls +(0,.3) and +(.45,-.02) .. (-1.7,.62)
   .. controls +(-.5,.02) and +(.35,-.03) .. (-2.85,.8);
 \draw[very thick,figarrow=.6] (.713,-.106)
   .. controls +(.12,-.04) and +(0,-.12) .. (.98,.02)
   .. controls +(0,.25) and +(.45,0) .. (.35,.64)
   .. controls +(-.8,0) and +(.7,-.05) .. (-1.6,.95)
   .. controls +(-.5,.03) and +(.35,.12) .. (-2.85,.8);
 \foreach \s in {1,-1} \draw[thick,yscale=\s] (-1.7,1.256)
   .. controls +(-.6,-.148) and +(0,.26) .. (-2.85,.8)
   .. controls +(0,-.24) and +(-.6,0) .. (-1.7,.42);
 \draw[thick] (-1.7,1.256) arc (120:-120:3.4 and 1.45);
 \draw[thick] (-1.7,.42) arc (90:-90:.6 and .42);
 \foreach \x in {.35,1.85} \draw[thick] (\x,0) ellipse (.4 and .25);
 \foreach \x in {-1.1,-.05,.75,1.45,2.25,3.4} \node[figopen] at (\x,0) {};
 \node[figpt] at (-2.85,.8) {};  \node[left] at (-2.88,.8) {$p_+$};
 \node[figpt] at (-2.85,-.8) {}; \node[left] at (-2.88,-.8) {$p_-$};
 \node at (-.5,.28) {$\delta_1$};
 \node at (1.15,.72) {$\delta_3$};
 \node at (2.8,1.42) {$C$};
 \draw[->] (.3,-1.62)--(.3,-2.36) node[midway,right] {$q$};
 \begin{scope}[shift={(0,-3.6)}]
  \draw[thick] (.275,0) ellipse (3.125 and 1.15);
  \draw[very thick,black!45] (-2.85,0) .. controls +(.5,.16) and +(-.4,.16) .. (-1.34,.07);
  \draw[very thick,black!45] (-1.1,0) circle (.25);
  \draw[very thick,->,black!45] (-.85,-.02)--(-.85,.13);
  \draw[very thick] (-2.85,0) .. controls +(.6,.5) and +(-1.1,0) .. (-.5,.55)
    .. controls +(.7,0) and +(-.3,.3) .. (.573,.177);
  \draw[very thick] (.75,0) circle (.25);
  \draw[very thick,->] (1,-.02)--(1,.13);
  \foreach \x/\n in {-1.1/1,-.05/2,.75/3,1.45/4,2.25/5}{
    \node[figpt] at (\x,0) {};
    \node[below] at (\x,-.18) {$w_{\n}$};}
  \node[figpt] at (3.4,0) {};   \node[right] at (3.43,0) {$w_\infty$};
  \node[figpt] at (-2.85,0) {}; \node[left] at (-2.88,0) {$p$};
  \node at (-1.9,-.24) {$x_1$};
  \node at (.68,.62) {$x_3$};
 \end{scope}
\end{tikzpicture}
\caption{The lifts $\delta_1$ (grey) and $\delta_3$ for $g=3$, with the
branch points numbered as in Figure~\ref{fig:meridians}. The dashed parts
run along the back of $C$.}
\label{fig:delta}
\end{figure}

To describe the two lifted paths, let
$\delta_i$ be the lift of $x_i$ starting at $p_-$ and ending at
$p_+$. Figure~\ref{fig:delta} shows $\delta_1$ and $\delta_3$ for $g=3$,
and the left of Figure~\ref{fig:spokes} shows the half turn near $w_i$.
The lift of $x_i^{-1}$ with the same initial point represents
the same relative class in $H_1(C,P;\Z)$. Indeed, the difference is
represented by the lift of two turns about one branch point, which
contracts once the ramification point is filled in. A lift
starting at $p_+$ reverses a lift of the inverse meridian starting
at $p_-$, so its class is $-[\delta_i]$ for either exponent.
In particular $\operatorname{Push}(x_i^{\pm1})$ exchanges the two points
of $P$. The paths traced by $p_+$ and $p_-$ represent the relative
classes $-[\delta_i]$ and $[\delta_i]$, respectively. The square used for
\eqref{eq:two-point-shear}, whose upper edge now runs from $p_+$ to
$p_-$, gives
\[
 \operatorname{Push}(x_i^{\pm1})_*[\delta_k]=[\delta_k]-2[\delta_i]
      \qquad(1\le k\le m),
\]
as in the proof of \cite[Lemma~4.5]{push}.

For example, let $w=x_ix_1^{-1}$ with $i>1$. Since
$w^{-1}=x_1x_i^{-1}$, its lift starting at $p_+$ first travels from
$p_+$ to $p_-$ and then returns to $p_+$. The two paths represent
$-[\delta_1]$ and $[\delta_i]$, respectively. Thus
\[
 \mathrm{tr}_+(x_ix_1^{-1})=[\delta_i]-[\delta_1],\qquad
 \epsilon(x_ix_1^{-1})=e_i-e_1.
\]

To determine the path traced by $p_+$ under $\operatorname{Push}(w)$,
we lift $w^{-1}$ letter by letter starting at $p_+$. The letter with
index $i_{2r}$ contributes $-[\delta_{i_{2r}}]$,
the next contributes $[\delta_{i_{2r-1}}]$, and the signs alternate.
Restoring the original order gives
\[
 \mathrm{tr}_+(w)=\sum_{j=1}^{2r}(-1)^{j-1}[\delta_{i_j}]
     \quad\text{in } H_1(C;\Z).
\]
The sum is an absolute class because all the $\delta_i$ have the
same boundary and the coefficients sum to zero.

\begin{lemma}\label{lem:filled-basis}
The map
\[
 \widetilde\lambda\colon\Z^m\longrightarrow H_1(C,P;\Z),
                 \qquad e_i\longmapsto[\delta_i]
\]
is an isomorphism. It restricts to an isomorphism
$\lambda\colon B\to H_1(C;\Z)$ satisfying
$\mathrm{tr}_+=\lambda\circ\epsilon$ on $F^+$.
\end{lemma}

\begin{proof}
We first consider the inverse image $Y\subset C$ of the disk
containing the finite branch points. The spokes form a tree with one
vertex at $p$ and one at each finite branch point. Over a thin
neighborhood of a single spoke the cover is a disk. The two lifts of the
spoke together form
an arc from $p_-$ to $p_+$ through the ramification point. In this
disk the arc is homotopic relative to its endpoints to $\delta_i$, as on
the left of Figure~\ref{fig:spokes}.

\begin{figure}[htbp]
\centering
\begin{tikzpicture}[x=1cm,y=1cm,font=\small,line cap=round,>=stealth]
 \begin{scope}[xshift=-6.4cm,yshift=.75cm]
  \draw[fill=black!6] (0,0) ellipse (2.35 and .85);
  \draw[thin,densely dashed] (-1.6,0)--(1.6,0);
  \draw[thick,figarrow=.2,figarrow=.86] (-1.6,0)--(-.4,0) arc (180:360:.4)--(1.6,0);
  \node[figopen] at (0,0) {};
  \node[figpt] at (-1.6,0) {}; \node[above] at (-1.6,.02) {$p_-$};
  \node[figpt] at (1.6,0) {};  \node[above] at (1.6,.02) {$p_+$};
  \node at (.68,-.36) {$\delta_i$};
 \end{scope}
 \draw[->] (-6.4,-.2)--(-6.4,-.68) node[midway,right] {$q$};
 \begin{scope}[xshift=-6.4cm,yshift=-1.55cm]
  \draw[fill=black!6] (0,0) ellipse (1.95 and .75);
  \draw[thin,densely dashed] (-1.25,0)--(.7,0);
  \draw[thick] (-1.25,0)--(.45,0);
  \draw[thick,figarrow=.3] (.45,0) arc (180:540:.25);
  \node[figpt] at (-1.25,0) {}; \node[above] at (-1.25,.02) {$p$};
  \node[figpt] at (.7,0) {}; \node at (.7,.46) {$w_i$};
  \node at (1.25,-.08) {$x_i$};
 \end{scope}
 \foreach \i/\y/\s in {1/-1.36/semithick,2/-.68/semithick,3/0/semithick,4/.68/semithick,5/1.36/semithick}{
   \draw[\s,figarrow=.27,figarrow=.8] (-2.34,0) .. controls (-1.35,{4*\y/3}) and (1.35,{4*\y/3}) .. (2.34,0);
   \node[figopen] at (0,\y) {};
   \node[above=1pt] at (0,\y) {$\delta_{\i}$};}
 \node[figpt,label=left:$p_-$] at (-2.34,0) {};
 \node[figpt,label=right:$p_+$] at (2.34,0) {};
\end{tikzpicture}
\caption{On the left, the disk above a thin neighborhood of one spoke. The
straight arc consists of the two lifts of the spoke. On the right, the graph
above the five spokes of Figure~\ref{fig:meridians}. Only the incidence of
the edges is shown.}
\label{fig:spokes}
\end{figure}
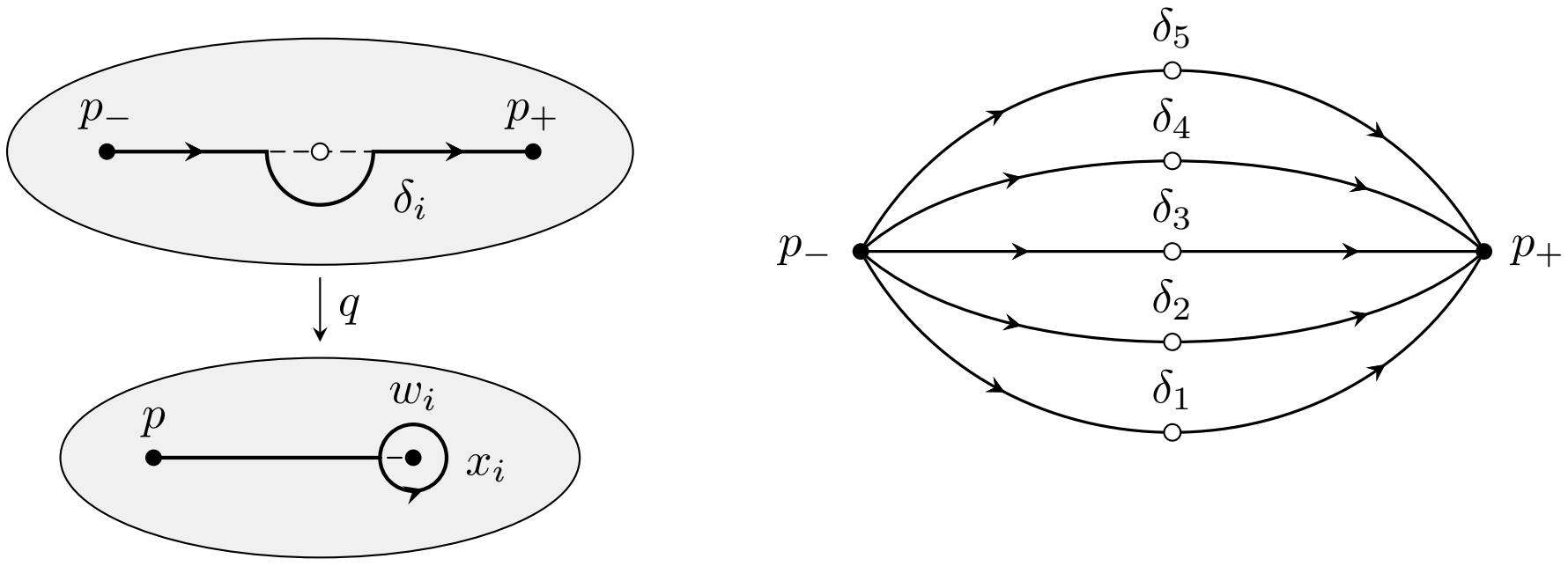

A thin neighborhood of the tree consists of a neighborhood of $p$,
strips along the spokes, and disks about the branch points. The
first piece has two lifts, as does each strip. The two strips over a spoke attach to the same disk
over its terminal branch point. Retracting these pieces onto their cores, with $p_\pm$
fixed, gives the graph of Figure~\ref{fig:spokes}. The portion of
the original disk outside the neighborhood retracts onto the
adjoining boundary arc, and this retraction lifts since the portion
is unbranched. Thus the graph computes $H_1(Y,P;\Z)$. Suppressing
the bivalent vertices at the ramification points gives $m$ edges,
both of whose endpoints lie in $P$. There are no relative vertices
or two-cells. Hence $[\delta_1],\ldots,[\delta_m]$ form an integral
basis of $H_1(Y,P;\Z)$.

It remains to see what happens to these classes on filling the
boundary of $Y$. The complementary disk downstairs contains just
$w_\infty$, so its inverse image is a disk. By collapsing $Y$ in
$C$ we obtain a sphere. Since $Y$ has a collar, the quotient
theorem \cite[Proposition~2.22]{hatcher} identifies $H_i(C,Y;\Z)$
with $\widetilde H_i(S^2;\Z)$. The sequence of the triple
$P\subset Y\subset C$ contains
\[
 H_2(C,Y;\Z)\xrightarrow{\ \partial\ }H_1(Y,P;\Z)
 \xrightarrow{\ i_*\ }H_1(C,P;\Z)\longrightarrow H_1(C,Y;\Z)=0 .
\]
The generator on the left is represented by the oriented disk
attached to $Y$. Its boundary is, up to sign, $\partial Y$. This
circle bounds the fundamental chain of $Y$, so its class already
vanishes in $H_1(Y;\Z)$ and therefore in $H_1(Y,P;\Z)$. Hence $i_*$
is an isomorphism. It carries each joining arc to the same arc in
$C$, proving that $\widetilde\lambda$ is an isomorphism.

We obtain the following diagram with exact rows, where
$\widetilde H_0(P;\Z)$ is identified with $\Z$ by the generator
$[p_+]-[p_-]$.
\[
\begin{tikzcd}[column sep=2em,row sep=1.8em]
0\arrow[r]& B\arrow[r,hook]\arrow[d,"\lambda"']&
 \Z^m\arrow[r,"\sum"]\arrow[d,"\widetilde\lambda"]&
 \Z\arrow[r]\arrow[d,equal]&0\\
0\arrow[r]& H_1(C;\Z)\arrow[r,hook]& H_1(C,P;\Z)
 \arrow[r,"\partial"]&\Z\arrow[r]&0 .
\end{tikzcd}
\]
The right square commutes since $\partial[\delta_i]=[p_+]-[p_-]$
for every $i$. The middle vertical isomorphism therefore identifies
the two kernels by $\lambda$. Applying it to the alternating sum
in \eqref{sec2:eq-epsilon} gives exactly $\mathrm{tr}_+(w)$.
\end{proof}

We can now pass between the two descriptions
\[
 B\ \xleftarrow[\sim]{\ \bar\epsilon\ }\ F^+/K
       \ \xrightarrow[\sim]{\ \overline{\mathrm{tr}}_+\ }\ H_1(C;\Z).
\]
In particular $\lambda=\overline{\mathrm{tr}}_+\circ\bar\epsilon^{-1}$.
We use the left-hand description for computations in the group ring.
The right-hand one gives the geometric meaning of the translations.

Since $K=F\cap J$ and $J$ is normal in $\Delta(C,P)$, the subgroup
$K$ is normal in $F$. We now describe the quotient $F/K$, which will
be the deck transformation group of the covering graph constructed in
Subsection~\ref{sec2:cover-complex}. We have already identified its
index two subgroup $F^+/K$ with $B$. It remains to describe the
elements represented by words of odd length.

Put $b_i=e_i-e_1$, so $b_1=0$. Let $-1$ act on $B$ by $b\mapsto-b$
and form
\[
 \widetilde B=B\rtimes\{+1,-1\},\qquad
 (b,\sigma)(c,\tau)=(b+\sigma c,\sigma\tau).
\]
Since $F$ is free, $x_i\mapsto(b_i,-1)$ defines a homomorphism
$F\to\widetilde B$. Each $(b_i,-1)$ is its own inverse. An even word $w$
therefore maps to $(\epsilon(w),+1)$, since the $e_1$ terms in the
alternating sum of the $b_{i_j}$ cancel. An odd word has second
coordinate $-1$, so the kernel is $K$. The elements $x_i x_1^{-1}$
map to the generators $(b_i,+1)$ of the translation subgroup, while
$x_1$ maps to $(0,-1)$. We obtain
\begin{equation}\label{sec2:eq-deck}
  F/K\simeq\widetilde B,\qquad F^+/K\simeq B .
\end{equation}

\subsection{The deck action on the coinvariants}\label{sec2:coinvariants}

Recall that $M=H_1(K;\Z)_J$ and that $B\simeq F^+/K$ by
\eqref{sec2:eq-deck}. In this subsection we show that the conjugation
action of $F^+$ on $K$ induces a $\Z[B]$-module structure on $M$.
We then describe the compatibility of this module structure with the
braid group action.

The following diagram shows the groups that we use.
Arrows are inclusions, and a label is the quotient of the larger group
by the smaller one.
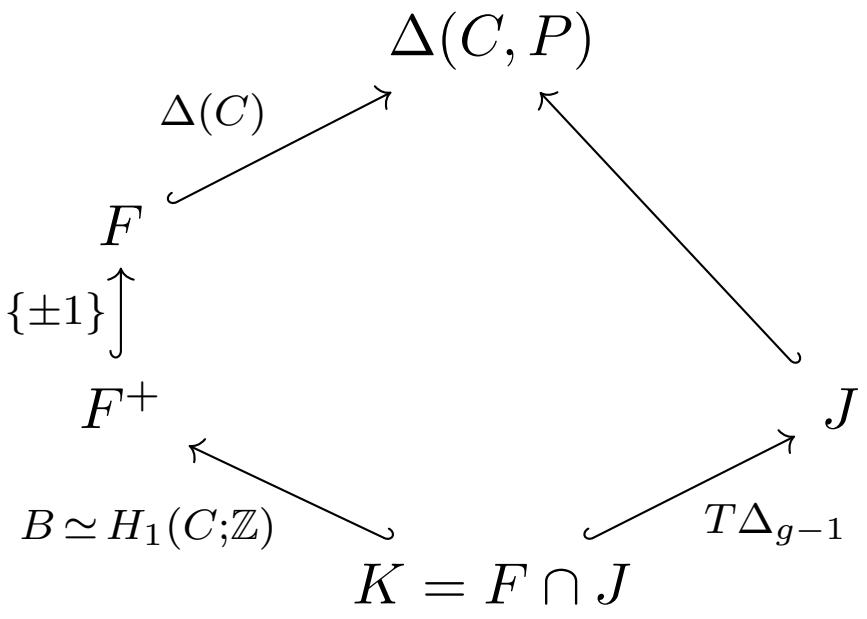
\[
\begin{tikzcd}[column sep=2.4em,row sep=1.6em]
 & \Delta(C,P) & \\
 F \arrow[ur,hook,"\Delta(C)"] & & \\
 F^+ \arrow[u,hook,"\{\pm1\}"] & & J \arrow[uul,hook']\\
 & K=F\cap J \arrow[ul,hook',"B\,\simeq\,H_1(C;\Z)"]
      \arrow[ur,hook,"\SI_{g-1}"'] &
\end{tikzcd}
\]
Recall from Subsection~\ref{sec2:tracks} that
\[
 F=\ker(\operatorname{For}_P),\qquad
 J=\ker\bigl(\Delta(C,P)\longrightarrow\Aut(H_1(C,P;\Z))\bigr).
\]
Thus $K=F\cap J$ is normal in $\Delta(C,P)$. In particular, both $J$
and $F^+$ act by conjugation on
\[
 N=H_1(K;\Z)=K/[K,K].
\]
We take coinvariants under the action of $J$ and use the action of
$F^+$ to give the resulting quotient a module structure.

Since $K$ acts trivially on its abelianization, the action of $J$
factors through $J/K\simeq\SI_{g-1}$. Its coinvariants are
\[
 M=N_J=N_{\SI_{g-1}}
       =N/\langle jv-v\mid j\in J,\ v\in N\rangle_{\Z}.
\]

Our interest in these coinvariants comes from the inclusion
$K\hookrightarrow\SI_g$. The following lemma shows that the contribution
of $K$ to the abelianization of $\SI_g$ factors through $M$. We shall
use this observation in Section~\ref{sec:global}.

\begin{lemma}\label{lem:point-pushing-image}
Let $I_\alpha$ denote the image of the homomorphism
\[
 H_1(K;\Z)\longrightarrow H_1(\SI_g;\Z)
\]
induced by inclusion. This homomorphism factors through the canonical
projection $H_1(K;\Z)\to M$, inducing a surjective homomorphism
\[
 M\longrightarrow I_\alpha.
\]
\end{lemma}

\begin{proof}
The inclusion sends $jkj^{-1}$ and $k$ to conjugate elements of
$\SI_g$ for $j\in J$ and $k\in K$. Thus the upper arrow below
kills every relation defining $M$ and factors uniquely through
the left vertical projection. The projection is onto, so passing
to the quotient leaves the image unchanged.
\[
\begin{tikzcd}[column sep=large,row sep=large]
 H_1(K;\Z) \arrow[r,"{\mathrm{incl}_*}"] \arrow[d,two heads,"\mathrm{pr}"'] &
     H_1(\SI_g;\Z) \\
 M \arrow[r,two heads] \arrow[ur] &
     I_\alpha\arrow[u,hook].
\end{tikzcd}
\qedhere
\]
\end{proof}

Brendle, Childers, and Margalit use the same $\SI_{g-1}$-module $N$
to compute the top homology of the stabilizer
\cite[\S5]{bcm}. In their calculation the relevant group is
$H_{g-2}(\SI_{g-1};N)$. For the abelianization we need
$H_0(\SI_{g-1};N)=M$.

By \eqref{sec2:eq-deck}, the action of $F^+$ on $N$ factors
through the translation group $B$. Let $R=\Z[B]$ and write
$X^b$ for the basis element indexed by $b\in B$, so
$X^bX^c=X^{b+c}$. For $k\in K$, choose $f\in F^+$ with
$\epsilon(f)=b$ and set
\[
             X^b[k]=[fkf^{-1}].
\]
Two choices of $f$ differ by an element of $K$, so this defines an
$R$-module structure on $N$.

To show that the $R$-module structure on $N$ descends to $M$, it
suffices to show that the subgroup of $N$ generated by the elements
$jv-v$, with $j\in J$ and $v\in N$, is preserved by $F^+$. Indeed,
for $f\in F^+$, we have
\[
 f(jv-v)=(fjf^{-1})(fv)-fv.
\]
Since $J$ is normal in $\Delta(C,P)$, we have $fjf^{-1}\in J$.
Thus $f(jv-v)$ is again a relation defining $M$.

We next consider the action of the braid group on the $m$ finite
branch points. In Section~\ref{sec:deck-relations} we will use it to
move a relation from one set of three meridians to another, and in
Section~\ref{sec:support} to study the annihilator of $M$. We check
that it is compatible with the action of the group ring.

\begin{lemma}\label{lem:semilinear}
Let $\beta$ be an element of the braid group of the disk of
Figure~\ref{fig:meridians}. Its boundary-fixing lift induces
automorphisms of $N$ and $M$. If $\beta_B$ is the
automorphism of $B=F^+/K$ induced by the action on words, then
\begin{equation}\label{sec2:eq-semilinear}
   \beta(X^b v)=X^{\beta_B(b)}\beta(v)
\end{equation}
on both modules. Under $\lambda$ the action of $\beta_B$ is the
action on $H_1(C;\Z)$ of the lift extended over the complementary
disk.
\end{lemma}

\begin{proof}
Let $Y$ be the inverse image of the disk used to define the
meridians. As in Subsection~\ref{bg:braid}, the cover of its
boundary is connected since $m=2g-1$ is odd. The lift fixing $p_+$
therefore fixes the whole boundary, in particular $p_-$. Extending
over the complementary disk by the identity gives a well-defined
class $\widehat\beta\in\Delta(C,P)$. The choice of lift matters
here because we use the path starting at $p_+$.

Conjugating a pushing isotopy by this representative takes the path
$w^{-1}$ downstairs to $\beta(w)^{-1}$. Since the conjugated isotopy
also starts at the identity, we have
\[
 \widehat\beta\,\operatorname{Push}(w)\,\widehat\beta^{-1}
                   =\operatorname{Push}(\beta(w)).
\]
This conjugation preserves $F^+$ and normalizes $J=\SI(C,P)$.
Thus it preserves $K=F\cap J$, induces $\beta_B$ on $F^+/K$
and preserves the subgroup of coinvariant relations in $N$.
For $k\in K$ and $b\in B$, choose $w\in F^+$ with $\epsilon(w)=b$.
By the definition of the action of $B$ on $N$, we have
\[
\begin{aligned}
 \beta(X^b[k])
   &=\beta([wkw^{-1}])\\
   &=[\beta(w)\beta(k)\beta(w)^{-1}]\\
   &=X^{\epsilon(\beta(w))}[\beta(k)]\\
   &=X^{\beta_B(b)}\beta([k]).
\end{aligned}
\]
Since the classes $[k]$, $k\in K$, generate $N$ as an abelian group,
\eqref{sec2:eq-semilinear} follows on $N$ and hence on its quotient $M$.

Finally the lift fixes both cap centers. Thus the conjugation formula
of Subsection~\ref{sec2:tracks} gives, for all $w\in F^+$,
\[
 \lambda(\beta_B(\epsilon(w)))
 =\mathrm{tr}_+(\beta(w))
 =\widehat\beta_*\,\mathrm{tr}_+(w)
 =\widehat\beta_*\,\lambda(\epsilon(w)).
\]
The last assertion follows from the surjectivity of $\epsilon$.
\end{proof}

Recall that the annihilator of $M$ is the ideal
\[
 \Ann_R M=\{r\in R\mid rv=0\text{ for every }v\in M\}.
\]
We use the same symbol $\beta_B$ for the ring automorphism of $R$
sending $X^b$ to $X^{\beta_B(b)}$. We claim that $\beta_B$ preserves
$\Ann_R M$. Indeed, for $r\in\Ann_R M$ and $v\in M$,
equation~\eqref{sec2:eq-semilinear} and additivity give
\[
 \beta_B(r)\beta(v)=\beta(rv)=0.
\]
Since $\beta$ acts surjectively on $M$, it follows that
$\beta_B(r)\in\Ann_R M$. Applying the same argument to $\beta^{-1}$
gives
\[
 \beta_B(\Ann_R M)=\Ann_R M.
\]

\subsection{The cycle module of the point-pushing cover}\label{sec2:cover-complex}

Recall that $M$ is a quotient of the $R$-module $N=H_1(K;\Z)$, where
$R=\Z[B]$. To prove that $M$ is finitely generated over $R$, it
therefore suffices to prove the same assertion for $N$. We do this by
realizing $N$ as the module of cycles of a covering graph.

Represent $F$ by the fundamental group of a graph with one
vertex and $m$ oriented loop edges labelled $x_1,\ldots,x_m$. Since
$K$ is normal in $F$, the connected cover corresponding to $K$ is
regular with deck group $\widetilde B=F/K$. Choose a vertex above the base
vertex and label it by the identity of $\widetilde B$. Reading a word from this
vertex ends at its image in $\widetilde B$. Recall from Subsection~\ref{sec2:meridian-coordinates} that the image
of $x_i$ in $\widetilde B$ is $(b_i,-1)$. Since we read words from
left to right, appending $x_i$ to a word amounts to multiplying its
image in $\widetilde B$ on the right by $(b_i,-1)$. Thus an edge
labelled $x_i$ starting at $v$ ends at $v(b_i,-1)$. Left multiplication
by any element of $\widetilde B$ preserves these labelled edges and
hence defines a deck transformation. Every deck transformation arises
in this way, since it is determined by the image of a single vertex.

The translation subgroup $B$ acts freely with two vertex orbits,
represented by $v_+=(0,+1)$ and $v_-=(0,-1)$. The $B$-translates of
$v_+$ form the \emph{positive sheet} and those of $v_-$ the
\emph{negative sheet}. For $b\in B$, the deck transformation
corresponding to $(b,+1)$ sends $v_\pm$ to $(b,\pm1)$. In accordance
with the notation of Subsection~\ref{sec2:coinvariants}, we write
\[
 X^bv_\pm=(b,\pm1).
\]
We call $X^b$ the \emph{weight} of either vertex.

\begin{figure}[htbp]
\centering
\begin{tikzpicture}[x=1cm,y=1cm,scale=.82,font=\footnotesize,>=stealth]
 \begin{scope}[scale=1.15]
  \clip (-2.85,-2.05) rectangle (3.4,1.35);
  \foreach \i in {-4,...,4}{\foreach \j in {-4,...,4}{
    \draw ({-1.5*(\i+\j)},{.866*(\i-\j)})--++(1,0)
          ({-1.5*(\i+\j)},{.866*(\i-\j)})--++(-.5,.866)
          ({-1.5*(\i+\j)},{.866*(\i-\j)})--++(-.5,-.866);}}
  \foreach \i in {-4,...,4}{\foreach \j in {-4,...,4}{
    \node[figpt] at ({-1.5*(\i+\j)},{.866*(\i-\j)}) {};
    \node[figopen] at ({-1.5*(\i+\j)+1},{.866*(\i-\j)}) {};}}
  \node[above right,inner sep=2pt] at (0,.02) {$v_+$};
  \node[right=2pt] at (1,0) {$v_-$};
  \draw[densely dashed,->,shorten <=3pt,shorten >=3pt] (0,0)--(-1.5,.866);
  \draw[densely dashed,->,shorten <=3pt,shorten >=3pt] (0,0)--(-1.5,-.866);
  \node at (-1.02,.27) {$t_2$}; \node at (-1.02,-.27) {$t_3$};
 \end{scope}
 \begin{scope}[xshift=6.1cm]
  \draw[figarrow] (0,0) to[bend left=28] node[above] {$X^bE_i^+$} (2.2,0);
  \draw[figarrow] (2.2,0) to[bend left=28] node[below] {$X^{b+b_i}E_i^-$} (0,0);
  \node[figpt] at (0,0) {}; \node[figopen] at (2.2,0) {};
  \node[left] at (-.05,0) {$X^bv_+$};
  \node[right] at (2.25,0) {$X^{b+b_i}v_-$};
 \end{scope}
\end{tikzpicture}
\caption{At $v_+$, the horizontal, upper and lower segments correspond
to $x_1,x_2,x_3$, respectively. Each segment represents two edges,
as shown on the right. Dashed arrows indicate translations by $t_2$
and $t_3$.}
\label{fig:honeycomb}
\end{figure}
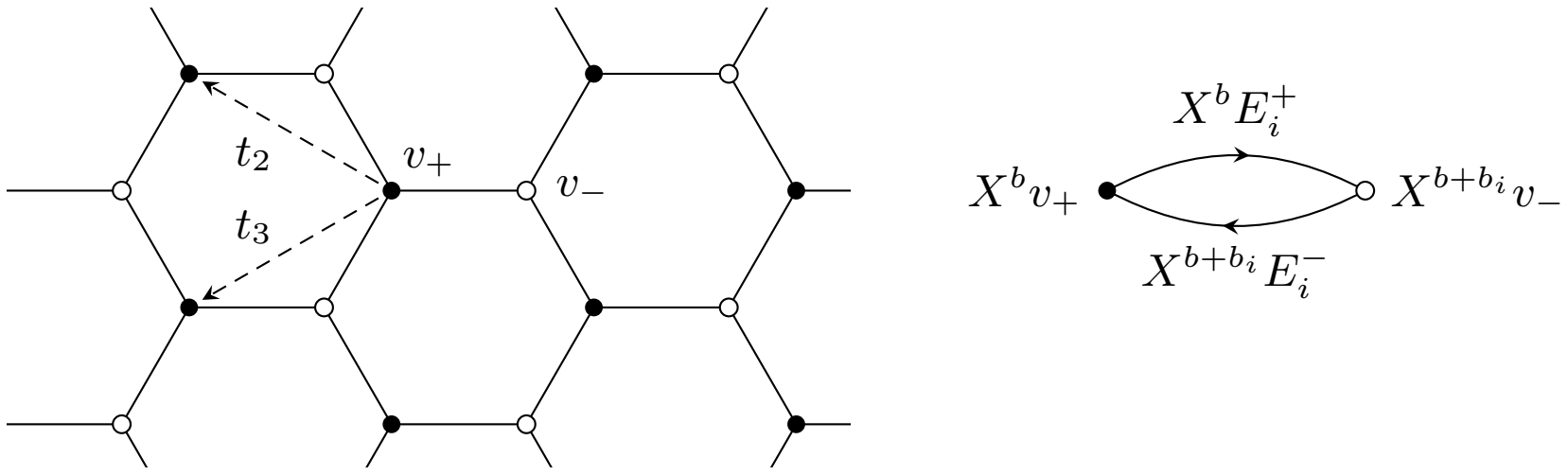

For each $i$ the
edges $E_i^\pm$ starting at $v_\pm$ and labelled $x_i$ represent
the two edge orbits with that label. Put $t_i=X^{b_i}$, so $t_1=1$.
The endpoints of $E_i^+$ and $E_i^-$ are $(b_i,-1)$ and $(-b_i,+1)$,
respectively. In other words, the two kinds of lifted edges are
\[
\begin{tikzcd}[column sep=3.4em]
 X^b v_+ \arrow[r,"X^b E_i^+"] & X^{b+b_i}v_- &
 X^b v_- \arrow[r,"X^b E_i^-"] & X^{b-b_i}v_+ .
\end{tikzcd}
\]
Since the action of $B$ is free and there are two vertex orbits and
$2m$ edge orbits, the cellular chain groups in degrees zero and one
are free $R$-modules of ranks $2$ and $2m$, respectively.
Taking the terminal vertex minus the initial vertex
gives the $R$-linear cellular boundary
\begin{equation}\label{sec2:eq-boundary}
 \partial\colon R^{2m}\longrightarrow R^2,\qquad
 \partial E_i^+=t_i v_- -v_+,\qquad
 \partial E_i^-=t_i^{-1}v_+ -v_- .
\end{equation}
Figure~\ref{fig:honeycomb} shows the part of the cover obtained from
$x_1,x_2,x_3$.

The cover is a connected graph with fundamental group $K$ at $v_+$.
Hence $N=K/[K,K]$ is its first homology group. This is
$\ker\partial$, since there are no two-cells. The class of $k\in K$ is
the sum of the oriented edges in the lift of $k$ from $v_+$.

For example, the lift of $x_i^2$ starting at $v_+$ first traverses
$E_i^+$ from $v_+$ to $t_iv_-$ and then traverses $t_iE_i^-$ back
to $v_+$. These are distinct edges of the covering graph, as
illustrated on the right of Figure~\ref{fig:honeycomb}. Thus the
corresponding cycle is
\[
 [x_i^2]=E_i^++t_iE_i^-.
\]

Under this identification the translation $X^b$ must agree with
the action defined by conjugation. Choose $f\in F^+$ with
$\epsilon(f)=b$. Its lift runs from $v_+$ to $X^bv_+$. Following
this path, the translate by $X^b$ of the loop for $k\in K$, and
the return path gives the lift of $fkf^{-1}$. The outward and
return paths cancel in the edge chain. Thus the chain for
$[fkf^{-1}]$ is precisely the translate of the chain for $[k]$.

\begin{lemma}\label{lem:module-finite}
The $R$-modules $N$ and $M$ are finitely generated.
\end{lemma}

\begin{proof}
As $B$ has basis $b_2,\ldots,b_m$, the ring
$R=\Z[t_2^{\pm1},\ldots,t_m^{\pm1}]$ is Noetherian. The module
$N$ is a submodule of $R^{2m}$, and $M$ is a quotient of
$N$.
\end{proof}

We have identified $N$ with the kernel of the cellular boundary
homomorphism~\eqref{sec2:eq-boundary}. We next show that this
identification persists after extending scalars to the fraction field
of $\Bbbk[B]$, for every field $\Bbbk$. Since tensoring need not
preserve kernels in general, we first show that the boundary
homomorphism splits after inverting $t_2-1$, which remains nonzero
in every characteristic.

\begin{lemma}\label{lem:generic-cycle-dimension}
For every field $\Bbbk$, let $L_{\Bbbk}=\operatorname{Frac}(\Bbbk[B])$. Then
$N\otimes_R L_{\Bbbk}$ is the cycle space of
\eqref{sec2:eq-boundary} after extension to $L_{\Bbbk}$, and its dimension
over $L_{\Bbbk}$ is $2m-2$.
\end{lemma}

\begin{proof}
The columns for $E_1^+$ and $E_2^+$ in
\eqref{sec2:eq-boundary} form the matrix
\[
 \begin{pmatrix}-1&-1\\1&t_2\end{pmatrix}
 \qquad\text{of determinant }1-t_2 .
\]
Consequently, over $R'=R[(t_2-1)^{-1}]$ the restriction of
$\partial$ to $R'E_1^+\oplus R'E_2^+$ is an isomorphism onto
$(R')^2$. Let $S$ be its inverse followed by inclusion into
$(R')^{2m}$. Since localization is exact,
$N\otimes_R R'=\ker\partial_{R'}$. The map
$v\mapsto v-S\partial_{R'}v$ is a projection onto this kernel,
with complementary summand $S((R')^2)$.

The monomials $1$ and $t_2$ are distinct in $\Bbbk[B]$. Thus the map
$R\to L_{\Bbbk}$ factors through $R'$. The splitting just obtained
persists after tensoring over $R'$ with $L_{\Bbbk}$, giving a split
exact sequence
\[
 0\longrightarrow N\otimes_R L_{\Bbbk}
   \longrightarrow L_{\Bbbk}^{2m}\xrightarrow{\ \partial\ }L_{\Bbbk}^2
   \longrightarrow0 .
\]
The first term after zero is therefore the space of cycles and
has dimension $2m-2$.
\end{proof}

Our next goal is to show that
\[
 M\otimes_R L_{\Bbbk}=0
\]
for every field $\Bbbk$. Since the canonical projection $N\to M$
induces a surjection
\[
 N\otimes_R L_{\Bbbk}\longrightarrow M\otimes_R L_{\Bbbk},
\]
it suffices to find cycles whose images in $M\otimes_R L_{\Bbbk}$
vanish and which span $N\otimes_R L_{\Bbbk}$ over $L_{\Bbbk}$.
We construct such cycles in the next section.

\section{Point-pushing relations and generic vanishing}
\label{sec:deck-relations}

Recall from Subsection~\ref{sec2:cover-complex} that $N=H_1(K;\Z)$
is the module of cycles of the covering graph and that $M=N_J$ is a
quotient of $N$ as an $R$-module. In this section we show that $M$
vanishes after extending scalars to the fraction field of $\Bbbk[B]$
for every field $\Bbbk$. It is important that this holds in every
characteristic, since in Section~\ref{sec:support} we shall apply this
result to the residue fields of prime ideals of $R$.

\begin{proposition}\label{prop:generic-vanishing}
For every field $\Bbbk$, put $L_{\Bbbk}=\operatorname{Frac}(\Bbbk[B])$. Then
\[
             M\otimes_R L_{\Bbbk}=0 .
\]
\end{proposition}

\begin{figure}[htbp]
\centering
\begin{tikzpicture}[x=1cm,y=1cm,font=\small,>=stealth]
 \begin{scope}[scale=.94]
  \fill[black!12] (0,0)--(1,0)--(1.5,-.866)--(1,-1.732)--(0,-1.732)--(-.5,-.866)--cycle;
  \draw[black!55] (0,0)--(-.3,.52) (1,0)--(1.3,.52) (1.5,-.866)--(2.1,-.866)
    (1,-1.732)--(1.3,-2.252) (0,-1.732)--(-.3,-2.252) (-.5,-.866)--(-1.1,-.866);
  \draw[very thick,figarrow] (0,0)--(1,0) node[midway,above] {$x_1$};
  \draw[very thick,figarrow] (1,0)--(1.5,-.866) node[midway,right] {$x_2$};
  \draw[very thick,figarrow] (1.5,-.866)--(1,-1.732) node[midway,right] {$x_3$};
  \draw[very thick,figarrow] (1,-1.732)--(0,-1.732) node[midway,below] {$x_1$};
  \draw[very thick,figarrow] (0,-1.732)--(-.5,-.866) node[midway,left] {$x_2$};
  \draw[very thick,figarrow] (-.5,-.866)--(0,0) node[midway,left] {$x_3$};
  \foreach \x/\y in {0/0,1.5/-.866,0/-1.732} \node[figpt] at (\x,\y) {};
  \foreach \x/\y in {1/0,1/-1.732,-.5/-.866} \node[figopen] at (\x,\y) {};
  \node at (.5,-.866) {$h_{123}$};
  \node[left] at (0,0) {$v_+$};
 \end{scope}
\end{tikzpicture}
\caption{The cycle $h_{123}$ in the graph of Figure~\ref{fig:honeycomb}.
The lift of $(x_1x_2x_3)^2$ from $v_+$ runs clockwise around the shaded
hexagon.}
\label{fig:hexagon}
\end{figure}
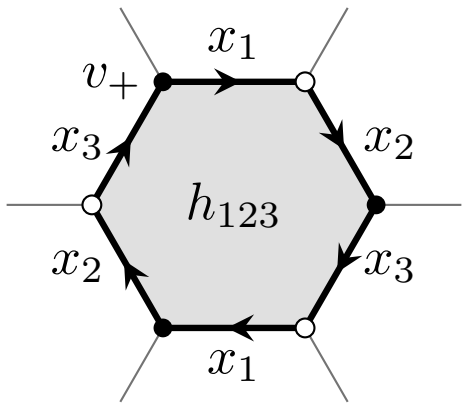

By \eqref{sec2:eq-deck}, the image of an odd word in
$F/K\simeq\widetilde B$ is of the form $(b,-1)$. Since
\[
 (b,-1)^2=(b-b,+1)=(0,+1),
\]
the square of every odd word belongs to $K$. In particular, for
$1\le i<j<\ell\le m$, the lift of $(x_ix_jx_\ell)^2$ starting at
$v_+$ is a closed path in the covering graph. We denote its homology
class by
\[
 h_{ij\ell}=[(x_ix_jx_\ell)^2]\in N.
\]
For $(i,j,\ell)=(1,2,3)$ the lift of the word from $v_+$ runs once around
a hexagon of the graph in Figure~\ref{fig:honeycomb}. This hexagon is
shaded in Figure~\ref{fig:hexagon}.

As observed at the end of Subsection~\ref{sec2:cover-complex}, it
suffices to prove the following two assertions.
\begin{enumerate}
\item The image of every $h_{ij\ell}$ in $M\otimes_R L_{\Bbbk}$ is zero.
\item The cycles $h_{ij\ell}$ span $N\otimes_R L_{\Bbbk}$ over $L_{\Bbbk}$.
\end{enumerate}
In Subsection~\ref{sec3:relations} we prove the first assertion by
constructing a relation arising from a symmetric separating twist and
applying the braid group action. In Subsection~\ref{sec3:cycles} we
prove the second assertion by computing the edge chains of these cycles.

\subsection{A relation from a separating twist}\label{sec3:relations}

In the interior of the disk of Figure~\ref{fig:meridians}, choose a
closed disk containing precisely the branch points
$w_1,w_2,w_3$. Join $p$ to its boundary by an embedded arc avoiding
the branch points. We choose the disk and the arc so that the loop
obtained by following the arc, traversing the boundary once in the
positive direction, and returning along the arc represents
\[
 r=x_1x_2x_3.
\]
Such a choice is possible since the first three spokes are consecutive
at $p$. The disk may be chosen disjoint from the remaining meridians
$x_4,\ldots,x_m$.

The two complementary disks contain $3$ and $2g-3$ branch points.
By Subsection~\ref{bg:curves}, the boundary lifts to a single circle
$d$ separating $C$ into surfaces of genera $1$ and $g-2$.
Let $T$ be a twist about the boundary of the three-point disk,
supported in a collar inside this disk, and put $\zeta=T^2$. By
Subsection~\ref{bg:curves}, $\zeta$ lifts to a single twist about $d$
or to its inverse. Which of the two occurs will not matter.

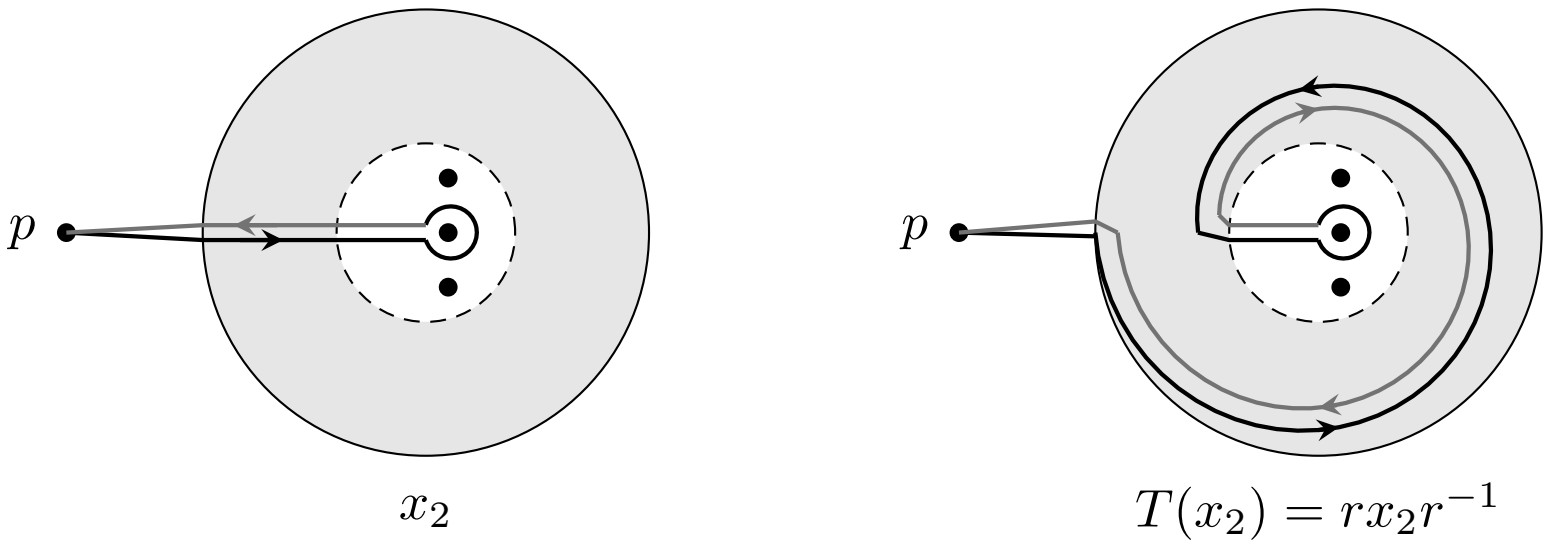
\begin{figure}[htbp]
\centering
\begin{tikzpicture}[x=1cm,y=1cm,scale=.82,font=\small,line join=round,>=stealth]
 \foreach \s/\t in {-3.6/{$x_2$},3.6/{$T(x_2)=rx_2r^{-1}$}}{
 \begin{scope}[xshift=\s cm]
  \fill[black!10,even odd rule] (0,0) circle (1.8) (0,0) circle (.72);
  \draw[thin] (0,0) circle (1.8); \draw[thin,densely dashed] (0,0) circle (.72);
  \foreach \y in {-.44,0,.44} \node[figpt] at (.18,\y) {};
  \node[figpt,label=left:$p$] at (-2.9,0) {};
  \node at (0,-2.25) {\t};
 \end{scope}}
 \begin{scope}[xshift=-3.6cm]
  \draw[thick] (-2.9,0)--(-1.8,-.06)--(0,-.06);
  \draw[thick] (0,-.06) arc (197:523:.21);
  \draw[thick,black!55] (0,.06)--(-1.8,.06)--(-2.9,0);
  \draw[thick,->] (-1.5,-.06)--(-1.15,-.06);
  \draw[thick,->,black!55] (-1.2,.06)--(-1.55,.06);
 \end{scope}
 \begin{scope}[xshift=3.6cm]
  \draw[thick] (-2.9,0)--(-1.8,-.03);
  \draw[thick] plot[domain=0:360,samples=61] ({180+\x}:{1.8-.0023*\x});
  \draw[thick] (-.972,0)--(-.72,-.06)--(0,-.06);
  \draw[thick] (0,-.06) arc (197:523:.21);
  \draw[thick,black!55] (0,.06)--(-.72,.06)--({530}:{.815});
  \draw[thick,black!55] plot[domain=350:0,samples=61] ({180+\x}:{1.62-.0023*\x});
  \draw[thick,black!55] (-1.62,0)--(-1.8,.09)--(-2.9,0);
  \draw[thick,->] ({270}:{1.593})--({276}:{1.579});
  \draw[thick,->] ({90}:{1.179})--({98}:{1.161});
  \draw[thick,->,black!55] ({276}:{1.399})--({270}:{1.413});
  \draw[thick,->,black!55] ({98}:{.981})--({90}:{.999});
 \end{scope}
\end{tikzpicture}
\caption{The twist $T$, supported in the shaded collar, applied to $x_2$.
It inserts $r$ on the way in and $r^{-1}$ on the way out (grey).}
\label{fig:collar}
\end{figure}

Since $x_4,\ldots,x_m$ miss the three-point disk, $T$ fixes them.
We may represent $x_1,x_2,x_3$ by
loops which follow the chosen arc from $p$, enter the disk, and leave
it at the same point. Each loop crosses the collar twice. The twist
inserts the boundary word $r$ or its inverse at the first crossing,
and the inverse of the inserted word at the second. We choose the sign
of $T$ so that $T(x_i)=rx_ir^{-1}$ for $i\le3$. Then $T(r)=r$, and
with $s=r^2$ we obtain
\begin{equation}\label{eq:triple-twist}
 \zeta(x_i)=
 \begin{cases}
 s x_i s^{-1} & 1\le i\le 3,\\
 x_i & 4\le i\le m .
 \end{cases}
\end{equation}
Figure~\ref{fig:collar} shows the effect of $T$ on one loop.

Regard $\zeta=T^2$ as a braid on the $m$ finite branch points.
Recall that $Y$ is the inverse image of the disk of
Figure~\ref{fig:meridians}. As in the proof of Lemma~\ref{lem:semilinear},
let $\widehat\zeta\in\Delta(C,P)$ be the mapping class obtained by
lifting $\zeta$ to $Y$ so that the lift fixes $\partial Y$ pointwise,
and extending it by the identity over the complementary disk.
By the proof of that lemma, \eqref{eq:triple-twist} describes conjugation by
$\widehat\zeta$ on $F$.

Recall from Lemma~\ref{lem:marked-cut} that $J$ is identified with
the kernel of the action of $\Delta(C,P)$ on $H_1(C,P;\Z)$. To show
that $\widehat\zeta\in J$, it therefore suffices to show that
$\widehat\zeta$ acts trivially on this relative homology group.
The class $\widehat\zeta$ is a twist about $d$ or its inverse, so it
acts trivially on $H_1(C;\Z)$. Since $p$ lies outside the three-point
disk and the inverse image of the complementary disk is connected, we
may join $p_-$ to $p_+$ by an arc disjoint from the support of the
twist. The class of this arc is fixed by $\widehat\zeta$, and together
with $H_1(C;\Z)$ it generates $H_1(C,P;\Z)$. Thus $\widehat\zeta$
acts trivially on $H_1(C,P;\Z)$ and hence belongs to $J$.
We denote its action on $N$ by $\zeta$ as well. Since
$\widehat\zeta\in J$, for every $w\in K$ the element
\[
 (\zeta-1)[w]=[\widehat\zeta w\widehat\zeta^{-1}]-[w]
\]
maps to zero in $M=N_J$.

For $u\in F^+$ write $t(u)=X^{\epsilon(u)}\in R$. We use
$[u,v]=uvu^{-1}v^{-1}$ for a commutator and $[w]$ for the class
of $w\in K$ in $N$.

The word $s$ itself is fixed by $\zeta$, so applying $\zeta-1$
directly to $[s]$ gives no information. Instead we take a commutator
of two even words, one inside the three-point disk and one outside.
It lifts to a closed path because the two translations commute.
The twist inserts copies of $s$ at different vertices of this
path. Their signed sum gives the coefficient of $[s]$ in the
following relation.

\begin{lemma}\label{lem:triple-relation}
Put $u=x_1x_2$, $v=x_4x_5$ and $w=[u,v]$. Then $w$ belongs to $K$ and
\begin{equation}\label{eq:triple-relation}
       (\zeta-1)[w]=(1-t(u))(1-t(v))h_{123}
       \quad\text{in }N.
\end{equation}
\end{lemma}

\begin{proof}
The elements $u$ and $v$ commute modulo $K$ because $F^+/K=B$
is abelian. By \eqref{eq:triple-twist}, $\zeta(u)=sus^{-1}$
and $\zeta(v)=v$. Thus
\[
 \zeta(w)=(s\,u\,s^{-1})\,v\,(s\,u^{-1}\,s^{-1})\,v^{-1}.
\]
Since $s\in K$, each occurrence of $s$ or $s^{-1}$ lifts to a closed
path at the vertex already reached. The four corners of the lifted
commutator in Figure~\ref{fig:commutator-translates}, in order of
traversal, are
\[
 v_+,\qquad t(u)v_+,\qquad t(u)t(v)v_+,\qquad t(v)v_+.
\]

\begin{figure}[!htbp]
\centering
\begin{tikzpicture}[x=1cm,y=1cm,scale=.75,thick,font=\small,line cap=round,>=stealth]
\begin{scope}[xshift=-3.8cm]
 \draw (0,0) ellipse (2.88 and 2.04);
 \draw[densely dashed,fill=black!6,figarrow=.36]
  (-2.11,-.15) .. controls (-2.15,-.64) and (-1.04,-1.65) .. (-.45,-1.79)
  .. controls (.32,-1.84) and (1.04,-1.30) .. (1.68,-.99)
  .. controls (2.48,-.59) and (2.54,.31) .. (1.73,.41)
  .. controls (.47,.51) and (-2.07,.31) .. (-2.11,-.15) --cycle;
 \foreach \i/\x/\y/\s in {1/-.55/-1.42/very thick,2/.66/-.86/very thick,3/1.31/0/thin,4/.66/.91/very thick,5/-.55/1.45/very thick}{
   \draw[\s] (-2.88,0)--(\x,\y);
   \node[figpt] at (\x,\y) {};
   \node[right] at (\x+.05,\y) {$w_{\i}$};}
 \node[figpt,label=left:$p$] at (-2.88,0) {};
 \node at (-.1,-1) {$u$};
 \node at (-.1,1.02) {$v$};
 \node at (0,-2.40) {The first five spokes};
\end{scope}
\begin{scope}[xshift=4.3cm]
 \draw[figarrow=.3,figarrow=.8] (-1.7,-.95)--(1.7,-.95);
 \draw[figarrow=.3,figarrow=.8] (1.7,-.95)--(1.7,.95);
 \draw[figarrow=.3,figarrow=.8] (1.7,.95)--(-1.7,.95);
 \draw[figarrow=.3,figarrow=.8] (-1.7,.95)--(-1.7,-.95);
 \foreach \x/\y/\e/\s in {-1.7/-.95/225/-1,1.7/-.95/315/1,1.7/.95/45/-1,-1.7/.95/135/1}{
  \begin{scope}[shift={(\x,\y)}]
   \foreach \k in {0,...,5}
    \draw[figarrow=.75] ($(\e:.5)+(\e+180+\s*60*\k:.5)$)
                      --($(\e:.5)+(\e+180+\s*60*\k+\s*60:.5)$);
   \foreach \k in {0,2,4} \node[figpt] at ($(\e:.5)+(\e+180+60*\k:.5)$) {};
   \foreach \k in {1,3,5} \node[figopen] at ($(\e:.5)+(\e+180+60*\k:.5)$) {};
  \end{scope}}
 \node[figopen] at (0,-.95) {}; \node[figopen] at (1.7,0) {};
 \node[figopen] at (0,.95) {}; \node[figopen] at (-1.7,0) {};
 \node at (0,-1.24) {$u$}; \node at (1.98,0) {$v$};
 \node at (0,1.31) {$u^{-1}$}; \node at (-2.24,0) {$v^{-1}$};
 \node at (-1.3,-.64) {$v_+$};
 \node[left] at (-2.58,-1.36) {$+h_{123}$};
 \node[right] at (2.58,-1.36) {$-t(u)h_{123}$};
 \node[right] at (2.58,1.36) {$+t(u)t(v)h_{123}$};
 \node[left] at (-2.58,1.36) {$-t(v)h_{123}$};
 \node at (0,-2.40) {The lift of $\zeta(w)$};
\end{scope}
\end{tikzpicture}
\caption{On the left, the dashed circle represents $x_1x_2x_3$, and $u$
and $v$ use the heavy spokes. On the right, drawn schematically, the
rectangle is the lift of $w$ from $v_+$. The twist inserts a translate of
$h_{123}$ at each corner, clockwise for $+$ and counterclockwise for $-$.}
\label{fig:commutator-translates}
\end{figure}
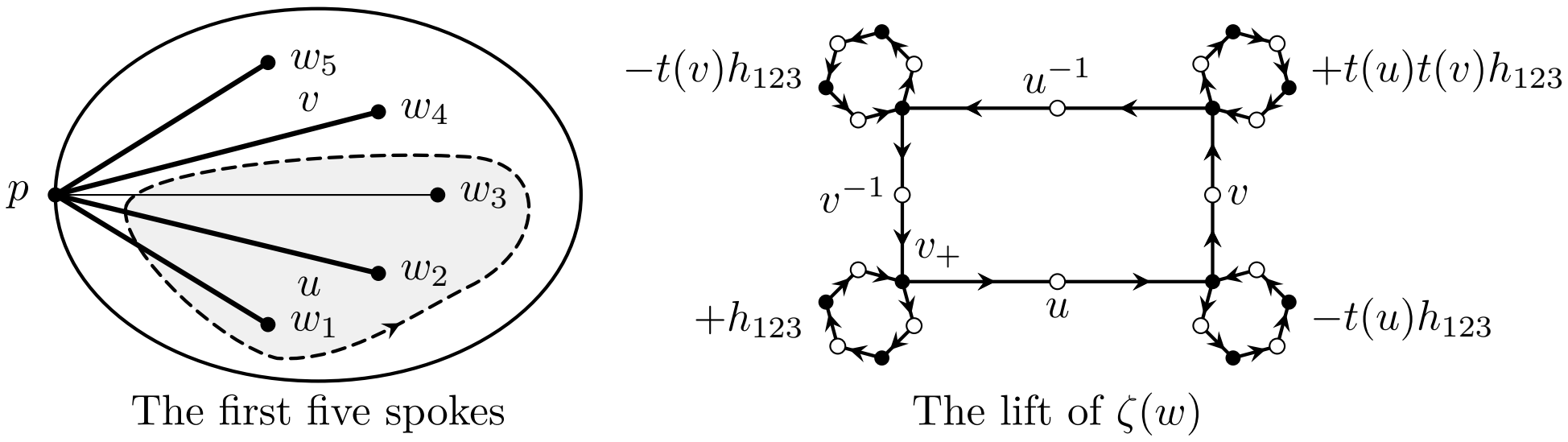

Since $[s]=h_{123}$, the four inserted loops contribute
\[
 h_{123},\qquad -t(u)h_{123},\qquad
 t(u)t(v)h_{123},\qquad -t(v)h_{123},
\]
respectively. Each insertion leaves the starting vertex of the next
edge unchanged, so the remaining edge chains cancel upon subtracting
the chain of $w$. Hence
\begin{align*}
 (\zeta-1)[w]
    &=\bigl(1-t(u)+t(u)t(v)-t(v)\bigr)h_{123}\\
    &=(1-t(u))(1-t(v))h_{123}.
\end{align*}

We can also compute these four contributions in the abelianization of $K$.
Put $y=\zeta(u)u^{-1}=s(us^{-1}u^{-1})$. Since $s\in K$ and $K$
is normal, both factors belong to $K$. The second represents
$-t(u)[s]$, so
\[
       [y]=[s]-t(u)[s]=(1-t(u))h_{123}.
\]
Using $\zeta(u)=yu$ and $\zeta(v)=v$ gives
\[
 \zeta(w)=[yu,v]=y[u,v](vy^{-1}v^{-1}).
\]
All three factors on the right lie in $K$. In its abelianization
we obtain
\[
\begin{aligned}
  (\zeta-1)[w]
    &= [y]+[w]-t(v)[y]-[w]\\
    &= (1-t(v))(1-t(u))[s].
\end{aligned}
\]
The bottom two terms in Figure~\ref{fig:commutator-translates}
sum to $[y]$ and the top two to $-t(v)[y]$.
Since $[s]=h_{123}$ and the translations commute, this proves
\eqref{eq:triple-relation}.
\end{proof}

We used $m\ge5$ to choose the two letters of $v$ outside the disk. This is
where we need $g\ge3$. For $g=2$ we have $m=3$, and the disk contains all
the points $w_1,w_2,w_3$. In that case $\SI_1$ is trivial and $J=K$, so
the coinvariants are $H_1(K;\Z)$, which has infinite rank.

Since $\epsilon(u)=e_1-e_2$ and $\epsilon(v)=e_4-e_5$, the relation
in $M$ is
\[
           (1-t_1/t_2)(1-t_4/t_5)\,\overline h_{123}=0,
\]
where a bar denotes the image in $M$.

To transport this identity we need a braid which carries the word
$x_1x_2x_3$ to $x_ix_jx_\ell$. Let $i<j<\ell$. If we cut the disk of
Figure~\ref{fig:meridians} along the spokes to $w_i,w_j,w_\ell$, we
obtain a disk with $m-3$ marked points, just as for the first three
spokes. Hence there is a homeomorphism of the disk which fixes the
boundary, preserves the set of finite branch points, and sends the
first three spokes, in order, to the spokes ending at $w_i,w_j,w_\ell$.
Let $\beta$ be its class in the braid group. Since $\beta$ takes
$x_1,x_2,x_3$ to $x_i,x_j,x_\ell$, respectively, we have
\[
 \beta(h_{123})=[\beta((x_1x_2x_3)^2)]
               =[(x_ix_jx_\ell)^2]=h_{ij\ell}.
\]
Recall from Lemma~\ref{lem:semilinear} that
\[
 \beta(rv)=\beta_B(r)\beta(v)\qquad(r\in R,\ v\in M).
\]
Thus applying $\beta$ to the relation for $\overline h_{123}$ gives
\begin{equation}\label{eq:transported-relation}
     (1-\beta_B(t_1/t_2))(1-\beta_B(t_4/t_5))\,\overline h_{ij\ell}=0 .
\end{equation}
Each of $e_1-e_2$ and $e_4-e_5$ is nonzero, so its image under
the automorphism $\beta_B$ is nonzero. Hence neither monomial
appearing in \eqref{eq:transported-relation} equals $1$. Distinct
monomials remain linearly independent in $\Bbbk[B]$ in every
characteristic. Both differences are units in $L_{\Bbbk}$, which proves
that the image of every $h_{ij\ell}$ in
$M\otimes_R L_{\Bbbk}$ is zero.

\subsection{The span of the cycles}\label{sec3:cycles}

It remains to show that the cycles $h_{ij\ell}$ span
$N\otimes_R L_{\Bbbk}$ over $L_{\Bbbk}$. Recall from
Lemma~\ref{lem:generic-cycle-dimension} that this cycle space has
dimension $2m-2$. For example, when $g=3$, we have $m=5$, so there
are ten cycles $h_{ij\ell}$ and the cycle space has dimension eight.

We first introduce a basis of the space of edge chains which contains
the cycles represented by the squares of the meridians. This will
allow us to express the cycles $h_{ij\ell}$ in a form suitable for
studying their span.

Recall from Subsection~\ref{sec2:cover-complex} that the lift of
$x_i^2$ starting at $v_+$ traverses the edges $E_i^+$ and $t_iE_i^-$.
Put
\[
 \xi_i=[x_i^2]=E_i^++t_iE_i^-,\qquad \xi_i^-=t_iE_i^-
        \qquad(1\le i\le m).
\]
Since
\[
 E_i^+=\xi_i-\xi_i^-,\qquad E_i^-=t_i^{-1}\xi_i^-,
\]
the vectors $\xi_i,\xi_i^-$, $1\le i\le m$, form a basis of the
space of edge chains $L_{\Bbbk}^{2m}$. By \eqref{sec2:eq-boundary},
\[
 \partial\xi_i=0,\qquad \partial\xi_i^-=v_+-t_iv_-.
\]
Thus each $\xi_i$ is a cycle.

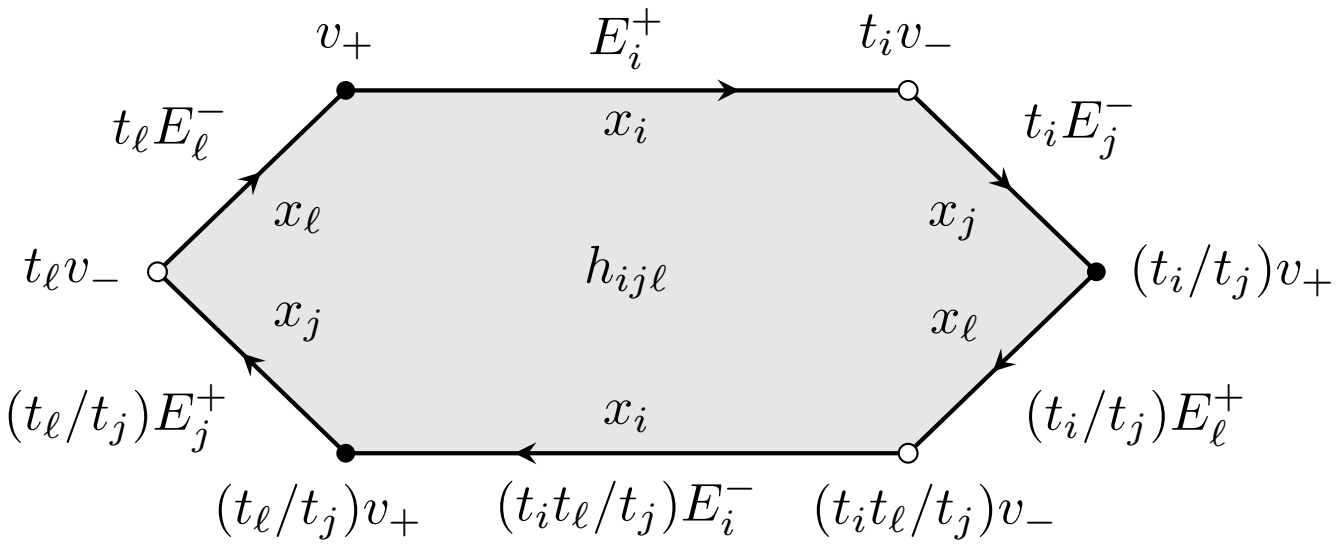
\begin{figure}[!htbp]
\centering
\begin{tikzpicture}[x=1cm,y=1cm,scale=.75,thick,line cap=round,>=stealth,font=\small]
 \coordinate (a) at (-2.48,1.6);  \coordinate (b) at (2.48,1.6);
 \coordinate (c) at (4.14,0);     \coordinate (d) at (2.48,-1.6);
 \coordinate (e) at (-2.48,-1.6); \coordinate (f) at (-4.14,0);
 \fill[black!10] (a)--(b)--(c)--(d)--(e)--(f)--cycle;
 \draw[figarrow=.7] (a)--(b) node[midway,above] {$E_i^+$} node[midway,below] {$x_i$};
 \draw[figarrow] (b)--(c) node[midway,above right] {$t_iE_j^-$} node[midway,below left] {$x_j$};
 \draw[figarrow] (c)--(d) node[midway,below right] {$(t_i/t_j)E_\ell^+$} node[midway,above left] {$x_\ell$};
 \draw[figarrow=.7] (d)--(e) node[midway,below] {$(t_it_\ell/t_j)E_i^-$} node[midway,above] {$x_i$};
 \draw[figarrow] (e)--(f) node[midway,below left] {$(t_\ell/t_j)E_j^+$} node[midway,above right] {$x_j$};
 \draw[figarrow] (f)--(a) node[midway,above left] {$t_\ell E_\ell^-$} node[midway,below right] {$x_\ell$};
 \foreach \p in {a,c,e} \node[figpt] at (\p) {};
 \foreach \p in {b,d,f} \node[figopen] at (\p) {};
 \node[above] at (-2.48,1.68) {$v_+$};
 \node[above] at (2.48,1.68) {$t_iv_-$};
 \node[right] at (4.24,0) {$(t_i/t_j)v_+$};
 \node[below] at (2.72,-1.68) {$(t_it_\ell/t_j)v_-$};
 \node[below] at (-2.72,-1.68) {$(t_\ell/t_j)v_+$};
 \node[left] at (-4.24,0) {$t_\ell v_-$};
 \node at (0,0) {$h_{ij\ell}$};
\end{tikzpicture}
\caption{The lift of $(x_i x_j x_\ell)^2$ starting at $v_+$. Filled and
open vertices lie on the positive and the negative sheet.}
\label{fig:lifted-six-cycle}
\end{figure}

We next compute the edge chain of $h_{ij\ell}$. At a vertex of weight
$a=X^b$ on the positive sheet, reading
$x_r$ contributes $aE_r^+$ and changes the weight to $at_r$.
On the negative sheet it contributes $aE_r^-$ and changes the
weight to $a/t_r$. The sheet changes in either case. Read
Figure~\ref{fig:lifted-six-cycle} clockwise from $v_+$. The letter
being read is written inside each arrow, and its contribution to the
edge chain is written outside. The coefficient is the monomial at the
initial vertex. For example, the second arrow contributes
$t_i E_j^-$.

In the order of traversal the edge chain is
\[
 E_i^+ + t_i E_j^- + \frac{t_i}{t_j}E_\ell^+
 +\frac{t_i t_\ell}{t_j}E_i^-
 +\frac{t_\ell}{t_j}E_j^+ +t_\ell E_\ell^- .
\]
Substituting $E_r^+=\xi_r-\xi_r^-$ and $E_r^-=t_r^{-1}\xi_r^-$ for
$r=i,j,\ell$ and multiplying by $t_j$, we obtain
\[
\begin{aligned}
 t_jh_{ij\ell}
  &=t_j\xi_i+t_\ell\xi_j+t_i\xi_\ell\\
  &\quad +(t_\ell-t_j)\xi_i^-+(t_i-t_\ell)\xi_j^-+(t_j-t_i)\xi_\ell^-.
\end{aligned}
\]
The last three terms can be expressed as a determinant. Thus we may write
\begin{equation}\label{eq:cycle-chain}
 t_jh_{ij\ell}=t_j\xi_i+t_\ell\xi_j+t_i\xi_\ell+\xi_{ij\ell},\qquad
 \xi_{ij\ell}=
 \begin{vmatrix}
 1&1&1\\ t_i&t_j&t_\ell\\ \xi_i^-&\xi_j^-&\xi_\ell^-
 \end{vmatrix}.
\end{equation}

Since $h_{ij\ell}$ and the $\xi_i$ are cycles,
equation~\eqref{eq:cycle-chain} shows that $\xi_{ij\ell}$ is also a
cycle. Our first objective is to obtain linear combinations of the
$h_{ij\ell}$ involving only the cycles $\xi_i$. To this end, we
eliminate the terms $\xi_{ij\ell}$ in \eqref{eq:cycle-chain} by
considering four indices at a time.

Let $i<j<\ell<n$. Consider a four-by-four determinant with last three
rows $(1,1,1,1)$, $(t_i,t_j,t_\ell,t_n)$ and
$(\xi_i^-,\xi_j^-,\xi_\ell^-,\xi_n^-)$. It vanishes if its first row is
equal to the second or to the third. Expanding along the first row, we
obtain
\[
 \xi_{j\ell n}-\xi_{i\ell n}+\xi_{ijn}-\xi_{ij\ell}=0,\qquad
 t_i\xi_{j\ell n}-t_j\xi_{i\ell n}+t_\ell\xi_{ijn}-t_n\xi_{ij\ell}=0 .
\]
Substituting the expressions for the $\xi_{ij\ell}$ given by
\eqref{eq:cycle-chain} into these two identities, we see that the
span of the $h_{ij\ell}$ contains the following two cycles.
\begin{equation}\label{eq:pair-differences}
 (t_n\xi_j+t_j\xi_n)-(t_\ell\xi_i+t_i\xi_\ell)\qquad\text{and}\qquad
 t_it_\ell(\xi_j+\xi_n)-t_jt_n(\xi_i+\xi_\ell).
\end{equation}

We now use \eqref{eq:pair-differences} to prove the spanning assertion.

\begin{lemma}\label{lem:cycle-span}
For every field $\Bbbk$ the cycles $h_{ij\ell}$, $1\le i<j<\ell\le m$, span
the cycle space over $L_{\Bbbk}$.
\end{lemma}

\begin{proof}
Let $\varphi$ be an $L_{\Bbbk}$-linear form on $N\otimes_R L_{\Bbbk}$
which vanishes on every $h_{ij\ell}$. It suffices to show that
$\varphi=0$, since every proper subspace of a finite-dimensional
vector space is contained in the kernel of a nonzero linear form.

We first use \eqref{eq:pair-differences} to show that $\varphi$
vanishes on every $\xi_i$. Equation~\eqref{eq:cycle-chain} will then
imply that $\varphi$ also vanishes on every $\xi_{ij\ell}$. Finally,
we show that the $\xi_i$ and the $\xi_{ij\ell}$ together contain a basis
of $N\otimes_R L_{\Bbbk}$.

Put $\varphi_i=\varphi(\xi_i)$. By
\eqref{eq:pair-differences} we have
\[
 \frac{\varphi_i+\varphi_\ell}{t_it_\ell}
      =\frac{\varphi_j+\varphi_n}{t_jt_n},\qquad
 t_\ell\varphi_i+t_i\varphi_\ell=t_n\varphi_j+t_j\varphi_n
      \qquad(i<j<\ell<n).
\]
Since $g\ge3$, we have $m\ge5$. Consider a pentagon whose vertices
are labelled $1,\ldots,5$ in cyclic order, as in Figure~\ref{fig:pentagon}.
For $1\le i<j<\ell<n\le5$, the pairs $\{i,\ell\}$ and $\{j,n\}$
correspond to two crossing diagonals. The preceding equations show
that the two quantities
\[
 \frac{\varphi_i+\varphi_j}{t_it_j}\qquad\text{and}\qquad
 t_j\varphi_i+t_i\varphi_j
\]
associated with a diagonal $\{i,j\}$ agree with the corresponding
quantities for any diagonal crossing it. The five diagonals can be
ordered as
\[
 \{1,3\},\ \{2,4\},\ \{3,5\},\ \{1,4\},\ \{2,5\},
\]
so that each consecutive pair crosses. Thus there exist
$\mu,\nu\in L_{\Bbbk}$ such that
\[
 \varphi_i+\varphi_j=\mu t_it_j,\qquad
 t_j\varphi_i+t_i\varphi_j=\nu
\]
for all five diagonals $\{i,j\}$.

Eliminating $\varphi_j$ gives
$(t_j-t_i)\varphi_i=\nu-\mu t_i^2t_j$. Each $i\le5$ occurs in two of the
pairs, $\{i,j\}$ and $\{i,j'\}$. Subtracting the two equations for
$\varphi_i$ gives $\varphi_i=-\mu t_i^2$, since $t_j\ne t_{j'}$. The
first equation now reads $\mu(t_i^2+t_it_j+t_j^2)=0$. The three
monomials are distinct, so their sum is nonzero in every
characteristic, and $\mu=0$. Therefore $\varphi_i=0$ for $i\le5$. For
$n>5$ the pairs $\{1,3\}$ and $\{2,n\}$ give $\varphi_n=0$.

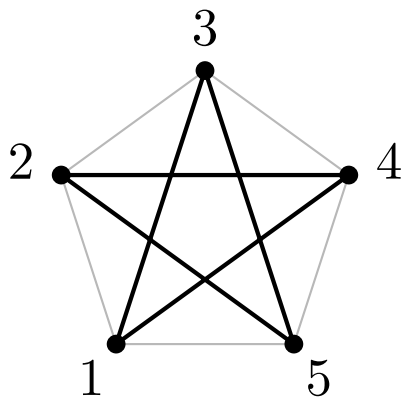
\begin{figure}[htbp]
\centering
\begin{tikzpicture}[x=1cm,y=1cm,scale=.8,font=\small]
 \begin{scope}
  \foreach \i in {1,...,5} \coordinate (r\i) at ({234-72*(\i-1)}:1.25);
  \draw[black!28] (r1)--(r2)--(r3)--(r4)--(r5)--cycle;
  \draw[thick] (r1)--(r3)--(r5)--(r2)--(r4)--cycle;
  \foreach \i in {1,...,5} {\node[figpt] at (r\i) {}; \node at ({234-72*(\i-1)}:1.6) {$\i$};}
 \end{scope}
\end{tikzpicture}
\caption{Two pairs of indices are compared by
\eqref{eq:pair-differences} when the corresponding diagonals cross.}
\label{fig:pentagon}
\end{figure}

Thus $\varphi$ vanishes on every $\xi_i$, and by \eqref{eq:cycle-chain}
on every $\xi_{ij\ell}$. Consider the following $2m-2$ cycles.
\[
 \xi_1,\ldots,\xi_m,\qquad \xi_{123},\ldots,\xi_{12m}.
\]
For each $3\le\ell\le m$, the coefficient of $\xi_\ell^-$ in
$\xi_{12\ell}$ is $t_2-t_1\ne0$, and none of the other displayed
cycles involves $\xi_\ell^-$. Thus, in any linear relation among
these cycles, the coefficient of each $\xi_{12\ell}$ must vanish.
The remaining cycles $\xi_1,\ldots,\xi_m$ are linearly independent,
since they belong to the basis of the space of edge chains introduced
above. By Lemma~\ref{lem:generic-cycle-dimension}, the cycle space
has dimension $2m-2$. Hence the displayed cycles form a basis.
Since $\varphi$ vanishes on each of them, we conclude that $\varphi=0$.
\end{proof}

\begin{proof}[Proof of Proposition~\ref{prop:generic-vanishing}]
We have seen that the image of every $h_{ij\ell}$ in
$M\otimes_R L_{\Bbbk}$ is zero. By Lemma~\ref{lem:cycle-span} these
cycles span $N\otimes_R L_{\Bbbk}$, which maps onto
$M\otimes_R L_{\Bbbk}$.
\end{proof}

\section{Finite generation of the point-pushing coinvariants}
\label{sec:support}

We now prove Theorem~\ref{intro:local}, which asserts that the
coinvariants
\[
 M=H_1(K;\Z)_J
\]
form a finitely generated abelian group. Recall from
Lemma~\ref{lem:module-finite} that $M$ is finitely generated as a
module over $R=\Z[B]$. Put
\[
 \mathfrak a=\Ann_R M.
\]
Since the action of $R$ on $M$ factors through $R/\mathfrak a$, it
suffices to show that $R/\mathfrak a$ is finitely generated as an
abelian group. We may assume that $M\ne0$.

To this end, we study the characters of $B$ associated with the
prime ideals of $R$ containing $\mathfrak a$. For each such prime
ideal $\mathfrak p$, the images of the monomials $X^b$ in the
residue field $\kappa(\mathfrak p)$ define a character
\[
 \chi_{\mathfrak p}\colon B\longrightarrow\kappa(\mathfrak p)^\times.
\]
In Subsection~\ref{sec4:two-maps}, we use
Proposition~\ref{prop:generic-vanishing} to obtain a nontrivial
Laurent polynomial relation among the values of $\chi_{\mathfrak p}$.

In Subsection~\ref{sec4:symmetry}, we use the braid group action on
$R$ to show that, whenever $\mathfrak p$ is a minimal prime over
$\mathfrak a$, every value of $\chi_{\mathfrak p}$ is a root of
unity. Finally, in Subsection~\ref{sec4:integral-descent}, we deduce that the monomials
$t_i$ satisfy monic polynomial equations over $\Z$ with constant
term $\pm1$ in $R/\mathfrak a$. This gives the desired finite
generation.

Dimca and Papadima \cite[Theorem~6.5]{support} use arithmetic symmetry
in a similar way over $\C$. Under their irreducibility and arithmetic
group hypotheses, a proper invariant Zariski-closed
subset of a character torus
is finite. For integral criteria see Gaifullin
\cite[Theorems~C and~D]{gaifjk}. In our notation, his Theorem~D requires
that for every subgroup of infinite index in $B$, some product of
factors $X^b-1$ with all exponents $b$ outside that subgroup
annihilate $M$.
Section~\ref{sec:deck-relations} gives vanishing over fraction fields
instead, so we argue directly.

\subsection{The coefficient homomorphism and evaluation at a character}\label{sec4:two-maps}

Let $\mathfrak p$ be a prime ideal of $R$ containing $\mathfrak a$,
and put
\[
 \Bbbk=\kappa(\mathfrak p)=\Frac(R/\mathfrak p).
\]
Recall that the character
\[
 \chi_{\mathfrak p}\colon B\longrightarrow\Bbbk^\times
\]
sends $b$ to the image of $X^b$ in $\Bbbk$. Its values are nonzero
since the monomials $X^b$ are units in $R$.

For every $f=\sum_b a_bX^b\in\mathfrak a$, we have
\[
 \sum_b\overline a_b\chi_{\mathfrak p}(b)=0,
\]
since $\mathfrak a\subseteq\mathfrak p$. Here $\overline a_b$
denotes the image of $a_b$ in $\Bbbk$. We seek such an $f$ for
which the coefficients $\overline a_b$ are not all zero.

We distinguish the coefficient homomorphism
\[
 \eta\colon R=\Z[B]\longrightarrow\Bbbk[B],\qquad
 \sum_b a_bX^b\longmapsto\sum_b\overline a_bX^b,
\]
from the evaluation homomorphism
\[
 \operatorname{ev}_{\chi_{\mathfrak p}}\colon\Bbbk[B]\longrightarrow\Bbbk,
 \qquad \sum_b c_bX^b\longmapsto\sum_b c_b\chi_{\mathfrak p}(b).
\]
The former changes the coefficients while leaving the monomials
unchanged. The latter evaluates the monomials at the character
$\chi_{\mathfrak p}$. These homomorphisms fit into the following
commutative diagram.
\[
\begin{tikzcd}[column sep=3.5em,row sep=2em]
 R \arrow[r,"\eta"] \arrow[d,two heads,"\mathrm{pr}"'] &
 \Bbbk[B] \arrow[r,hook] \arrow[d,"\operatorname{ev}_{\chi_{\mathfrak p}}"] &
 L_{\Bbbk}=\Frac(\Bbbk[B])\\
 R/\mathfrak p \arrow[r,hook] & \Bbbk &
\end{tikzcd}
\]
The square commutes since both composites send $X^b$ to
$\chi_{\mathfrak p}(b)$ and agree on $\Z$. Moreover,
\[
\begin{aligned}
 \ker(R\longrightarrow L_{\Bbbk})&=(\mathfrak p\cap\Z)R,\\
 \ker(R\longrightarrow\Bbbk)&=\mathfrak p.
\end{aligned}
\]
The first equality follows from the linear independence of the
monomials $X^b$ over $\Bbbk$. The second follows from the inclusion
$R/\mathfrak p\hookrightarrow\Bbbk$.

\begin{lemma}\label{lem:coefficient}
There is a Laurent polynomial $f=\sum_{b\in S}a_bX^b$ in $\mathfrak a$
for which at least one coefficient has nonzero image in $\Bbbk$.
\end{lemma}

\begin{proof}
Put $\mathfrak q=(\mathfrak p\cap\Z)R$. This is a prime ideal,
since $R/\mathfrak q$ embeds in $\Bbbk[B]$. The fraction field
$\kappa(\mathfrak q)$ of $R/\mathfrak q$ embeds in $L_{\Bbbk}$ by the upper row of the
diagram. Proposition~\ref{prop:generic-vanishing} gives
\[
 (M\otimes_R\kappa(\mathfrak q))
       \otimes_{\kappa(\mathfrak q)}L_{\Bbbk}
       \simeq M\otimes_R L_{\Bbbk}=0 .
\]
Since a nonzero vector space remains nonzero after extending its
field of scalars, we have
\[
 M\otimes_R\kappa(\mathfrak q)=0.
\]
Under the natural identification
\[
 M\otimes_R\kappa(\mathfrak q)
 \simeq M_{\mathfrak q}/\mathfrak q M_{\mathfrak q},
\]
it follows that
\[
 M_{\mathfrak q}=\mathfrak q M_{\mathfrak q}.
\]
Since $M_{\mathfrak q}$ is finitely generated over the local ring
$R_{\mathfrak q}$, Nakayama's lemma gives $M_{\mathfrak q}=0$.

Choose generators $v_1,\ldots,v_t$ of $M$ over $R$. Since each $v_i$
has zero image in $M_{\mathfrak q}$, there exists an
$f_i\in R\setminus\mathfrak q$ such that $f_i v_i=0$. Put
\[
 f=f_1\cdots f_t.
\]
Then $f$ annihilates every generator of $M$, so $f\in\mathfrak a$.
Since $\mathfrak q$ is prime, $f\notin\mathfrak q=\ker\eta$.
Thus $\eta(f)\ne0$, as required.
\end{proof}

When $\mathfrak p\cap\Z=(p)$ for a rational prime $p$,
Lemma~\ref{lem:coefficient} gives an element of $\mathfrak a$
having at least one coefficient prime to $p$. This is where we use
Proposition~\ref{prop:generic-vanishing} in positive characteristic.
The choice of $f$ may depend on $\mathfrak p$.

We next use the braid group action on $R$ to obtain further relations
among the values of $\chi_{\mathfrak p}$ when $\mathfrak p$ is a
minimal prime over $\mathfrak a$.

\subsection{The half twists}\label{sec4:symmetry}

We now restrict our attention to the minimal primes over
$\mathfrak a$. Our aim is to show that the corresponding characters
$\chi_{\mathfrak p}$ take values in the roots of unity. To this end,
we first describe the action of the half twists on $B$ and the
induced action on $R=\Z[B]$.

For $1\le i<m$ let $\sigma_i$ be the half twist which carries the
spoke of $w_i$ in Figure~\ref{fig:meridians} to the spoke of $w_{i+1}$.
It is supported in a disk which meets only these two spokes, so it
preserves the word $x_ix_{i+1}$ and fixes the other meridians. Thus
\[
 \sigma_i(x_i)=x_{i+1},\qquad
 \sigma_i(x_{i+1})=x_{i+1}^{-1}x_ix_{i+1}.
\]
Recall from \eqref{sec2:eq-epsilon} that the sign of each summand
in $\epsilon(w)$ depends only on the position of the corresponding
letter in $w$. Since both words on the right have odd length, these
substitutions preserve the parity of the positions of the subsequent
letters. Moreover, when the word $x_{i+1}^{-1}x_ix_{i+1}$ begins in
an odd position, its contribution to the alternating sum is
\[
 e_{i+1}-e_i+e_{i+1}=2e_{i+1}-e_i.
\]
Thus the action of $\sigma_i$ on $B$ is the restriction of the
automorphism of $\Z^m$ given by
\[
 e_i\longmapsto e_{i+1},\qquad
 e_{i+1}\longmapsto 2e_{i+1}-e_i,
\]
fixing the remaining basis vectors.

The elements $z_i=e_i-e_{i+1}$, $1\le i<m$, form a basis of $B$. Give
$B$ the alternating pairing with $\pair{z_i}{z_{i+1}}=1$ and
$\pair{z_i}{z_j}=0$ for $|i-j|>1$. Its matrix has determinant one by
induction on its even size $m-1$, expanding along the first row and
then the first column. It follows from the preceding description
of the action of $\sigma_i$ that
\[
\begin{aligned}
 \sigma_i(z_{i-1})&=z_{i-1}+z_i,\\
 \sigma_i(z_i)&=z_i,\\
 \sigma_i(z_{i+1})&=z_{i+1}-z_i,
\end{aligned}
\]
whenever the corresponding indices are defined, and that $\sigma_i$
fixes all other basis vectors. Thus $\sigma_i$ acts on $B$ by the
transvection
\[
 \tau_i(b)=b+\pair{b}{z_i}z_i .
\]
Under the isomorphism $\lambda$ of Lemma~\ref{lem:filled-basis}, $z_i$
is the class of the closed curve over the arc from $w_i$ to $w_{i+1}$
between the two spokes, and $\sigma_i$ lifts to a Dehn twist about this
curve. All these twists have the same sign. Comparing the formula for
$\tau_i$ with the action of a twist on homology, we see that the pairing
is the intersection form of $C$ up to a common sign. We do not use this
description in the proof.

We also denote by $\tau_i$ the automorphism of $R$ defined by
\[
 X^b\longmapsto X^{\tau_i(b)}.
\]
By Lemma~\ref{lem:semilinear} and the observation following its
proof, $\tau_i$ preserves $\mathfrak a$. Since $R$ is Noetherian,
there are only finitely many minimal primes over $\mathfrak a$,
and each $\tau_i$ permutes them. Choose a positive integer $r$
divisible by the orders of all these permutations. Then
\[
 \tau_i^r(\mathfrak p)=\mathfrak p
\]
for every $1\le i<m$ and every minimal prime $\mathfrak p$ over
$\mathfrak a$.

\begin{proposition}\label{prop:character-torsion}
Let $\mathfrak p$ be a minimal prime over $\mathfrak a$. Then
$\chi_{\mathfrak p}(b)$ has finite order for every $b\in B$.
\end{proposition}

\begin{proof}
Put $\chi=\chi_{\mathfrak p}$. We first show that $\chi(z_i)$ has
finite order for some $i$. We then use the action of the neighboring
transvections to show that the same holds for every basis vector.

Suppose, to the contrary, that $\chi(z_i)$ has infinite order for
every $i$. Fix $i$ and let
\[
 f'=\sum_b a'_bX^b\in\mathfrak p.
\]
For each $s\in\Z$, put
\[
 f'_s=\sum_{\pair{b}{z_i}=s}a'_bX^b.
\]
Thus $f'=\sum_s f'_s$. We claim that $f'_s\in\mathfrak p$ for
every $s$. See Figure~\ref{fig:heights}.

For $j\ge0$ we
have $\tau_i^{rj}f'\in\mathfrak p$ and
$\tau_i^{rj}b=b+rj\pair{b}{z_i}z_i$. Evaluation at $\chi$ gives
\begin{equation}\label{eq:character-sums}
 \sum_s\bigl(\chi(z_i)^{rs}\bigr)^j\,f'_s(\chi)=0\qquad(j\ge0),
\end{equation}
where $f'_s(\chi)$ is the image of $f'_s$ in $\Bbbk$. Let
$s_1,\ldots,s_d$ be the distinct values of $\pair{b}{z_i}$ occurring
among the exponents of $f'$. Since $\chi(z_i)$ has infinite order,
the elements
\[
 \chi(z_i)^{rs_1},\ldots,\chi(z_i)^{rs_d}
\]
are pairwise distinct. Taking $j=0,\ldots,d-1$ in
\eqref{eq:character-sums}, we obtain a homogeneous system of linear
equations in
\[
 f'_{s_1}(\chi),\ldots,f'_{s_d}(\chi)
\]
whose coefficient matrix is an invertible Vandermonde matrix.
Thus $f'_s(\chi)=0$ for every $s$. Since the kernel of
$\operatorname{ev}_\chi\circ\eta\colon R\to\Bbbk$ is $\mathfrak p$,
as observed in Subsection~\ref{sec4:two-maps}, we have
$f'_s\in\mathfrak p$, proving the claim.

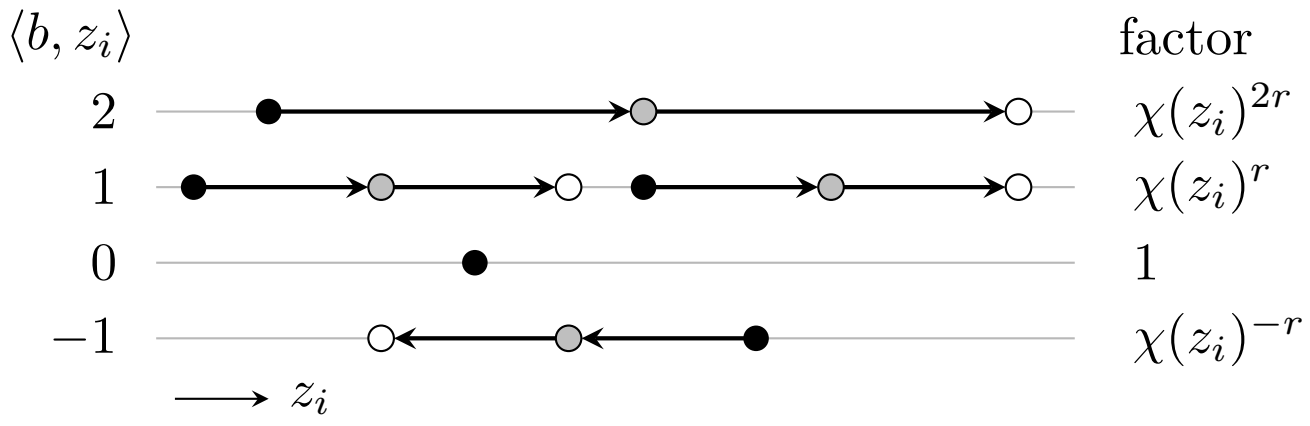
\begin{figure}[htbp]
\centering
\begin{tikzpicture}[x=.62cm,y=.5cm,font=\small,>=stealth]
 \foreach \y/\l in {-1/-1,0/0,1/1,2/2} {\draw[black!28,thin] (-4.4,\y)--(5.4,\y); \node[left] at (-4.6,\y) {$\l$};}
 \node[left] at (-4.4,3) {$\pair{b}{z_i}$};
 \draw[->] (-4.2,-1.8)--(-3.2,-1.8) node[right] {$z_i$};
 \draw[->,thick] (2,-1)--(.14,-1);   \draw[->,thick] (0,-1)--(-1.86,-1);
 \draw[->,thick] (-4,1)--(-2.14,1);  \draw[->,thick] (-2,1)--(-.14,1);
 \draw[->,thick] (.8,1)--(2.66,1);   \draw[->,thick] (2.8,1)--(4.66,1);
 \draw[->,thick] (-3.2,2)--(.66,2);  \draw[->,thick] (.8,2)--(4.66,2);
 \foreach \x/\y in {2/-1,-1/0,-4/1,.8/1,-3.2/2} \node[figpt,inner sep=1.7pt] at (\x,\y) {};
 \foreach \x/\y in {0/-1,-2/1,2.8/1,.8/2} \node[figopen,inner sep=1.7pt,fill=black!25] at (\x,\y) {};
 \foreach \x/\y in {-2/-1,0/1,4.8/1,4.8/2} \node[figopen,inner sep=1.7pt] at (\x,\y) {};
 \foreach \y/\l in {-1/{\chi(z_i)^{-r}},0/{1},1/{\chi(z_i)^{r}},2/{\chi(z_i)^{2r}}} \node[right] at (5.8,\y) {$\l$};
 \node[right] at (5.65,3) {factor};
\end{tikzpicture}
\caption{The exponents of an element of $\mathfrak p$ (filled) and their
images under $\tau_i^r$ (grey) and $\tau_i^{2r}$ (open). Each application
of $\tau_i^r$ multiplies the value of a monomial at $\chi$ by the factor
on the right.}
\label{fig:heights}
\end{figure}

Take $f=\sum_{b\in S}a_bX^b$ as in Lemma~\ref{lem:coefficient}.
Since $f\in\mathfrak a\subseteq\mathfrak p$, we may apply the
preceding claim successively for $i=1,\ldots,m-1$. At each step,
every sum obtained in the previous step still belongs to
$\mathfrak p$. Consequently, $\mathfrak p$ contains the sum of
all terms of $f$ whose exponents have prescribed pairings with
$z_1,\ldots,z_{m-1}$.

Since the pairing is nondegenerate and the $z_i$ form a basis of $B$,
these pairings determine the exponent $b$ uniquely. Thus
$a_bX^b\in\mathfrak p$ for every $b\in S$. As $X^b$ is a unit, we
have $a_b\in\mathfrak p$ for every $b\in S$, contradicting the choice
of $f$.

We have shown that $\chi(z_i)^n=1$ for some $i$ and some positive
integer $n$. Let $|i-j|=1$. Then $X^{nz_i}-1\in\mathfrak p$.
Since $\tau_j^r$ preserves $\mathfrak p$ and $\pair{z_i}{z_j}=\pm1$,
we obtain
\[
 \tau_j^r(X^{nz_i}-1)=X^{nz_i\pm nrz_j}-1\in\mathfrak p.
\]
Evaluating at $\chi$ gives
\[
 1=\chi(z_i)^n\chi(z_j)^{\pm nr}=\chi(z_j)^{\pm nr}.
\]
Hence $\chi(z_j)$ also has finite order. Repeating this argument
along the chain $z_1,\ldots,z_{m-1}$, we conclude that every
$\chi(z_j)$ has finite order. Since the $z_j$ generate $B$, the
assertion follows.
\end{proof}

\subsection{Proof of Theorem~\ref{intro:local}}\label{sec4:integral-descent}

Recall that the elements $b_i=e_i-e_1$, $2\le i\le m$, form a
basis of $B$ and that $t_i=X^{b_i}$. For each minimal prime
$\mathfrak p$ over $\mathfrak a$,
Proposition~\ref{prop:character-torsion} shows that the character
\[
 \chi_{\mathfrak p}\colon B\longrightarrow\kappa(\mathfrak p)^\times
\]
has finite image, since each of the finitely many generators
$\chi_{\mathfrak p}(b_i)$ has finite order.

Since there are only finitely many minimal primes over
$\mathfrak a$, we may choose a positive integer $n$ divisible by
the orders of all the $\chi_{\mathfrak p}(b_i)$ as $\mathfrak p$
and $i$ vary.

By the definition of $\chi_{\mathfrak p}$, the image of $t_i^n-1$
in $\kappa(\mathfrak p)$ is
\[
 \chi_{\mathfrak p}(b_i)^n-1=0.
\]
Since $R/\mathfrak p$ embeds in $\kappa(\mathfrak p)$, it follows
that $t_i^n-1\in\mathfrak p$. Thus
\[
 t_i^n-1\in\bigcap_{\mathfrak p\text{ minimal over }\mathfrak a}
                 \mathfrak p=\sqrt{\mathfrak a}.
\]
By the definition of the radical, some positive power of each
$t_i^n-1$ belongs to $\mathfrak a$. Taking the maximum of these
finitely many exponents, we obtain a positive integer $e$ such that
\begin{equation}\label{eq:monic-relations}
             (t_i^n-1)^e\in\mathfrak a,\qquad 2\le i\le m .
\end{equation}
By \eqref{eq:monic-relations}, the image of each $t_i$ in
$R/\mathfrak a$ satisfies the polynomial equation
\[
 (t_i^n-1)^e=0.
\]
Since the leading coefficient is $1$, we may express $t_i^{ne}$ as
an integral linear combination of
\[
 1,t_i,\ldots,t_i^{ne-1}.
\]
Moreover, since the constant term is $(-1)^e$, multiplying the
equation by $t_i^{-1}$ allows us to express $t_i^{-1}$ as an
integral linear combination of the same powers.

It follows that the monomials
\[
 t_2^{j_2}\cdots t_m^{j_m},\qquad 0\le j_i<ne,
\]
generate $R/\mathfrak a$ as an abelian group.

Finally, by Lemma~\ref{lem:module-finite}, $M$ is finitely generated
over $R$. Choose $R$-module generators $v_1,\ldots,v_t$ of $M$.
Since the action of $R$ on $M$ factors through $R/\mathfrak a$,
these elements also generate $M$ over $R/\mathfrak a$. Consequently,
the finitely many elements
\[
 t_2^{j_2}\cdots t_m^{j_m}v_k,\qquad
 0\le j_i<ne,\quad 1\le k\le t,
\]
generate $M$ as an abelian group. This proves
Theorem~\ref{intro:local}.

By Lemma~\ref{lem:point-pushing-image}, the subgroup $I_\alpha$
of $H_1(\SI_g;\Z)$ is now finitely generated for every cut $\alpha$.
We use this consequence in the proof of Theorem~\ref{intro:global}.

\section{Symmetric separating twists and bounded generation}
\label{sec:global}

In this section we prove Theorem~\ref{intro:global}. By
Lemma~\ref{bg:twist-generators}, there are symmetric separating
curves $d_1,\ldots,d_r$ such that
\[
 H_1(\SI_g;\Z)=\sum_{i=1}^r\Z[G_g]\,[T_{d_i}].
\]
It remains to prove that $H_1(\SI_g;\Z)$ is finitely generated
as an abelian group.

For a symmetric nonseparating curve $\alpha$ obtained by
lifting an arc, let $I_\alpha$ be the image of the map
\[
 H_1(K;\Z)\longrightarrow H_1(\SI_g;\Z)
\]
induced by inclusion. By Lemma~\ref{lem:point-pushing-image},
this map factors through $H_1(K;\Z)_J$, so $I_\alpha$ is finitely
generated by Theorem~\ref{intro:local}.

There are infinitely many choices of $\alpha$, so this alone
does not imply finite generation of the sum of the $I_\alpha$. For each symmetric
separating curve $d$ and each $z\in H_{\Z}$, finitely many cuts
suffice to study the classes
\[
 \tau_z^{2j}[T_d],\qquad j\in\Z.
\]

Let $\psi$ be an automorphism of an abelian group and let $x$ be an
element of this group. We denote by
\[
 \langle\psi^{\Z}x\rangle=\sum_{j\in\Z}\Z\psi^jx
\]
the subgroup generated by the orbit of $x$ under $\psi$. We say that
$\psi$ acts \emph{locally finitely} if this subgroup is finitely
generated for every $x$. Note that the orbit itself may be infinite.

The main step is Proposition~\ref{prop:local-action}, which asserts
that $\tau_z^2$ acts locally finitely on $H_1(\SI_g;\Z)$ for every
$z\in H_{\Z}$.

Fix a symmetric separating curve $d$ and put $x=[T_d]$.
The two sides of $d$ give the orthogonal decomposition
\[
 H_{\Z}=U\perp V.
\]
Write $z=u+w$, where $u\in U$ and $w\in V$. We first show that
$\tau_u^2$ and $\tau_w^2$ fix $x$. It remains to study the factor of
$\tau_z^2$ involving both $u$ and $w$.

Choose bases of $U$ and $V$ represented by lifts of arcs.
For basis vectors $u$ and $w$, we lift this factor to a mapping
class which becomes trivial after cutting along the curve $\alpha$
representing $u$, capping, and forgetting the centers. Its powers
change $x$ only by elements of $I_\alpha$. We keep the cut fixed
to treat arbitrary $w\in V$ and then combine finitely many cuts
to treat arbitrary $u\in U$.

In Subsection~\ref{sec5:transfer}, we use bounded generation to
deduce Theorem~\ref{intro:global}. We conclude the section with the
proof of Corollary~\ref{intro:burau}.

\subsection{Differences of conjugates}

At the end of Subsection~\ref{sec2:cut}, we compared a symmetric
separating twist $T_d$ with its conjugates by a mapping class which
becomes trivial after cutting, capping, and forgetting the cap
centers. We now extend this observation to an arbitrary element of
$J$.

Recall from Subsection~\ref{bg:torelli} that, for $f\in\Delta_g$ and
$s\in\SI_g$, the action of $\rho_g(f)$ on $H_1(\SI_g;\Z)$ is given by
\[
 \rho_g(f)[s]=[fsf^{-1}].
\]
We shall also write $f[s]$ for $\rho_g(f)[s]$.

\begin{lemma}\label{lem:orbit-difference}
Let $\alpha$ be as in Section~\ref{sec:point-pushing} and
$s\in J$. If $f\in\Delta_g(\vec\alpha)$ and $\operatorname{Cut}(f)=1$, then
\[
        f^j[s]-[s]\in I_\alpha\qquad(j\in\Z).
\]
In particular, $\langle f^{\Z}[s]\rangle$ is finitely generated.
\end{lemma}

\begin{proof}
Recall from Subsection~\ref{sec2:cut} that
\[
 J=\Delta_g(\vec\alpha)\cap\SI_g,\qquad
 K=\ker(\operatorname{Cut}|_J).
\]
Since $\SI_g$ is normal in $\Delta_g$, the subgroup $J$ is normal
in $\Delta_g(\vec\alpha)$. Thus $f^jsf^{-j}\in J$ for every $j\in\Z$.
Moreover, since $\operatorname{Cut}(f)=1$, we have
\[
\begin{aligned}
 \operatorname{Cut}(f^jsf^{-j})
   &=\operatorname{Cut}(f)^j\operatorname{Cut}(s)\operatorname{Cut}(f)^{-j}\\
   &=\operatorname{Cut}(s).
\end{aligned}
\]
It follows that
\[
 f^jsf^{-j}s^{-1}\in K.
\]
Passing to the abelianization of $\SI_g$ and using the definition
of $I_\alpha$, we obtain
\[
 f^j[s]-[s]=[f^jsf^{-j}s^{-1}]\in I_\alpha.
\]
Consequently,
\[
 \langle f^{\Z}[s]\rangle\subseteq\Z\cdot[s]+I_\alpha.
\]
Since $I_\alpha$ is finitely generated by Theorem~\ref{intro:local}
and Lemma~\ref{lem:point-pushing-image}, the right-hand side is a
finitely generated abelian group. Every subgroup of a finitely
generated abelian group is finitely generated, proving the assertion.
\end{proof}

We shall apply Lemma~\ref{lem:orbit-difference} with $s=T_d$, where
$d$ is a symmetric separating curve disjoint from $\alpha$. Note
that the lemma requires $\operatorname{Cut}(f)=1$, but imposes no
such condition on $T_d$. Indeed, as explained in
Subsection~\ref{sec2:cut}, the twist $\operatorname{Cut}(T_d)$ may
be nontrivial, as illustrated in the lower row of
Figure~\ref{fig:cut-cap}.

\subsection{Transvections on the two sides of a separating curve}
\label{sec5:sides}

Fix an essential symmetric separating curve $d$ and put $x=[T_d]$.
In this subsection we show that, whenever $z\in H_{\Z}$ belongs to
the first homology of either side of $d$, the square of the
transvection $\tau_z$ fixes $x$.

Recall from Subsection~\ref{bg:curves} that the Dehn twist about a
symmetric curve of homology class $z$ acts on $H_{\Z}$ by the
transvection
\[
 \tau_z(y)=y+\pair{y}{z}z.
\]
Since the intersection pairing is alternating, we have
$\pair{\tau_z(y)}{z}=\pair{y}{z}$ for every $z\in H_{\Z}$. Moreover,
every element of $\Sp(H_{\Z})$ preserves the intersection pairing.
It follows that
\begin{equation}\label{eq:transvections}
\begin{aligned}
 \tau_z^j(y)&=y+j\pair{y}{z}z,\\
 \gamma\tau_z\gamma^{-1}&=\tau_{\gamma z}
\end{aligned}
\end{equation}
for every $j\in\Z$ and $\gamma\in\Sp(H_{\Z})$.
By Subsection~\ref{bg:braid},
\[
 \tau_z^2\in\Sp(H_{\Z})[2]\subseteq G_g
\]
for every $z\in H_{\Z}$. Thus $\tau_z^2$ acts on $H_1(\SI_g;\Z)$.

Let $U$ and $V$ denote the integral first homology groups of the
two sides of $d$. Since $d$ is separating, the inclusions of the two
sides into $\Sigma_g$ induce a direct sum decomposition
\[
 H_{\Z}=U\oplus V.
\]
Classes belonging to different summands can be represented by disjoint
cycles. Thus the decomposition is orthogonal with respect to the
intersection pairing, and we write
\[
 H_{\Z}=U\perp V.
\]

Recall from Subsection~\ref{bg:curves} that each side of $d$ is a
double cover of a disk branched at $2k+1$ points, where $k\ge1$ is
the genus of the side. Choose an embedded interval in the disk
passing through all the branch points, with its endpoints at two
of them. The branch points divide the interval into $2k$ subintervals.

The inverse image of each subinterval is a symmetric nonseparating
curve. Two successive curves meet transversely in a single point
lying over their common endpoint, and any two nonsuccessive curves
are disjoint.

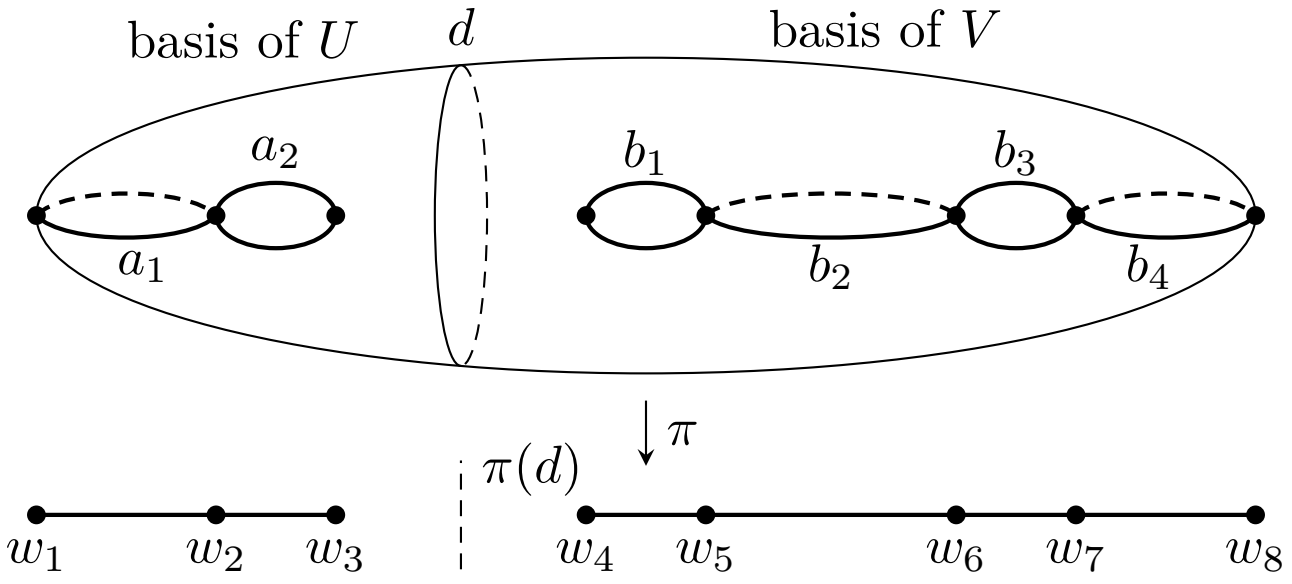
\begin{figure}[htbp]
\centering
\begin{tikzpicture}[x=1cm,y=1cm,scale=.72,font=\small,>=stealth]
 \draw (0,0) ellipse (5.6 and 1.45);
 \draw (-1.7,1.381) arc (90:270:.24 and 1.381);
 \draw[densely dashed] (-1.7,1.381) arc (90:-90:.24 and 1.381);
 \node[above] at (-1.7,1.38) {$d$};
 \foreach \x in {-3.4,0,3.4} \draw[thick] (\x,0) ellipse (.55 and .3);
 \foreach \a/\b in {-5.6/-3.95,.55/2.85,3.95/5.6}{
   \draw[thick] (\a,0) .. controls +(.25,-.27) and +(-.25,-.27) .. (\b,0);
   \draw[thick,densely dashed] (\a,0) .. controls +(.25,.27) and +(-.25,.27) .. (\b,0);}
 \foreach \x/\y/\n in {-4.62/-.47/a_1,-3.4/.58/a_2,0/.58/b_1,1.7/-.47/b_2,3.4/.58/b_3,4.62/-.47/b_4}
   \node at (\x,\y) {$\n$};
 \foreach \x in {-5.6,-3.95,-2.85,-.55,.55,2.85,3.95,5.6} \node[figpt] at (\x,0) {};
 \node at (-3.7,1.62) {basis of $U$};
 \node at (2.2,1.72) {basis of $V$};
 \draw[->] (0,-1.7)--(0,-2.3) node[midway,right] {$\pi$};
 \begin{scope}[yshift=-2.75cm]
  \draw[thick] (-5.6,0)--(-2.85,0) (-.55,0)--(5.6,0);
  \draw[densely dashed] (-1.7,-.5)--(-1.7,.5);
  \node[right] at (-1.7,.42) {$\pi(d)$};
  \foreach \x/\n in {-5.6/1,-3.95/2,-2.85/3,-.55/4,.55/5,2.85/6,3.95/7,5.6/8}{
    \node[figpt] at (\x,0) {};
    \node[below] at (\x,-.04) {$w_{\n}$};}
 \end{scope}
\end{tikzpicture}
\caption{The two chains for $g=3$, labelled by their classes, above the
two intervals.}
\label{fig:chains}
\end{figure}

The disk retracts onto the interval with the branch points fixed.
As in the proof of Lemma~\ref{lem:filled-basis}, this gives a
deformation retraction of the side onto the inverse image of the
interval. This inverse image is a chain of $2k$ circles, each
successive circle meeting the union of the preceding ones in a
single point. Thus, after choosing orientations, the homology
classes of these curves form an integral basis of the first homology
of the side. We refer to the bases of $U$ and $V$ obtained in this
way as \emph{chain bases}. See Figure~\ref{fig:chains} for the case
$g=3$.

We shall use these chain bases to choose the curves along which we cut.

For any $u\in U$ and $w\in V$ we have
\begin{equation}\label{eq:side-fixed}
                      \tau_u^2 x=x,\qquad \tau_w^2 x=x .
\end{equation}

To prove \eqref{eq:side-fixed}, it suffices to realize each of these
squares by an element of $\Delta_g$ supported on the corresponding
side of $d$. Indeed, if $f\in\Delta_g$ is supported on one side of
$d$, then $f$ preserves the isotopy class of $d$. Hence
\[
\begin{aligned}
 \rho_g(f)x&=[fT_df^{-1}]\\
           &=[T_{f(d)}]\\
           &=[T_d]=x.
\end{aligned}
\]

Consider $u\in U$, and let $k$ be the genus of the corresponding
side of $d$.

Suppose first that $k\ge2$. By \eqref{eq:transvections}, the
restriction of $\tau_u^2$ to $U$ belongs to $\Sp(U)[2]$. By
A'Campo's theorem in the formulation of Brendle and Margalit
\cite[Theorem~3.3(1)]{braid}, this restriction is induced by the
boundary-fixing lift of a pure braid on the $2k+1$ branch points.
Extending this lift by the identity on the other side of $d$, we
obtain an element of $\Delta_g$ inducing $\tau_u^2$ on $H_{\Z}$,
since $\tau_u^2$ acts trivially on $V$ by orthogonality.

Suppose now that $k=1$. Let $a_1,a_2$ be the classes of the two
curves of the chain basis of $U$. The Dehn twists about these curves
belong to $\Delta_g$, are supported on this side of $d$, and induce
the transvections $\tau_{a_1}$ and $\tau_{a_2}$, respectively. Since
\[
 \pair{a_1}{a_2}=\pm1,
\]
these transvections generate $\mathrm{SL}_2(\Z)$. Thus a product of
powers of the two Dehn twists induces the required square $\tau_u^2$.

The same argument applies to $w\in V$, proving \eqref{eq:side-fixed}.

\subsection{A lift supported over four branch points}
\label{sec5:four}

Write $z=u+w$, where $u\in U$ and $w\in V$. By \eqref{eq:side-fixed},
both $\tau_u^2$ and $\tau_w^2$ fix $x=[T_d]$. To determine the action
of $\tau_z^2$ on $x$, we introduce the \emph{mixed transvection}
\[
 E_{u,w}=\tau_{u+w}\tau_u^{-1}\tau_w^{-1}.
\]
Since $U$ and $V$ are orthogonal, the vectors $u$, $w$ and $u+w$ are
pairwise orthogonal. Thus the three transvections in the above
expression commute. Expanding their product gives
\begin{equation}\label{eq:mixed}
  E_{u,w}(y)=y+\pair{y}{u}w+\pair{y}{w}u,\qquad
  \tau_{u+w}^2=\tau_u^2\tau_w^2E_{u,w}^2 .
\end{equation}
Each square lies in $G_g$, so $E_{u,w}^2\in G_g$ as well. Since
$\tau_u^2$ and $\tau_w^2$ fix $x$ by \eqref{eq:side-fixed} and
commute with $E_{u,w}^2$, we have
\[
                \tau_z^{2j}x=E_{u,w}^{2j}x \qquad(j\in\Z).
\]

We first consider the case in which $u=v_\alpha=[\alpha]$ and
$w=v_\beta=[\beta]$, where $\alpha$ and $\beta$ are curves belonging
to the chains constructed in Subsection~\ref{sec5:sides} on the two
sides of $d$. Since $\alpha$ is disjoint from $d$, we have $T_d\in J$.
To apply Lemma~\ref{lem:orbit-difference}, we seek a lift of
$E_{v_\alpha,v_\beta}^2$ to $\Delta_g(\vec\alpha)$ which becomes
trivial under $\operatorname{Cut}$.

\begin{lemma}\label{lem:four}
Let $\alpha$ and $\beta$ be oriented curves in the chains
defining the bases of $U$ and $V$, respectively. Put
$v_\alpha=[\alpha]$ and $v_\beta=[\beta]$. There is an element
$f\in\Delta_g(\vec\alpha)$ with $\operatorname{Cut}(f)=1$ and
$\rho_g(f)=E_{v_\alpha,v_\beta}^2$.
\end{lemma}

\begin{proof}
The idea is to construct two disjoint simple closed curves $c_1,c_2$
whose homology classes agree up to sign and satisfy
\[
 [c_1]=\pm(v_\alpha+v_\beta)
 \quad\text{or}\quad
 [c_1]=\pm(v_\alpha-v_\beta).
\]
The product of the Dehn twists about these curves will induce the
first factor in the expression
\[
 E_{v_\alpha,\pm v_\beta}^2
 =\tau_{v_\alpha\pm v_\beta}^2\tau_{v_\alpha}^{-2}\tau_{v_\beta}^{-2}.
\]
We shall arrange that, after cutting along $\alpha$, capping, and
forgetting the cap centers, both $c_1$ and $c_2$ become isotopic
to $\beta$.

Let $\bar\alpha$ and $\bar\beta$ be the arcs downstairs with lifts
$\alpha$ and $\beta$, and let $D_\alpha$ and $D_\beta$ be disjoint small
disks about them. Each contains exactly two branch points.
The disks lie on opposite sides of $\pi(d)$. In each of these
sides choose an arc from the boundary of the small disk to a common
point of $\pi(d)$, avoiding the other branch points. Thicken the
union of the arcs to a band joining the two disks. A slightly larger
regular neighborhood $D_{\alpha\beta}$ of their union with the band is a disk
containing precisely the four chosen branch points. See
Figure~\ref{fig:four-downstairs}.

\begin{figure}[htbp]
\centering
\begin{tikzpicture}[x=.78cm,y=.76cm,font=\small,thick]
 \draw[fill=black!6]
 (-4.35,0) .. controls (-4.35,1.55) and (-2.66,2.02) .. (-1.64,1.02)
 .. controls (-1.10,.49) and (-.75,.52) .. (0,.52)
 .. controls (.75,.52) and (1.10,.49) .. (1.64,1.02)
 .. controls (2.66,2.02) and (4.35,1.55) .. (4.35,0)
 .. controls (4.35,-1.55) and (2.66,-2.02) .. (1.64,-1.02)
 .. controls (1.10,-.49) and (.75,-.52) .. (0,-.52)
 .. controls (-.75,-.52) and (-1.10,-.49) .. (-1.64,-1.02)
 .. controls (-2.66,-2.02) and (-4.35,-1.55) .. (-4.35,0) -- cycle;
 \draw[thin,densely dashed] (-1.84,.28)--(1.84,.28) (-1.84,-.28)--(1.84,-.28);
 \foreach \x/\v in {-2.87/\alpha,2.87/\beta}{
   \draw[fill=black!14] (\x,0) ellipse (1.07 and 1.07);
   \draw[very thick] (\x-.55,0) -- (\x+.55,0);
   \node[figpt] at (\x-.55,0) {}; \node[figpt] at (\x+.55,0) {};
   \node at (\x,.55) {$D_{\v}$};
   \node at (\x,-.44) {$\bar{\v}$};
 }
 \draw[densely dashed] (0,-1.63) -- (0,1.63) node[above] {$\pi(d)$};
 \node at (.87,0) {band};
 \draw[thin] (-4.06,1.35) node[above left] {$\partial D_{\alpha\beta}$} -- (-3.88,1.12);
 \foreach \x/\y in {-1.15/-1.35,1.15/1.4,1.15/-1.35,4.85/-.95}
   \node[figpt,gray] at (\x,\y) {};
\end{tikzpicture}
\caption{The disk $D_{\alpha\beta}$ when $g=3$. The other branch points
are grey, and only the part of $\pi(d)$ near the band is shown.}
\label{fig:four-downstairs}
\end{figure}
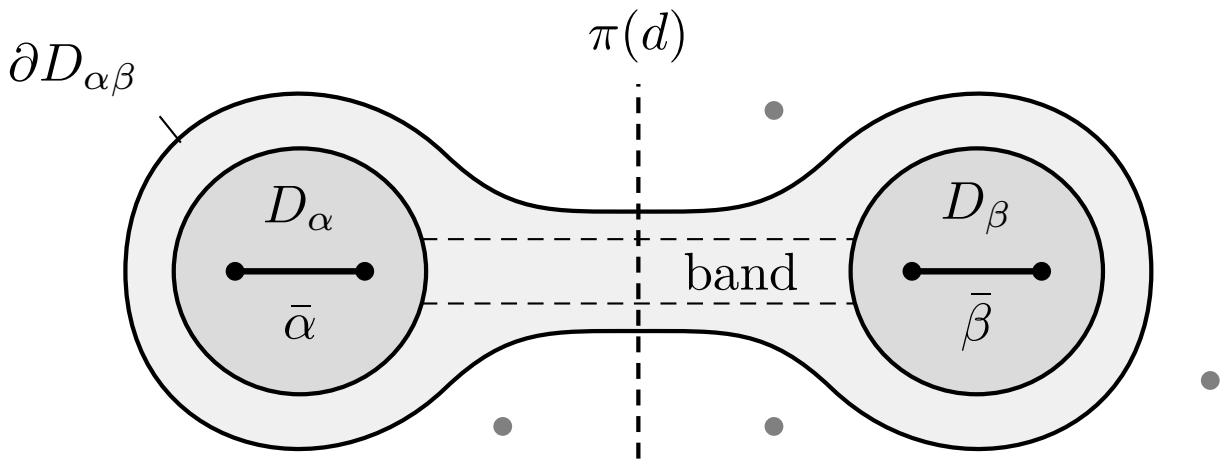

By the calculation in Subsection~\ref{bg:curves}, the inverse images
of $D_\alpha$ and $D_\beta$ are annuli with cores $\alpha$ and
$\beta$, respectively. The inverse image of $D_{\alpha\beta}$ is connected, has
Euler characteristic $2-4=-2$, and has two boundary components
$c_1,c_2$. It therefore has genus one.

The complement of the interiors of $D_\alpha$ and $D_\beta$ in
$D_{\alpha\beta}$ is a pair of pants. Its fundamental group is
generated by loops around the two inner boundary circles, joined to
a base point by access paths. Since each of these circles encloses
exactly two branch points, both loops have trivial monodromy. Thus
the inverse image of the pair of pants consists of two disjoint
pairs of pants.

For $i=1,2$, consider the lifted pair of pants containing $c_i$.
Denote its other two boundary circles by $\alpha_i$ and $\beta_i$,
where
\[
 \pi(\alpha_i)=\partial D_\alpha,\qquad
 \pi(\beta_i)=\partial D_\beta.
\]
With the induced boundary orientations, we have
\[
 [c_i]+[\alpha_i]+[\beta_i]=0.
\]
Since $\alpha_i$ and $\beta_i$ are parallel to $\alpha$ and $\beta$,
respectively, it follows that
\[
 [c_1]=\pm v_\alpha\pm v_\beta.
\]
Moreover, since $c_1$ and $c_2$ constitute the oriented boundary
of $\pi^{-1}(D_{\alpha\beta})$, we have
\[
 [c_2]=-[c_1].
\]
See Figure~\ref{fig:four-upstairs}.

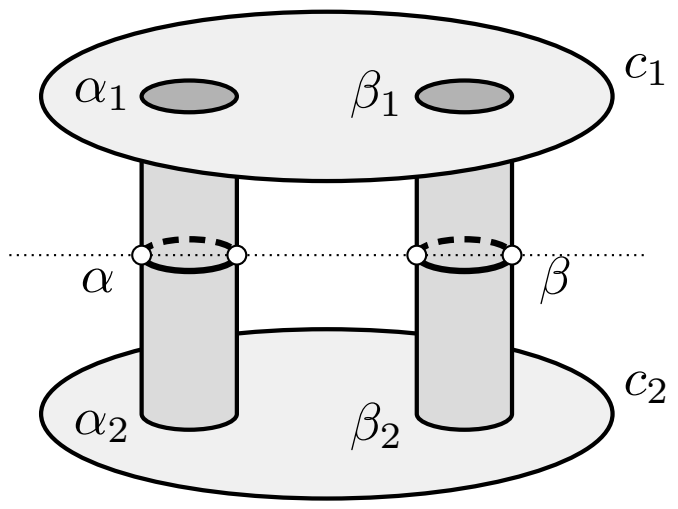
\begin{figure}[!htbp]
\centering
\begin{tikzpicture}[x=1cm,y=1cm,scale=.7,thick,font=\small,>=stealth]
 \draw[fill=black!6] (0,-1.5) ellipse (2.7 and .8);
 \foreach \y in {-1.3,1.3}{
   \fill[black!14] (\y-.45,1.5)--(\y-.45,-1.5) arc (180:360:.45 and .15)--(\y+.45,1.5)--cycle;
   \draw (\y-.45,1.5)--(\y-.45,-1.5) arc (180:360:.45 and .15)--(\y+.45,1.5);
   \draw[very thick] (\y-.45,0) arc (180:360:.45 and .15);
   \draw[very thick,densely dashed] (\y-.45,0) arc (180:0:.45 and .15);}
 \draw[fill=black!6] (0,1.5) ellipse (2.7 and .8);
 \foreach \y in {-1.3,1.3} \draw[fill=black!30] (\y,1.5) ellipse (.45 and .15);
 \node[right] at (2.6,1.75) {$c_1$};
 \node[right] at (2.6,-1.25) {$c_2$};
 \node at (-2.12,1.52) {$\alpha_1$};  \node at (.47,1.52) {$\beta_1$};
 \node at (-2.12,-1.62) {$\alpha_2$}; \node at (.47,-1.62) {$\beta_2$};
 \node[left] at (-1.8,-.24) {$\alpha$};
 \node[right] at (1.8,-.24) {$\beta$};
 \draw[thin,densely dotted] (-3,0)--(3,0);
 \foreach \y in {-1.75,-.85,.85,1.75} \node[figopen] at (\y,0) {};
\end{tikzpicture}
\caption{The inverse image of $D_{\alpha\beta}$, shaded as in
Figure~\ref{fig:four-downstairs}. The involution is the half turn about
the dotted axis, and the open circles are its fixed points.}
\label{fig:four-upstairs}
\end{figure}

This description suggests taking the product
\[
                 \Phi=T_{c_1}T_{c_2}T_\beta^{-2}T_\alpha^{-2}.
\]
The hyperelliptic involution $\iota_g$ interchanges $c_1$ and $c_2$
and preserves each of $\alpha$ and $\beta$ setwise. Since the four
curves are pairwise disjoint, their Dehn twists commute. Thus
\[
\begin{aligned}
 [\iota_g]\Phi[\iota_g]^{-1}
   &=T_{c_2}T_{c_1}T_\beta^{-2}T_\alpha^{-2}\\
   &=\Phi.
\end{aligned}
\]
Moreover, each of the four twists preserves the oriented isotopy
class of $\alpha$. Hence
\[
 \Phi\in\Delta_g(\vec\alpha).
\]

Choose $\eta\in\{1,-1\}$ such that
\[
 [c_1]=\pm(v_\alpha+\eta v_\beta).
\]
Since $[c_2]=-[c_1]$ and $\tau_{-z}=\tau_z$, the twists $T_{c_1}$
and $T_{c_2}$ induce the same transvection. Consequently,
\[
\begin{aligned}
 \rho_g(\Phi)
   &=\tau_{v_\alpha+\eta v_\beta}^2
     \tau_{v_\beta}^{-2}\tau_{v_\alpha}^{-2}\\
   &=E_{v_\alpha,\eta v_\beta}^2\\
   &=E_{v_\alpha,v_\beta}^{2\eta}.
\end{aligned}
\]
To see the last equality, observe from \eqref{eq:mixed} that
\[
 E_{v_\alpha,-v_\beta}-1=-(E_{v_\alpha,v_\beta}-1).
\]
The image of $E_{v_\alpha,v_\beta}-1$ is contained in the subgroup
generated by $v_\alpha$ and $v_\beta$, on which this operator
vanishes. Hence
\[
 (E_{v_\alpha,v_\beta}-1)^2=0,
\]
and therefore
\[
 E_{v_\alpha,-v_\beta}=E_{v_\alpha,v_\beta}^{-1}.
\]

Recall that cutting along $\alpha$ amounts to removing the interior
of the annulus $\pi^{-1}(D_\alpha)$, whose boundary components are
$\alpha_1$ and $\alpha_2$. For each $i=1,2$, capping $\alpha_i$ by
a disk with center $p_i$ turns the corresponding pair of pants into
an annulus bounded by $c_i$ and $\beta_i$, containing the marked
point $p_i$. Here $\{p_1,p_2\}=P$.

After forgetting the two marked points, these two annuli, together
with the annulus $\pi^{-1}(D_\beta)$, form a single annulus bounded
by $c_1$ and $c_2$ with core $\beta$. Thus $c_1,c_2$ and $\beta$
are isotopic on $C$. See Figure~\ref{fig:panels}.

\begin{figure}[!htbp]
\centering
\begin{tikzpicture}[x=1cm,y=1cm,scale=.7,thick,font=\small,>=stealth]
 \draw[fill=black!6] (0,-1.5) ellipse (2.7 and .8);
 \draw[thin,densely dashed] (-1.3,-1.5) ellipse (.45 and .15);
 \node[figpt] at (-1.3,-1.5) {};
 \fill[black!14] (.85,1.5)--(.85,-1.5) arc (180:360:.45 and .15)--(1.75,1.5)--cycle;
 \draw (.85,1.5)--(.85,-1.5) arc (180:360:.45 and .15)--(1.75,1.5);
 \draw[very thick] (.85,0) arc (180:360:.45 and .15);
 \draw[very thick,densely dashed] (.85,0) arc (180:0:.45 and .15);
 \draw[fill=black!6] (0,1.5) ellipse (2.7 and .8);
 \draw[fill=black!30] (1.3,1.5) ellipse (.45 and .15);
 \draw[thin,densely dashed] (-1.3,1.5) ellipse (.45 and .15);
 \node[figpt] at (-1.3,1.5) {};
 \node at (-.42,1.5) {$p_1$}; \node at (-.42,-1.5) {$p_2$};
 \node[right] at (2.6,1.75) {$c_1$}; \node[right] at (2.6,-1.25) {$c_2$};
 \node[right] at (1.8,-.24) {$\beta$};
 \begin{scope}[xshift=6.6cm]
  \fill[black!6] (-1.94,-1.53) rectangle (1.94,1.53);
  \fill[black!14] (-1.94,-.61) rectangle (1.94,.61);
  \draw (-1.94,-1.53) rectangle (1.94,1.53);
  \draw[->] (-1.94,-.43)--(-1.94,.24);
  \draw[->] (1.94,-.43)--(1.94,.24);
  \draw[densely dashed] (-1.94,.61)--(1.94,.61) (-1.94,-.61)--(1.94,-.61);
  \draw[very thick] (-1.94,0)--(1.94,0);
  \draw[thin,->] (-.76,1.53)--(-.76,.05);
  \draw[thin,->] (.46,-1.53)--(.46,-.05);
  \node[figpt] at (-.76,1.07) {}; \node[figpt] at (.46,-1.07) {};
  \node[right] at (-.72,1.07) {$p_1$}; \node[right] at (.5,-1.07) {$p_2$};
  \foreach \y/\l in {1.53/c_1,.61/\beta_1,0/\beta,-.61/\beta_2,-1.53/c_2}
    \node[right] at (2.05,\y) {$\l$};
 \end{scope}
\end{tikzpicture}
\caption{The surface obtained from $\pi^{-1}(D_{\alpha\beta})$ by cutting
along $\alpha$ and capping. On the right it is drawn as an annulus with
its vertical sides identified. The vertical arrows indicate the isotopies
from $c_1$ and $c_2$ to $\beta$, which cross $p_1$ and $p_2$.}
\label{fig:panels}
\end{figure}
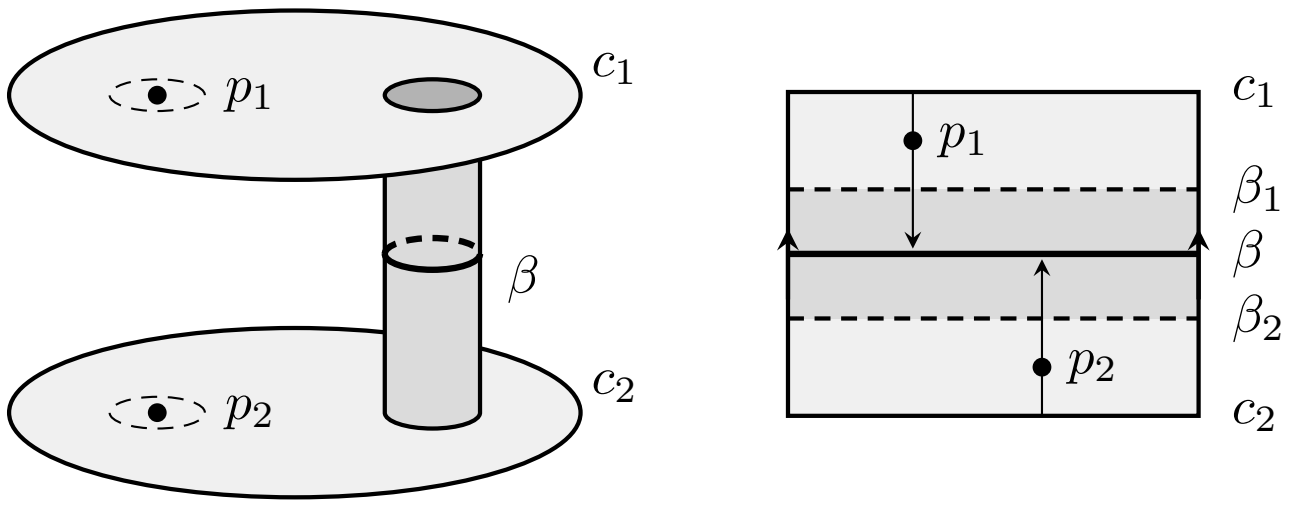

Since $\iota_g$ interchanges $c_1$ and $c_2$, we apply the cutting
homomorphism to the product $T_{c_1}T_{c_2}$. Its image is $T_\beta^2$,
where we also write $T_\beta$ for the twist about $\beta$ in $C$.
Moreover, $\operatorname{Cut}(T_\alpha)=1$ by
Lemma~\ref{lem:marked-cut}. Hence
\[
\begin{aligned}
 \operatorname{Cut}(\Phi)
   &=T_\beta^2T_\beta^{-2}\\
   &=1.
\end{aligned}
\]
Note that the isotopies from $c_1$ and $c_2$ to $\beta$ pass through
the cap centers. This is precisely where we use $\operatorname{Cut}$
in place of $\operatorname{Cut}_P$.

Finally, taking $f=\Phi^\eta$, we obtain
\[
 \operatorname{Cut}(f)=1,\qquad
 \rho_g(f)=E_{v_\alpha,v_\beta}^{2\eta^2}=E_{v_\alpha,v_\beta}^2,
\]
completing the proof.
\end{proof}

The mapping class $f$ constructed in Lemma~\ref{lem:four} moves the
isotopy class of $d$ on $\Sigma_g$. Indeed, if $f$ preserved the
isotopy class of $d$, it would preserve the side containing $\alpha$,
since $f$ preserves the isotopy class of $\alpha$. In particular,
$\rho_g(f)$ would preserve $U$.

On the other hand, choose $y\in U$ such that $\pair{y}{v_\alpha}=1$.
By \eqref{eq:mixed},
\[
 \rho_g(f)(y)=E_{v_\alpha,v_\beta}^2(y)=y+2v_\beta\notin U,
\]
a contradiction.

\begin{figure}[htbp]
\centering
\begin{tikzpicture}[x=1cm,y=1cm,scale=.82,font=\small,>=stealth]
 \draw[thin,fill=black!6] (0,0) ellipse (3.1 and 1.85);
 \foreach \x/\v in {-1.15/\alpha,1.15/\beta}{
   \draw[fill=black!14] (\x,0) ellipse (.72 and .72);
   \draw[thick] (\x-.38,0)--(\x+.38,0);
   \node[figpt] at (\x-.38,0) {}; \node[figpt] at (\x+.38,0) {};
   \node at (\x,.33) {$D_{\v}$}; \node at (\x,-.31) {$\bar{\v}$};}
 \draw[densely dashed] (.2,2.45)--(.2,-2.45);
 \draw[very thick] (-.05,2.45)--(-.05,1.85);
 \draw[very thick] plot[domain=0:1,samples=121,variable=\t]
   ({-.05+(2.2+.9*\t)*cos(90+360*\t)},{(1.05+.8*\t)*sin(90+360*\t)});
 \draw[very thick] (-.05,1.05)--(-.05,-1.05);
 \draw[very thick] plot[domain=0:1,samples=121,variable=\t]
   ({-.05+(2.2+.9*\t)*cos(-90+360*\t)},{(1.05+.8*\t)*sin(-90+360*\t)});
 \draw[very thick] (-.05,-1.85)--(-.05,-2.45);
 \node[right] at (.22,2.3) {$\pi(d)$};
 \node[left] at (-.08,2.3) {$\pi(f(d))$};
 \node at (2.95,-1.62) {$\partial D_{\alpha\beta}$};
 \node at (0,-2.85) {below $\Sigma_g$};
 \begin{scope}[xshift=7.3cm]
  \draw[thin,densely dotted,fill=black!6] (0,0) ellipse (2.6 and 1.55);
  \draw[fill=black!14] (1.15,0) ellipse (.72 and .72);
  \draw[thick] (.77,0)--(1.53,0);
  \node[figpt] at (.77,0) {}; \node[figpt] at (1.53,0) {};
  \node at (1.15,.36) {$D_\beta$}; \node at (1.15,-.32) {$\bar\beta$};
  \draw[densely dashed] (.1,2.45)--(.1,-2.45);
  \node[right] at (.12,2.3) {$\pi(d)$};
  \draw[->] (-2.5,0)--(.36,0);
  \node at (2.5,-1.38) {$\partial D_{\alpha\beta}$};
  \node at (0,-2.85) {below $C$, centers forgotten};
 \end{scope}
\end{tikzpicture}
\caption{On the left, $\pi(d)$ (dashed) and its image under one twist
about $\partial D_{\alpha\beta}$ (heavy). On the right, once the centers
are forgotten, $\partial D_{\alpha\beta}$ (dotted) shrinks to
$\partial D_\beta$.}
\label{fig:moved-curve}
\end{figure}
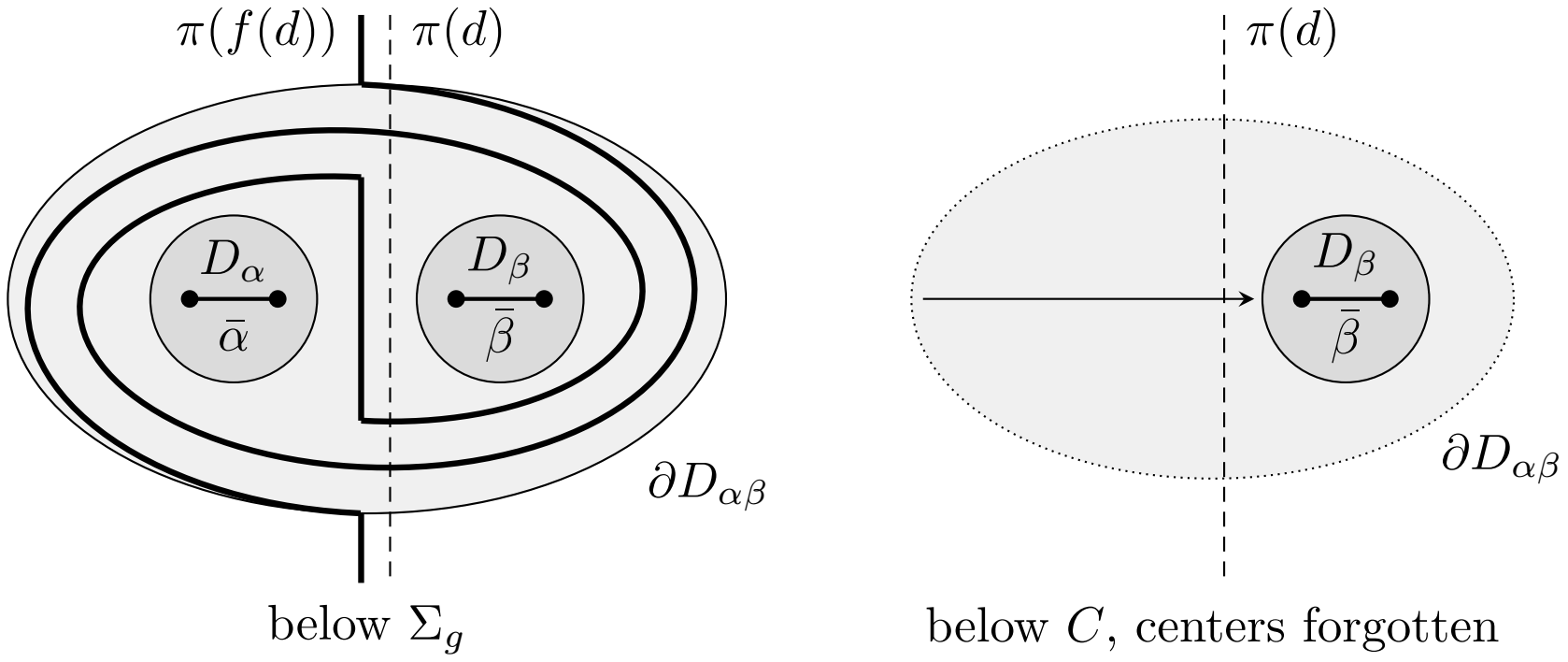

To see what happens on $C$, recall that $f=\Phi^\eta$, so that
$\theta_g(f)=\theta_g(\Phi)^\eta$. Each of the circles
$\partial D_{\alpha\beta}$, $\partial D_\alpha$ and $\partial D_\beta$ has
two lifts, which map to it with degree one. As in the proof of
Lemma~\ref{lem:marked-cut}, this gives
\[
 \theta_g(\Phi)=T_{\partial D_{\alpha\beta}}
     T_{\partial D_\alpha}^{-1}T_{\partial D_\beta}^{-1}.
\]
The circle $\pi(d)$ misses $D_\alpha$ and $D_\beta$, so only the first
factor moves it. See Figure~\ref{fig:moved-curve}. The cut replaces
$D_\alpha$ by a disk whose only marked point is $p$, the image of the two
centers. Once the centers are forgotten, this disk has no marked point.
Then $\partial D_{\alpha\beta}$ is isotopic to $\partial D_\beta$, which
does not meet $\pi(d)$. Thus $d$ and $f(d)$ are isotopic on $C$, and
$T_{f(d)}T_d^{-1}$ belongs to $K$.

\subsection{Products of mixed transvections}\label{sec5:products}

In Lemma~\ref{lem:four}, we constructed a lift of
$E_{v_\alpha,v_\beta}^2$ for curves $\alpha$ and $\beta$ in the
chosen chains on opposite sides of $d$. We now explain how to pass
from pairs of basis vectors to arbitrary $u\in U$ and $w\in V$.

Let $a_1,\ldots,a_r$ and $b_1,\ldots,b_n$ be the chain bases of
$U$ and $V$, respectively. We proceed in two steps. First, we fix
$a_i$ and allow $w$ to vary in $V$, using a single cut. We then
fix $w$ and allow $u$ to vary in $U$, using the $r$ cuts
corresponding to the basis vectors $a_1,\ldots,a_r$.
\[
 E_{a_i,b_j}^2\ \xrightarrow{\ \text{one cut}\ }\
 E_{a_i,w}^2\ \xrightarrow{\ r\text{ cuts}\ }\ E_{u,w}^2 .
\]
When one component is fixed, the product of two mixed
transvections differs from a mixed transvection by a power of an
ordinary transvection. For $u,u'\in U$, $w\in V$ and $k,k'\in\Z$ we
have
\begin{equation}\label{eq:mixed-product}
 E_{u,w}^k E_{u',w}^{k'}
   = E_{ku+k'u',w}\,\tau_w^{kk'\pair{u'}{u}} .
\end{equation}
Indeed, by \eqref{eq:mixed}, the image of $E_{u,w}-1$ is contained
in the subgroup generated by $u$ and $w$, on which this operator
vanishes. Thus
\[
 (E_{u,w}-1)^2=0,
\]
and consequently
\[
 E_{u,w}^k=1+k(E_{u,w}-1)
\]
for every $k\in\Z$. Moreover, by \eqref{eq:mixed},
\[
\begin{aligned}
 &(E_{u,w}-1)(E_{u',w}-1)(y)\\
 &\quad=(E_{u,w}-1)\bigl(\pair{y}{u'}w+\pair{y}{w}u'\bigr)\\
 &\quad=\pair{y}{w}\pair{u'}{u}w.
\end{aligned}
\]
Expanding the product $E_{u,w}^kE_{u',w}^{k'}$, we see that this last
term, multiplied by $kk'$, gives the factor $\tau_w^{kk'\pair{u'}{u}}$
in \eqref{eq:mixed-product}. This factor commutes with both mixed
transvections since they fix $w$.

Exchanging $U$
and $V$ gives the formula for a fixed first component,
\begin{equation}\label{eq:mixed-other}
 E_{a,b}^k E_{a,b'}^{k'}=E_{a,kb+k'b'}\,\tau_a^{kk'\pair{b'}{b}}
                 \qquad (a\in U,\ b,b'\in V).
\end{equation}
Here we used $E_{a,b}=E_{b,a}$. In particular $E_{a,kb}=E_{a,b}^k$
for every integer $k$.

We call the powers of the ordinary transvections appearing in
\eqref{eq:mixed-product} and \eqref{eq:mixed-other} the
\emph{correction factors}.

In the first step, we fix $a_i$ and apply \eqref{eq:mixed-other}.
The correction factors are powers of $\tau_{a_i}$, which lift to
powers of the Dehn twist about the cutting curve. Since this twist
belongs to the kernel of $\operatorname{Cut}$, we can cancel these
correction factors without changing the image under $\operatorname{Cut}$.

In the second step, we fix $w$ and apply \eqref{eq:mixed-product} to
products of even powers of mixed transvections. The resulting
correction factors are powers of $\tau_w^2$. We shall show that they
act trivially on the subgroup generated by the orbit of $x$ under
the mixed transvections $E_{a_i,w}^2$.

\begin{lemma}\label{lem:one-axis}
Let $\alpha$ be an oriented curve in the chain defining the
basis of $U$, and put $v_\alpha=[\alpha]$. For every
$w\in V$ there is an element $f\in\Delta_g(\vec\alpha)$ with
$\operatorname{Cut}(f)=1$ and $\rho_g(f)=E_{v_\alpha,w}^2$. In particular, for
$x=[T_d]$ the group $\langle(E_{v_\alpha,w}^2)^{\Z}x\rangle$ is finitely
generated.
\end{lemma}

\begin{proof}
Write $w=\sum_{j=1}^n k_j b_j$ in the chain basis of $V$. Applying
\eqref{eq:mixed-other} successively gives
\begin{equation}\label{eq:ordered-mixed}
  \prod_{j=1}^n E_{v_\alpha,b_j}^{2k_j}
   = E_{v_\alpha,w}^2\,
      \tau_{v_\alpha}^{4\sum_{i<j} k_i k_j\pair{b_j}{b_i}} .
\end{equation}
Here the factors in the product are written in increasing order of
$j$ from left to right. To verify \eqref{eq:ordered-mixed}, put
\[
 w_j=\sum_{i=1}^j k_i b_i.
\]
When we append the $j$th factor on the right, equation~\eqref{eq:mixed-other}
gives
\[
 E_{v_\alpha,w_{j-1}}^2 E_{v_\alpha,b_j}^{2k_j}
   = E_{v_\alpha,w_j}^2\,\tau_{v_\alpha}^{4k_j\pair{b_j}{w_{j-1}}}.
\]
We have
\[
 \pair{b_j}{w_{j-1}}=\sum_{i<j}k_i\pair{b_j}{b_i}.
\]
Each correction factor commutes with all the mixed transvections
in the product since they fix $v_\alpha$. Thus adding the exponents
gives \eqref{eq:ordered-mixed}.

For each $j$, Lemma~\ref{lem:four} gives an element
$f_j\in\Delta_g(\vec\alpha)$ such that
\[
 \operatorname{Cut}(f_j)=1,\qquad
 \rho_g(f_j)=E_{v_\alpha,b_j}^2.
\]
Since the cutting curve $\alpha$ is fixed, all the $f_j$ belong to
the kernel of the same cutting homomorphism. Put
\[
 \ell=4\sum_{i<j} k_i k_j\pair{b_j}{b_i}
\]
and define
\[
 f=\left(\prod_{j=1}^n f_j^{k_j}\right)T_\alpha^{-\ell}.
\]
Since $\operatorname{Cut}(T_\alpha)=1$, we have
$\operatorname{Cut}(f)=1$. Moreover, by \eqref{eq:ordered-mixed},
\[
\begin{aligned}
 \rho_g(f)
   &=\left(\prod_{j=1}^n E_{v_\alpha,b_j}^{2k_j}\right)
       \tau_{v_\alpha}^{-\ell}\\
   &=E_{v_\alpha,w}^2\tau_{v_\alpha}^{\ell}\tau_{v_\alpha}^{-\ell}\\
   &=E_{v_\alpha,w}^2.
\end{aligned}
\]
Finally, since $T_d\in J$, Lemma~\ref{lem:orbit-difference} gives
\[
 (E_{v_\alpha,w}^2)^j x-x\in I_\alpha\qquad(j\in\Z),
\]
proving the last assertion.
\end{proof}

We now fix $w\in V$ and vary the first component. By
Lemma~\ref{lem:one-axis}, for each $i$, the subgroup generated by
the orbit of $x$ under $E_{a_i,w}^2$ is finitely generated. To pass
to an arbitrary linear combination of the $a_i$, we need to consider
the orbit of $x$ under the group generated by all these automorphisms.
The following elementary lemma gives a sufficient condition for the
resulting subgroup to be finitely generated.

\begin{lemma}\label{lem:joint}
Let $\psi_1,\ldots,\psi_r$ be automorphisms of an abelian group and
let $x$ be an element of this group. Denote by $L$ the subgroup
generated by the orbit of $x$ under the group generated by
$\psi_1,\ldots,\psi_r$. Suppose that the restrictions of the $\psi_i$
to $L$ commute and that
\[
 \langle\psi_i^{\Z}x\rangle
\]
is finitely generated for each $i$. Then $L$ is finitely generated.
\end{lemma}

\begin{proof}
We argue by induction on $r$, the case $r=1$ being the hypothesis.
Let $L'$ be generated by the translates of $x$ under the first
$r-1$ automorphisms. Their restrictions to $L'$ commute since
$L'\subseteq L$. By induction $L'$ is finitely generated. Express
each member of a finite generating set as an integral combination
of translates. Collecting the translates so obtained gives
$L'=\sum_{j=1}^s\Z \omega_jx$ for words $\omega_j$ in the first $r-1$
automorphisms and their inverses.

As the restrictions commute on $L$, every translate of $x$ belongs
to $\psi_r^n L'$ for some $n\in\Z$. Conversely $\psi_r^n L'\subseteq L$.
Using $\psi_r^n\omega_jx=\omega_j\psi_r^nx$ gives
\[
 L=\sum_{n\in\Z}\psi_r^n L'
  =\sum_{j=1}^s \omega_j\langle \psi_r^{\Z}x\rangle .
\]
Each summand on the right is finitely generated by hypothesis.
\end{proof}

\begin{proposition}\label{prop:local-action}
For every $z\in H_{\Z}$ the automorphism $\tau_z^2$ acts locally
finitely on $H_1(\SI_g;\Z)$.
\end{proposition}

\begin{proof}
First let $x=[T_d]$ and write $z=u+w$ as in
Subsection~\ref{sec5:four}. For the chain basis $a_1,\ldots,a_r$
of $U$ put $\psi_i=E_{a_i,w}^2$. By Lemma~\ref{lem:one-axis}, each
$\langle \psi_i^{\Z}x\rangle$ is finitely generated. Let $L$ be the
subgroup of $H_1(\SI_g;\Z)$ generated by the orbit of $x$ under all the $\psi_i$
together. We show that each commutator $[\psi_i,\psi_j]$ acts trivially
on $L$.

By \eqref{eq:mixed-product} the two products are
\[
\begin{aligned}
 \psi_i\psi_j &= E_{a_i+a_j,w}^2\,\tau_w^{4\pair{a_j}{a_i}},\\
 \psi_j\psi_i &= E_{a_i+a_j,w}^2\,\tau_w^{4\pair{a_i}{a_j}} .
\end{aligned}
\]
Since $E_{a_i+a_j,w}$ fixes $w$, we obtain
\[
    [\psi_i,\psi_j]=\psi_i\psi_j(\psi_j\psi_i)^{-1}
       =\tau_w^{4\pair{a_j}{a_i}-4\pair{a_i}{a_j}}
       =\tau_w^{8\pair{a_j}{a_i}} .
\]
We claim that $\tau_w^2$ acts trivially on $L$. Indeed, by
\eqref{eq:side-fixed}, we have $\tau_w^2x=x$. Moreover, since
$\psi_i(w)=w$, equation~\eqref{eq:transvections} gives
\[
 \psi_i\tau_w^2\psi_i^{-1}=\tau_{\psi_i(w)}^2=\tau_w^2.
\]
Thus $\tau_w^2$ commutes with every $\psi_i$. Consequently, for
every word $\omega$ in the $\psi_i$ and their inverses,
\[
 \tau_w^2\omega x=\omega\tau_w^2x=\omega x.
\]
Since these elements generate $L$, the claim follows.

The preceding commutator formula shows that each $[\psi_i,\psi_j]$
is a power of $\tau_w^2$. Hence the restrictions of the $\psi_i$
to $L$ commute. By Lemma~\ref{lem:joint}, $L$ is finitely generated.

Write $u=\sum_i m_i a_i$. Applying \eqref{eq:mixed-product} with
$w$ fixed, just as in the proof of \eqref{eq:ordered-mixed}, gives
\[
  \prod_{i=1}^r \psi_i^{m_i}
     = E_{u,w}^2\,\tau_w^{4\sum_{i<j}m_i m_j\pair{a_j}{a_i}}.
\]
Since the correction factor is a power of $\tau_w^2$, it acts
trivially on $L$. Thus $E_{u,w}^2$ and $\prod_{i=1}^r\psi_i^{m_i}$
agree on $L$. Each $\psi_i$ restricts to an automorphism of $L$,
and hence so does $E_{u,w}^2$. In particular, both $E_{u,w}^2$ and
its inverse preserve $L$.

Since $x\in L$, it follows from Subsection~\ref{sec5:four} that
\[
 \tau_z^{2j}x=E_{u,w}^{2j}x\in L\qquad(j\in\Z).
\]
Therefore
\[
 \langle(\tau_z^2)^{\Z}x\rangle\subseteq L.
\]
As $L$ is a finitely generated abelian group, this proves the
assertion for $x=[T_d]$.

Now write an arbitrary $y\in H_1(\SI_g;\Z)$ as a finite sum
$\sum_i n_i\gamma_i x_i$ with $n_i\in\Z$, $\gamma_i\in G_g$
and $x_i$ twist classes, using Lemma~\ref{bg:twist-generators}.
By \eqref{eq:transvections},
\[
 \tau_z^{2j}y=\sum_i n_i\gamma_i\tau_{\gamma_i^{-1}z}^{2j}x_i .
\]
For each $i$ the first part of the proof applies to the twist
class $x_i$ and the vector $\gamma_i^{-1}z$. The orbit subgroup
of $y$ is therefore contained in a finite sum of finitely generated
abelian groups. This proves the proposition.
\end{proof}

\subsection{Proof of Theorem~\ref{intro:global}}\label{sec5:transfer}

Put $G=\Sp(H_{\Z})$ and $G[2]=\Sp(H_{\Z})[2]$.
To prove Theorem~\ref{intro:global}, we will use bounded generation of $G$
by transvections. However, $H_1(\SI_g;\Z)$ carries an action of the
subgroup $G_g$, and Proposition~\ref{prop:local-action} establishes local
finiteness only for the squares of transvections. We address both issues
by inducing the $G_g$-module $H_1(\SI_g;\Z)$ to $G$.

\begin{lemma}\label{lem:induced}
The induced module
\[
               \widetilde A=\Z[G]\otimes_{\Z[G_g]}H_1(\SI_g;\Z)
\]
is finitely generated over $\Z[G]$ and contains $H_1(\SI_g;\Z)$ as a direct
summand of its underlying abelian group. For every $z\in H_{\Z}$,
the transvection $\tau_z$ acts locally finitely on $\widetilde A$.
\end{lemma}

\begin{proof}
Since $G[2]\subseteq G_g$ and the reduction of $G$ modulo two
is finite, $G_g$ has finite index in $G$. Choose a set
$\mathcal R$ of representatives of the left cosets $G/G_g$,
with $1\in\mathcal R$. Every element of $G$ has a unique expression
$r\gamma$ with $r\in\mathcal R$ and $\gamma\in G_g$. Thus
\[
       \Z[G]=\bigoplus_{r\in\mathcal R}r\Z[G_g],
       \qquad
       \widetilde A=\bigoplus_{r\in\mathcal R} r\otimes H_1(\SI_g;\Z) .
\]
The first decomposition is one of right $\Z[G_g]$-modules.
Tensoring with $H_1(\SI_g;\Z)$ and using the relation
\[
 r\gamma\otimes x=r\otimes\gamma x
\]
gives the second decomposition. In particular, the projection
\[
 \sum_{r\in\mathcal R}r\otimes x_r\longmapsto x_1
\]
is a left inverse to $x\mapsto 1\otimes x$ as a homomorphism of abelian
groups. This splitting requires no division by the index.

By Lemma~\ref{bg:twist-generators}, we may choose a finite set of
$\Z[G_g]$-generators $x_1,\ldots,x_s$ of $H_1(\SI_g;\Z)$. Then the
elements $1\otimes x_i$ generate $\widetilde A$ over $\Z[G]$, since
$r\otimes\gamma x_i=(r\gamma)(1\otimes x_i)$.

Although an element of $G$ may permute the summands of $\widetilde A$,
the square of each transvection preserves every summand. Indeed, by
\eqref{eq:transvections}, for each $r\in\mathcal R$, we have
\[
 r^{-1}\tau_z^2r=\tau_{r^{-1}z}^2\in G[2]\subseteq G_g.
\]
Consequently, for every $j\in\Z$,
\[
 \tau_z^{2j}(r\otimes x)
   =r(r^{-1}\tau_z^{2j}r)\otimes x
   =r\otimes\tau_{r^{-1}z}^{2j}x.
\]
For $y=\sum_{r\in\mathcal R} r\otimes x_r$, the formula gives
\[
 L_y:=\sum_{j\in\Z}\Z\,\tau_z^{2j}y
  \ \subseteq\
 \bigoplus_{r\in\mathcal R}
     r\otimes\langle(\tau_{r^{-1}z}^2)^{\Z}x_r\rangle .
\]
By Proposition~\ref{prop:local-action}, each summand on the right is
finitely generated. Since $\mathcal R$ is finite, $L_y$ is a subgroup
of a finitely generated abelian group and is therefore finitely
generated. The odd powers of $\tau_z$ applied to $y$ generate
$\tau_zL_y$. Thus
\[
 \langle\tau_z^{\Z}y\rangle=L_y+\tau_zL_y
\]
is finitely generated, as desired.
\end{proof}

By Tavgen' \cite[Theorem~A and Corollary~1]{tavgen}, there exists an
integer $\ell$, depending only on $g$, such that every element of $G$
is a product of at most $\ell$ elements of root subgroups. Following
Gaifullin \cite[Proposition~5.1]{gaifstable}, we first express $G$ as
a product of root subgroups in a fixed order. Indeed, list all the root
subgroups in any order and repeat this list $\ell$ times. For a product
of at most $\ell$ root elements, choose its $j$-th factor from the
$j$-th list and take all unused factors to be the identity.

Fix a symplectic basis of $H_{\Z}$. A long root
subgroup consists of the powers of $\tau_u$ for a basis vector $u$. A
short one consists of the powers of the transformation $E_{u,w}$ of
\eqref{eq:mixed} for basis vectors $u,w$ from different symplectic pairs.
The transvections in its definition commute, so that
$E_{u,w}^k=\tau_{u+w}^k\tau_u^{-k}\tau_w^{-k}$ for $k\in\Z$.
It follows that there exist vectors
$z_1,\ldots,z_n\in H_{\Z}$, not necessarily distinct, such that
\[
 G=\langle\tau_{z_1}\rangle\langle\tau_{z_2}\rangle\cdots
       \langle\tau_{z_n}\rangle .
\]

We now adapt the argument of Gaifullin
\cite[Propositions~1.2 and~1.3]{gaifsecond}. His module criterion assumes
the existence of a common monic annihilating polynomial with constant
term $\pm1$. In our setting, the local finiteness established in
Lemma~\ref{lem:induced} suffices, since at each step we need to consider
only finitely many elements of $\widetilde A$.

Let $x_1,\ldots,x_s$ be generators of $H_1(\SI_g;\Z)$ over $\Z[G_g]$.
Put
\[
 \widetilde A_n=\sum_{i=1}^s\Z(1\otimes x_i).
\]
Since the rightmost factor in the preceding decomposition of $G$ acts
first, we define successively, for $j=n,\ldots,1$,
\[
 \widetilde A_{j-1}=\sum_{k\in\Z}\tau_{z_j}^k\widetilde A_j .
\]
Suppose that $\widetilde A_j$ is generated by $y_1,\ldots,y_t$ as an
abelian group. Then
\[
 \widetilde A_{j-1}=\sum_{i=1}^t\langle\tau_{z_j}^{\Z}y_i\rangle.
\]
Each summand is finitely generated by Lemma~\ref{lem:induced}. Thus,
by descending induction, $\widetilde A_0$ is a finitely generated
abelian group.

For every $\gamma\in G$, we may write
\[
 \gamma=\tau_{z_1}^{k_1}\cdots\tau_{z_n}^{k_n}
\]
for some $k_1,\ldots,k_n\in\Z$. By construction,
$\gamma(1\otimes x_i)\in\widetilde A_0$ for every $i$. Since the
elements $1\otimes x_i$ generate $\widetilde A$ over $\Z[G]$, it follows
that $\widetilde A_0=\widetilde A$.

Projecting onto the identity summand, we conclude that $H_1(\SI_g;\Z)$
is a finitely generated abelian group. Its torsion subgroup is therefore
finite, and
\[
 H_1(\SI_g;\Q)\simeq H_1(\SI_g;\Z)\otimes_{\Z}\Q
\]
is finite-dimensional. This proves Theorem~\ref{intro:global}.

\subsection{Proof of Corollary~\ref{intro:burau}}\label{sec5:burau}

Let $Y\to D$ be the double cover of a disk $D$ branched
at $n$ interior points. Choose a point on $\partial D$ and let
$Q_\partial\subset\partial Y$ be the set of its two lifts. Let $\delta$
be an arc in $Y$ joining these two points.

Each braid lifts uniquely to a mapping class of $Y$ fixing $\partial Y$
pointwise. The induced action on $H_1(Y,Q_\partial;\Z)$
is the unreduced Burau representation at $t=-1$ \cite[\S2.1]{braid}.
Its restriction to
\[
 H_1(Y;\Z)=\ker\bigl(H_1(Y,Q_\partial;\Z)
 \xrightarrow{\ \partial\ }\widetilde H_0(Q_\partial;\Z)\bigr)
\]
is the reduced Burau representation at $t=-1$. The exact sequence
of the pair $(Y,Q_\partial)$ shows that $H_1(Y,Q_\partial;\Z)$
is generated by $H_1(Y;\Z)$ and $[\delta]$.

Suppose first that $n=2g+1$, where $g\ge3$. Since $\partial Y$ is
connected, we may choose $\delta$ to lie in $\partial Y$. Every braid
then fixes $[\delta]$, so the reduced and unreduced representations
have the same kernel.

As recalled in Subsection~\ref{bg:braid}, Brendle and Margalit
\cite[Theorem~4.2]{push} give an isomorphism
\[
 \mathrm{BI}_{2g+1}\simeq\SI_g\times\Z.
\]
Thus
\[
 H_1(\mathrm{BI}_{2g+1};\Z)\simeq H_1(\SI_g;\Z)\oplus\Z
\]
is finitely generated by Theorem~\ref{intro:global}. In particular,
$H_1(\mathrm{BI}_{2g+1};\Q)$ is finite-dimensional. Since $n$ is odd,
it follows from Kordek and Margalit \cite[Proposition~2.12]{km} that
the first rational Betti numbers of $B_n[m]$ are bounded as $m$ varies.

Now suppose that $n=2g$, where $g\ge4$. In this case $\partial Y$ has
two components. Denote by $\mathrm{BI}'_n$ the kernel of the reduced
Burau representation at $t=-1$.

Let $T_{\partial D}$ be the Dehn twist about $\partial D$,
which generates the center of $B_n$ \cite[\S9.2]{primer}.
Its lift is the product of the Dehn twists about the two boundary
components of $Y$ (cf.\ \cite[p.~267]{gen}).
Since both twists act trivially
on $H_1(Y;\Z)$, we have $T_{\partial D}\in\mathrm{BI}'_n$.

Capping the two boundary components of $Y$ by disks with centers $p_+$
and $p_-$ gives the marked surface $(C,P)$ of Subsection~\ref{sec2:cut}.
Brendle and Margalit \cite[\S1 and~\S4.2]{push} identify $\mathrm{BI}_n$
with $\SI(C,P)$. We give a proof that makes explicit the distinction
between the two kernels. We first show that
\[
 \mathrm{BI}'_n/\langle T_{\partial D}\rangle\simeq\SI(C,P)
\]
and then use a parity argument to show that
\[
 \mathrm{BI}'_n=\mathrm{BI}_n\times\langle T_{\partial D}\rangle.
\]

Extending the lifts by the identity over the two capping disks defines
a homomorphism
\[
 B_n\longrightarrow\Delta(C,P).
\]
On the quotient sphere $C/\langle\iota\rangle$, this amounts to capping
$\partial D$ by a once-marked disk. The additional marked
point is the common image of $p_+$ and $p_-$.

The capping homomorphism is surjective onto the mapping class group of
the sphere preserving the branch set and fixing the additional marked
point, and its kernel is generated by $T_{\partial D}$
\cite[Proposition~3.19]{primer}. By Brendle and Margalit
\cite[Theorem~2.3]{push}, each such mapping class has two lifts
differing by $\iota$. Since $\iota$ interchanges $p_+$ and $p_-$,
exactly one of these lifts fixes both points individually.

Thus $B_n/\langle T_{\partial D}\rangle$ is identified with the subgroup
of $\Delta(C,P)$ fixing both points of $P$. As observed in
Subsection~\ref{sec2:cut}, this subgroup contains $\SI(C,P)$.

By excision and homotopy invariance, as in the proof of
Lemma~\ref{lem:marked-cut}, we have a braid-equivariant isomorphism
\[
 H_1(C,P;\Z)\simeq H_1(Y,\partial Y;\Z).
\]
The intersection pairing
\[
 H_1(Y;\Z)\times H_1(Y,\partial Y;\Z)\longrightarrow\Z
\]
is perfect and invariant under the braid group action. Thus a braid
acts trivially on $H_1(Y;\Z)$ if and only if it acts trivially on
$H_1(C,P;\Z)$. It follows that
\[
 \mathrm{BI}'_n/\langle T_{\partial D}\rangle\simeq\SI(C,P)\simeq J,
\]
where the last isomorphism is given by Lemma~\ref{lem:marked-cut}.

We next compare $\mathrm{BI}'_n$ and $\mathrm{BI}_n$. For this purpose,
we return to $H_1(Y,Q_\partial;\Z)$. The natural map
\[
 H_1(Y,Q_\partial;\Z)\longrightarrow H_1(Y,\partial Y;\Z)
\]
is surjective, with kernel generated by the class of either boundary
component.

Let $\beta\in\mathrm{BI}'_n$. Since the lift of $\beta$ fixes the
endpoints of $\delta$, the difference
$\beta_*[\delta]-[\delta]$
belongs to $H_1(Y;\Z)$. Moreover, since $\beta$ preserves intersection
numbers and acts trivially on $H_1(Y;\Z)$, this difference is orthogonal
to every element of $H_1(Y;\Z)$. The radical of the intersection pairing
on $H_1(Y;\Z)$ is generated by the class of one boundary component,
say $[\partial_+Y]$. Hence
\[
 \beta_*[\delta]-[\delta]=\ell[\partial_+Y]
\]
for some $\ell\in\Z$.

For $\beta=T_{\partial D}$ we have $\ell=\pm2$. Indeed, $\delta$ starts on one
boundary component and ends on the other. It crosses the two twisting
curves with opposite signs when these have the boundary orientation. Since
$[\partial_-Y]=-[\partial_+Y]$, the two twists contribute the same class.

We claim that $\ell$ is always even. Orient the lifted spokes
$\delta_1,\ldots,\delta_n$ from the same point of $Q_\partial$ to
the other. As in the proof of Lemma~\ref{lem:filled-basis}, the
graph above the spokes gives a basis
\[
 [\delta_1],\ldots,[\delta_n]
\]
of $H_1(Y,Q_\partial;\Z)$. The calculation in
Subsection~\ref{sec4:symmetry} involves only two adjacent spokes in
$D$ and applies whether $n$ is even or odd. Thus the half twist
$\sigma_i$ acts by
\[
 [\delta_i]\longmapsto[\delta_{i+1}],\qquad
 [\delta_{i+1}]\longmapsto 2[\delta_{i+1}]-[\delta_i]
\]
and fixes the remaining basis elements. Reducing modulo two, we see
that each braid permutes these basis elements in the same way as it
permutes the branch points.

Since $\beta$ acts trivially on $H_1(Y;\Z)$, it fixes every difference
$[\delta_i]-[\delta_j]$ with $i\ne j$.
Modulo two, this difference is the sum of two distinct basis elements.
Thus the permutation induced by $\beta$ preserves every unordered pair
of branch points. Since $n\ge3$, this permutation is trivial. It follows
that $\beta$ acts trivially on $H_1(Y,Q_\partial;\Z/2\Z)$. Since
$[\partial_+Y]$ is primitive in $H_1(Y,Q_\partial;\Z)$, $\ell$ is even.

Since $T_{\partial D}$ changes $[\delta]$ by $\pm2[\partial_+Y]$ and fixes
$[\partial_+Y]$, and since $\ell$ is even, there exists a unique integer
$k$ such that $\beta T_{\partial D}^k$ fixes $[\delta]$. This element already
acts trivially on $H_1(Y;\Z)$, so it belongs to $\mathrm{BI}_n$. Thus each
coset of $\langle T_{\partial D}\rangle$ in $\mathrm{BI}'_n$ contains exactly
one element of $\mathrm{BI}_n$. Since $T_{\partial D}$ is central, we obtain
\[
 \mathrm{BI}'_n=\mathrm{BI}_n\times\langle T_{\partial D}\rangle.
\]
Consequently,
\[
 \mathrm{BI}_n\simeq\mathrm{BI}'_n/\langle T_{\partial D}\rangle\simeq J.
\]

Since the exact sequence \eqref{eq:cut-stabilizer-sequence} splits,
$J$ is a semidirect product of $K$ and $\SI_{g-1}$. Taking
abelianizations gives
\[
 H_1(\mathrm{BI}_{2g};\Z)\ \simeq\ H_1(K;\Z)_J\ \oplus\
      H_1(\SI_{g-1};\Z).
\]
The first summand is finitely generated by Theorem~\ref{intro:local},
and the second by Theorem~\ref{intro:global}, since $g-1\ge3$.
This proves Corollary~\ref{intro:burau}.

\bibliographystyle{abbrvnat}
\bibliography{references}

@article{push,
  author  = {Brendle, Tara E. and Margalit, Dan},
  title   = {Point pushing, homology, and the hyperelliptic involution},
  journal = {Michigan Math. J.},
  volume  = {62},
  number  = {3},
  pages   = {451--473},
  year    = {2013},
  doi     = {10.1307/mmj/1378757883},
  note    = {Numbering follows the authors' \href{https://margalit.droppages.net/papers/sibk.pdf}{manuscript}}
}

@article{bcm,
  author  = {Brendle, Tara and Childers, Leah and Margalit, Dan},
  title   = {Cohomology of the hyperelliptic {T}orelli group},
  journal = {Israel J. Math.},
  volume  = {195},
  number  = {2},
  pages   = {613--630},
  year    = {2013},
  doi     = {10.1007/s11856-012-0075-3}
}

@article{BH1973,
  author  = {Birman, Joan S. and Hilden, Hugh M.},
  title   = {On isotopies of homeomorphisms of {Riemann} surfaces},
  journal = {Ann. of Math. (2)},
  volume  = {97},
  number  = {3},
  pages   = {424--439},
  year    = {1973},
  doi     = {10.2307/1970830}
}

@article{gen,
  author  = {Brendle, Tara and Margalit, Dan and Putman, Andrew},
  title   = {Generators for the hyperelliptic {T}orelli group and the kernel
             of the {B}urau representation at {$t=-1$}},
  journal = {Invent. Math.},
  volume  = {200},
  number  = {1},
  pages   = {263--310},
  year    = {2015},
  doi     = {10.1007/s00222-014-0537-9}
}

@article{mess,
  author  = {Mess, Geoffrey},
  title   = {The {T}orelli groups for genus 2 and 3 surfaces},
  journal = {Topology},
  volume  = {31},
  number  = {4},
  pages   = {775--790},
  year    = {1992},
  doi     = {10.1016/0040-9383(92)90008-6}
}

@article{km,
  author  = {Kordek, Kevin and Margalit, Dan},
  title   = {Representation stability in the level 4 braid group},
  journal = {Math. Z.},
  volume  = {302},
  number  = {1},
  pages   = {433--482},
  year    = {2022},
  doi     = {10.1007/s00209-022-03059-8}
}

@article{acampo,
  author  = {A'Campo, Norbert},
  title   = {Tresses, monodromie et le groupe symplectique},
  journal = {Comment. Math. Helv.},
  volume  = {54},
  pages   = {318--327},
  year    = {1979},
  doi     = {10.1007/BF02566275}
}

@article{braid,
  author  = {Brendle, Tara E. and Margalit, Dan},
  title   = {The level four braid group},
  journal = {J. Reine Angew. Math.},
  volume  = {735},
  pages   = {249--264},
  year    = {2018},
  doi     = {10.1515/crelle-2015-0032},
  note    = {Erratum, \emph{J. Reine Angew. Math.}, 806:289--290, 2024.
             \doi{10.1515/crelle-2023-0093}.
             Corrected version, \href{https://arxiv.org/abs/1410.7416v3}{arXiv:1410.7416v3}}
}

@article{support,
  author  = {Dimca, Alexandru and Papadima, Stefan},
  title   = {Arithmetic group symmetry and finiteness properties of {T}orelli groups},
  journal = {Ann. of Math. (2)},
  volume  = {177},
  number  = {2},
  pages   = {395--423},
  year    = {2013},
  doi     = {10.4007/annals.2013.177.2.1}
}

@article{tavgen,
  author  = {Tavgen', O. I.},
  title   = {Bounded generation of {C}hevalley groups over rings of algebraic
             {$S$}-integers},
  journal = {Math. USSR-Izv.},
  volume  = {36},
  number  = {1},
  pages   = {101--128},
  year    = {1991},
  doi     = {10.1070/IM1991v036n01ABEH001950}
}

@misc{gaifstable,
  author = {Gaifullin, Alexander A.},
  title  = {Finite generation, algebraicity, and representation stability
            for homology of {T}orelli groups},
  year   = {2026},
  note   = {\href{https://arxiv.org/abs/2606.13517}{arXiv:2606.13517}}
}

@book{primer,
 author = {Farb, Benson and Margalit, Dan},
 title = {A Primer on Mapping Class Groups},
 series = {Princeton Mathematical Series},
 volume = {49},
 publisher = {Princeton University Press},
 year = {2012},
 doi = {10.1515/9781400839049}
}

@book{hatcher,
 author = {Hatcher, Allen},
 title = {Algebraic Topology},
 publisher = {Cambridge University Press},
 year = {2002}
}

@misc{gaifjk,
 author = {Gaifullin, Alexander A.},
 title = {Finite generation of abelianizations of the genus 3 {Johnson} kernel and the commutator subgroup of the {Torelli} group for {$\mathrm{Out}(F_3)$}},
 year = {2025},
 note = {\href{https://arxiv.org/abs/2507.20710v2}{arXiv:2507.20710v2}.
         To appear in \emph{Izv. RAN. Ser. Mat.}, 91(3), 2027}
}

@misc{gaifsecond,
  author = {Gaifullin, Alexander A.},
  title  = {Finite generation of the second homology group of the genus
            three {Torelli} group},
  year   = {2026},
  note   = {\href{https://arxiv.org/abs/2611.20353}{arXiv:2611.20353}}
}

@article{kordek,
  author  = {Kordek, Kevin},
  title   = {The infinite topology of the hyperelliptic locus in {T}orelli space},
  journal = {Geom. Dedicata},
  volume  = {187},
  number  = {1},
  pages   = {89--105},
  year    = {2017},
  doi     = {10.1007/s10711-016-0190-0},
  note    = {\href{https://arxiv.org/abs/1509.08221v3}{arXiv:1509.08221v3}}
}

@misc{spiridonov,
  author = {Spiridonov, Igor},
  title  = {On the second homology of the genus 3 hyperelliptic {T}orelli group},
  year   = {2026},
  note   = {\href{https://arxiv.org/abs/2601.12605}{arXiv:2601.12605}}
}
\end{document}